\documentclass[11pt]{amsart}
\usepackage{times}

\usepackage{accents} 
\usepackage{bbm}

\usepackage[hang]{footmisc} 

\usepackage{varioref}
\usepackage[bookmarks=false]{hyperref}
\usepackage{cleveref}

\usepackage{amsthm, amssymb, amsmath, a4wide}
\usepackage[inline]{enumitem}
\allowdisplaybreaks 
\usepackage{graphicx} 

\usepackage{tikz}
\usetikzlibrary{calc}
\usepackage{subfig}
\usepackage{pgfplots}

\usepackage{footnote} 

\usepackage{bm} 
\usepackage{cancel} 
\usepackage{dsfont} 
\usepackage{mathtools} 
\usepackage{mathrsfs}

\usepackage{amsfonts}

\usepackage{xcolor}
\hypersetup{
    colorlinks,
    linkcolor={red!50!black},
    citecolor={blue!50!black},
    urlcolor={blue!80!black}
}

\author{Pinaki Mondal}
\email{pinakio@gmail.com}

\title[BKK refinement after Philippon-Sombra]{
	Refinements of the Bernstein-Kushnirenko estimate after Philippon and Sombra
}

\makeatletter

\newcommand{\Rmnum}[1]{\expandafter\@slowromancap\romannumeral #1@}
\makeatother

\DeclareMathOperator\conv{conv}

\DeclareMathOperator\Div{div}

\DeclareMathOperator\ord{ord}

\DeclareMathOperator\supp{Supp}
\DeclareMathOperator\vol{Vol}

\newcommand{\scrA}{\ensuremath{\mathcal{A}}}
\newcommand{\scrB}{\ensuremath{\mathcal{B}}}
\newcommand{\scrC}{\ensuremath{\mathcal{C}}}

\newcommand{\scrE}{\ensuremath{\mathcal{E}}}
\newcommand{\scrF}{\ensuremath{\mathcal{F}}}

\newcommand{\scrI}{\ensuremath{\mathcal{I}}}

\newcommand{\scrL}{\ensuremath{\mathcal{L}}}

\newcommand{\scrN}{\ensuremath{\mathcal{N}}}

\newcommand{\scrP}{\ensuremath{\mathcal{P}}}
\newcommand{\scrQ}{\ensuremath{\mathcal{Q}}}

\newcommand{\scrS}{\ensuremath{\mathcal{S}}}

\newcommand{\scrV}{\ensuremath{\mathcal{V}}}

\newcommand{\kk}{\ensuremath{\mathbb{K}}}

\newcommand{\pp}{\ensuremath{\mathbb{P}}}

\newcommand{\rr}{\ensuremath{\mathbb{R}}}

\newcommand{\zz}{\ensuremath{\mathbb{Z}}}

\newcommand{\woutlog}{without loss of generality}
\newcommand{\Woutlog}{Without loss of generality}

\newtheorem{thm}[subsection]{Theorem}
\newtheorem*{thm*}{Theorem}

\newtheorem{prothm}[subsubsection]{Theorem}

\newtheorem*{claim*}{Claim}

\newtheorem*{conjecture*}{Conjecture}

\newtheorem{procor}[subsubsection]{Corollary}
\newtheorem{lemma}[subsection]{Lemma}
\newtheorem*{lemma*}{Lemma}

\newtheorem*{prop*}{Proposition}
\newtheorem{proprop}[subsubsection]{Proposition}

\theoremstyle{definition}

\newtheorem{bold-question}[subsection]{Question}
\newtheorem*{bold-question*}{Question}
\newtheorem{bold-proquestion}[subsubsection]{Question}

\newtheorem*{constrinition*}{Construction-Definition}

\newtheorem*{convention*}{Convention}

\newtheorem*{defn*}{Definition}

\newtheorem*{definotation*}{Definition-Notation}
\newtheorem{example}[subsection]{Example}
\newtheorem*{example*}{Example}

\newtheorem*{fact*}{Fact}

\newtheorem*{facts*}{Facts}

\newtheorem*{bold-note*}{Note}
\newtheorem{problem}[subsection]{Problem}
\newtheorem*{problem*}{Problem}
\newtheorem{proproblem}[subsubsection]{Problem}
\newtheorem{rem}[subsection]{Remark}

\newtheorem{remexample*}{Remark-Example}

\newtheorem*{reminition*}{Remark-Definition}

\newtheorem*{remtation*}{Remark-Notation}

\newtheorem*{remuestion*}{Remark-Question}

\newtheorem*{remvention*}{Remark-Convention}
\newtheorem{prorem}[subsubsection]{Remark}

\newtheorem{proexample}[subsubsection]{Example}

\theoremstyle{remark}
\newtheorem*{note*}{Note}
\newtheorem*{notation*}{Notation}
\newtheorem*{question*}{Question}

\newtheorem*{questions*}{Questions}
\newtheorem*{rem*}{Remark} 
\DeclareMathOperator\Center{center}
\DeclareMathOperator\character{char}

\newcommand{\dUA}{\mscrD(U,\scrA)}

\newcommand{\exc}{\mscrE}
\newcommand{\excA}{\exc(\scrA)}
\newcommand{\excU}{\exc(U)}

\newcommand{\hatlocal}[2]{\hat{\mathcal{O}}_{#2,#1}}  

\DeclareMathOperator\In{In}

\newcommand{\iUA}{\mscrI(U,\scrA)}

\renewcommand{\kk}{\mathbbm{k}}
\newcommand{\Kstar}{\kk^*}
\newcommand{\Kstarn}{(\kk^*)^{n}}
\newcommand{\Kstarnn}[1]{(\kk^*)^{#1}}
\newcommand{\local}[2]{\mathcal{O}_{#2, #1}}  

\newcommand{\mult}[2]{\multonly{#1, \ldots, #2}}
\newcommand{\multsub}[3]{\mult{#1}{#2}_{#3}}
\newcommand{\multsubsup}[4]{\mult{#1}{#2}_{#3}^{#4}}
\newcommand{\multAzero}{\multzero{\scrA_1}{\scrA_n}}
\newcommand{\multfzero}{\multzero{f_1}{f_n}}
\newcommand{\multGammazero}{\multzero{\Gamma_1}{\Gamma_n}}
\newcommand{\multAiso}[1]{\multiso{\scrA_1}{\scrA_n}{#1}}
\newcommand{\multfiso}[1]{\multiso{f_1}{f_n}{#1}}
\newcommand{\multiso}[3]{\multsubsup{#1}{#2}{#3}{iso}}
\newcommand{\multisoonly}[2]{\multonlysubsup{#1}{#2}{iso}}
\newcommand{\multonly}[1]{(#1)}
\newcommand{\multonlysub}[2]{\multonly{#1}_{#2}}
\newcommand{\multonlysubsup}[3]{\multonly{#1}_{#2}^{#3}}

\newcommand{\multprimeonly}[1]{(#1)'}
\newcommand{\multprimeonlysubsup}[3]{\multprimeonly{#1}^{#3}_{#2}}

\newcommand{\multzero}[2]{\multsub{#1}{#2}{\origin}}
\newcommand{\multzerostar}[2]{\multsubsup{#1}{#2}{\origin}{*}}
\DeclareMathOperator\mv{MV}
\DeclareMathOperator\nd{ND}
\DeclareMathOperator\np{NP}
\newcommand{\origin}{0}
\newcommand{\rnonneg}{\rr_{\geq 0}}
\newcommand{\rnonnegg}[1]{(\rnonneg)^{#1}}
\newcommand{\rnnuperp}{\rr^n_{\nu^\perp}}
\newcommand{\rnstar}{(\rr^n)^*}
\newcommand{\rnnstar}[1]{(\rr^{#1})^*}
\newcommand{\tGammaOne}{\mscrT_{\Gamma,1}}
\newcommand{\ti}{T^I}
\newcommand{\tiA}{\ti_{\scrA}}
\newcommand{\tiGamma}{\ti_{\Gamma}}
\newcommand{\tii}[2]{T^{#1}_{#2}}
\newcommand{\touch}{\mscrT}
\newcommand{\touchUA}{\touch(U,\scrA)}

\newcommand{\xpp}[1]{X_{#1}}
\newcommand{\znonneg}{\zz_{\geq 0}}
\newcommand{\znonnegg}[1]{(\znonneg)^{#1}}
\newcommand{\znonnegk}{\znonnegg{k}}
\newcommand{\znonnegn}{\znonnegg{n}}
\newlist{defnlist}{enumerate}{3}
\setlist[defnlist,1]{label=(\alph*)}
\setlist[defnlist,2]{label=(\arabic*), ref=(\alph{defnlisti}.\arabic*)}
\setlist[defnlist,3]{label=(\roman*), ref=(\alph{defnlisti}.\arabic{defnlistii}.\roman*)}
\newlist{prooflist}{enumerate}{3}
\setlist[prooflist,1]{label=(\roman*)}
\setlist[prooflist,2]{label=(\alph*), ref=(\roman{prooflisti}.\alph*)}
\setlist[prooflist,3]{label=(\arabic*), ref=(\roman{prooflisti}.\alph{prooflistii}.\arabic*)}
\newcommand{\mscrD}{\mathscr{D}}
\newcommand{\mscrE}{\mathscr{E}}
\newcommand{\mscrI}{\mathscr{I}}
\newcommand{\mscrT}{\mathscr{T}}
\crefname{thm}{theorem}{theorems}
\crefname{proexample}{example}{examples}
\crefname{paragraph}{paragraph}{paragraphs}

\begin{document}

\begin{abstract}
The Bernstein-Kushnirenko theorem estimates the number of isolated solutions on a torus of generic systems of polynomials in terms of their Newton polytopes. This estimate is not sharp for ``degenerate'' cases, when the system has ``solutions at infinity''. In such cases it may be possible to obtain sharper estimates if more information is available about the solutions at infinity. Philippon and Sombra \cite{philippon-sombra} considered the case where (a variant of) ``Newton diagram'' of the polynomials along each point on an axis is known and gave a generically sharp estimate in terms of ``mixed integrals''. We discuss two alternative and arguably simpler approaches to Philippon and Sombra's problem which lead to two different generalizations of their estimate.
\end{abstract}

\maketitle

\section{Introduction}
\subsection{}
The number of isolated solutions of $n$ polynomials in $n$ variables depends only on their {\em Newton polytopes} (i.e.\ convex hull of all exponents with nonzero coefficients) provided the coefficients are generic. Bernstein's theorem\footnote{Kushnirenko \cite{kush-poly-milnor} treated the case that all polynomials are supported in the same polytope and Bernstein \cite{bern} removed this constraint on the supports. The formula provided by Bernstein's theorem is also known as the {\em BKK estimate} or {\em BKK bound} after Bernstein, Kushnirenko and Khovanskii.} \cite{bern} provides this estimate for the number of isolated solutions on the ``torus'' $\Kstarn$ (where $\kk$ is the underlying field, and $\Kstar := \kk \setminus \{0\}$) in terms of the ``mixed volume'' of their Newton polytopes. This estimate is not sharp when the system is ``degenerate'', i.e.\ has ``solutions at infinity'', and in that case additional information about the solutions at infinity may lead to a sharper estimate. Philippon and Sombra \cite{philippon-sombra} considered the case in which one knows the order of vanishing, or more generally, the ``directional Newton diagram'' (see \Cref{sec:extended-nd} for the definition) of each constituent polynomial with respect to each point on an axis, and gave an estimate in terms of a ``mixed integral'' of the support functions. They also considered a version of the problem where equations are considered on the product of $\Kstarn$ and a curve $Y$. While trying to understand their work, we stumbled upon a couple of simpler approaches to their problem. Our contribution is as follows:

\begin{itemize}
\item In the case that $Y$ is $\Kstar$ or $\kk$, we consider a simple reformulation of the problem in terms of a system of equations in an additional number of variables, and using the Bernstein-Kushnirenko theorem's extension to the affine space developed in \cite[Chapter X]{howmanyzeroes}, obtain an estimate in terms of mixed volumes. This also leads to the solution of a straightforward generalization of the problem to the case of (arbitrary open subsets of) $\Kstarn \times \kk^k$ for all $k \geq 1$. \\

\item Since the Bernstein-Kushnirenko bound is precisely the intersection product of the divisors associated to the given polynomials on the associated toric variety, a natural approach to Philippon and Sombra's problem is to estimate the difference between the Bernstein-Kushnirenko estimate and the actual number of solutions by estimating the ``excess intersection number'' which, according to the general philosophy of Bernstein-Kushnirenko theory, should be generically computable from the ``Newton diagrams along the points on $Y$''. Our second approach follows this path. This approach is closer to that of Philippon and Sombra \cite{philippon-sombra} and, as in their case, extends to systems of equations on $\Kstarn \times Y$ for an arbitrary curve $Y$, and leads to a slight generalization of their result. \\

\item For each formulation we provide a Bernstein-Kushnirenko type necessary and sufficient criterion characterizing the systems which attain the generic estimate. 

\end{itemize}

In particular, these approaches lead to two different expressions of the same number which Philippon and Sombra expressed as a sum of mixed integrals. It turns out (see \Cref{rem:ps:mv}) e.g.\ that
\begin{itemize}
\item for the case of $Y = \kk$ (respectively, $\kk^*$), Philippon and Sombra's estimate can be expressed as a linear combination of $k+1$ mixed volumes, where $k$ is the number of distinct $\lambda \in \kk$ (respectively, $\kk^*$) such that $y-\lambda$ (where $y$ is the coordinate on $Y$) divides precisely one of the polynomials in the system;
\item in particular, if all the polynomials are ``primitive'' (i.e.\ not divisible by $y-\lambda$ for any $\lambda \in \kk$), then the sum of $(n+1)$-dimensional {\em mixed integrals} over $\pp^1$ from \cite[Theorem 1.2]{philippon-sombra} is equal to a single {\em mixed volume} of associated (higher dimensional) polytopes .
\end{itemize}

\subsection{}
In \Cref{sec:lift} we state Philippon and Sombra's problem and present our first solution. The second approach is presented in \Cref{sec:alter}. In the appendices we recall necessary background information about extensions of Bernstein's theorem to the affine space. The proof of the formula and non-degeneracy conditions for equations on a product of the torus and a curve is also placed in the appendix (\Cref{sec:ps:22:iff}) due to its length and technicality (although the arguments are more or less standard).

\subsection{}
The notion of ``directional Newton diagram along an axis'' extends readily to the case of directional Newton diagrams along a ``coordinate subspace''. We place the main technical ingredient (\Cref{thm:mult0:t}) used in our second approach, which is in fact a simple counting argument used implicitly in the proof of Bernstein's theorem, in this general framework of ``higher dimensional bases'', i.e.\ products of the form $\Kstarn \times W$, where $W$ is an arbitrary nonsingular variety. It would be an interesting problem to find natural extensions of Philippon and Sombra's problem to this context.

\subsection{}
No AI or LLM was used for any aspect of this work except for the computation of the mixed volumes in \Cref{ex:ps:1,ex:ps:1:3d,ex:ps:2:3d} (which, with some additional effort, could have been done in Sage or some other existing computer algebra program) and checking for typos after we submitted the first version to arXiv.


\section{Philippon and Sombra's problem - solution by lifting to higher dimensions} \label{sec:lift}
\subsection{} \label{sec:extended-nd}
Throughout this article $\kk$ denotes a fixed algebraically closed field. Given $f = \sum_{\alpha \in \zz^n} f_{\alpha}(y) x^\alpha \allowbreak \in \allowbreak R := \kk[y][x_1, x_1^{-1}, \ldots, x_n, x_n^{-1}]$ and $\lambda \in \pp^1$, the {\em extended directional Newton diagram of $f$ with respect to $\lambda$} is
\begin{align*}
\nd^+_\lambda(f) := \text{convex hull of}\ \{(\alpha, \ord_\lambda(f_\alpha)) + (0, \ldots, 0, \epsilon): \epsilon \geq 0,\ f_\alpha \not\equiv 0\}
\end{align*}
Note that when $\lambda = \infty \in \pp^1$, then $\ord_\lambda(f_\alpha) = -\deg(f_\alpha)$. The {\em directional Newton diagram $\nd_\lambda(f)$ of $f$ with respect to $\lambda$} is the union of compact faces of $\nd^+_\lambda(f)$.

\begin{center}
\begin{figure}[h]
\def\colorone{blue}
\def\colortwo{red}
\begin{tikzpicture}[
    scale=0.45,
	dot/.style = {
      draw,
      fill,
      circle,
      inner sep = 0pt,
      minimum size = 3pt,
    }
    ]
\def\colorzero{blue}
\def\colorzeroone{blue}
\def\colorzerotwo{yellow}
\def\shiftone{6}
\def\opazero{0.5}
\def\opazerotwo{0.25}
\def\tx{1}
\def\ty{-1}
\def\gridx{3.5}
\def\gridy{4.5}
\def\picfontsize{\small}

\draw [gray,  line width=0pt] (-0.5,-0.5) grid (\gridx,\gridy);
\draw [thick, <->] (0,\gridy) |- (\gridx,0);
\draw[\colorone] (0,\gridy) -- (0,0) -- (1,0) -- (2,1) -- (2,\gridy);
\fill[\colorzeroone, opacity=\opazero ] (0,\gridy) -- (0,0) -- (1,0) -- (2,1) -- (2,\gridy) -- cycle;
\draw[ultra thick, \colortwo] (0,0) -- (1,0) -- (2,1);
\draw (\tx,\ty) node {\picfontsize $\lambda = 0$};

\begin{scope}[shift={(2*\shiftone,0)}]
	\draw [gray,  line width=0pt] (-0.5,-0.5) grid (\gridx,\gridy);
	\draw [thick, <->] (0,\gridy) |- (\gridx,0);
	\draw[\colorone] (0,\gridy) -- (0,1) -- (2,0) -- (2,\gridy);
    \fill[\colorzeroone, opacity=\opazero ] (0,\gridy) --  (0,1) -- (2,0) -- (2,\gridy) -- cycle;
    \draw[ultra thick, \colortwo] (0,1) -- (2,0);
    \draw (\tx,\ty) node {\picfontsize $\lambda = 1$};
\end{scope}

\def\shifty{3}
\begin{scope}[shift={(\shiftone,0)}]
	\draw [gray,  line width=0pt] (-0.5,-0.5) grid (\gridx,\gridy);
    \draw [thick, <->] (0,\gridy) |- (\gridx,\shifty);
    \draw[\colorone] (0,\gridy) -- (0,-1+\shifty) -- (1,-2+\shifty) -- (2,-1+\shifty) -- (2,\gridy);
    \fill[\colorzerotwo, opacity=\opazerotwo ] (0,\gridy) -- (0,-1+\shifty) -- (1,-2+\shifty) -- (2,-1+\shifty) -- (2,\gridy) -- cycle;
    \draw[ultra thick, \colortwo] (0,-1+\shifty) -- (1,-2+\shifty) -- (2,-1+\shifty);
    \draw (\tx,\ty) node {\picfontsize $\lambda = \infty$};
\end{scope}

\begin{scope}[shift={(3*\shiftone,0)}]
	\draw [gray,  line width=0pt] (-0.5,-0.5) grid (\gridx,\gridy);
	\draw [thick, <->] (0,\gridy) |- (\gridx,0);
	\draw[\colorone] (0,\gridy) -- (0,0) -- (2,0) -- (2,\gridy);
    \fill[\colorzerotwo, opacity=\opazerotwo ] (0,\gridy) --  (0,0) -- (2,0) -- (2,\gridy) -- cycle;
    \draw[ultra thick, \colortwo] (0,0) -- (2,0);
    \draw (\tx,\ty) node {\picfontsize $\lambda \not\in \{0, 1, \infty\}$};
\end{scope}

\begin{scope}[shift={(4*\shiftone,0)}]
	\draw [gray,  line width=0pt] (-0.5,-0.5) grid (\gridx,\gridy);
	\draw [thick, <->] (0,\gridy) |- (\gridx,0);
    \fill[\colorzeroone, opacity=\opazero] (0,\gridy) --  (0,0) -- (1,0) -- (2,1) -- (2,\gridy) -- cycle;
    \fill[\colorzerotwo, opacity=\opazerotwo] (0,-0.5) --  (0,1) -- (1,2) -- (2,1) -- (2,-0.5) -- cycle;
    \draw[ultra thick, \colortwo] (0,0) -- (1,0) -- (2,1) -- (1,2) -- (0,1) -- (0,0);
    \draw (\tx,\ty) node {\picfontsize $\np(f)$};
\end{scope}

\end{tikzpicture}

\caption{Directional Newton diagrams (in \colortwo) and extended directional Newton diagrams of $f$ from \Cref{ex:nd} at different points of the $y$-axis. The Newton polytope of $f$ is the intersection of $\nd^+_0(f)$ and the reflection of $\nd^+_\infty(f)$ about the $x$-axis.} \label{fig:nd}
\end{figure}
\end{center}

\begin{example} \label{ex:nd}
Consider $f:= (y-1) + (y-1)^2x - 3yx^2 \in \kk[x,y]$. This is one of the polynomials from an example considered in \cite{philippon-sombra}. \Cref{fig:nd} shows the extended directional Newton diagrams of $f$ at different points on the $y$-axis and its Newton polytope.
\end{example}

\begin{center}
\begin{figure}[htp]
\def\colorone{blue}
\def\colortwo{red}
\def\colorthree{yellow}
\def\colorfour{cyan}
\def\colorfive{green}
\def\viewx{120}
\def\viewy{45}
\begin{tikzpicture}[scale=0.45]
\pgfplotsset{every axis title/.append style={at={(0,-0.2)}}, view={\viewx}{\viewy}, axis lines=middle, enlargelimits={upper}}
\def\colorzero{blue}
\def\colorzeroone{blue}
\def\colorzerotwo{yellow}
\def\shiftone{7.5}
\def\opazero{0.5}
\def\opaone{0.75}
\def\tx{2}
\def\ty{-0.5}
\def\gridx{3.5}
\def\gridy{4.5}
\def\picfontsize{\small}

\begin{scope}
\begin{axis}
	\addplot3[fill=\colorfive,opacity=\opaone] coordinates{(0,0,3) (1,0,2) (0,3,5) (0,0,3)};
	\addplot3[fill=\colorfour,opacity=\opazero] coordinates{(1,0,2) (3,0,2) (3,3,5) (0,3,5) (1,0,2)};
\end{axis}
\draw (\tx,\ty) node {\picfontsize $\lambda = 1$};
\end{scope}

\begin{scope}[shift={(\shiftone,0)}]
\begin{axis}
	\addplot3[fill=\colorfive,opacity=\opaone] coordinates{(0,0,2) (3,3,0) (0,3,0) (0,0,2)};
    \addplot3[fill=\colorfour,opacity=\opazero] coordinates{(0,0,2) (3,0,3) (3,3,0) (0,0,2)};
\end{axis}
\draw (\tx,\ty) node {\picfontsize $\lambda = -1$};
\end{scope}

\begin{scope}[shift={(2*\shiftone,0)}]
\begin{axis}
    \addplot3[fill=\colorone,opacity=\opazero] coordinates{(0,0,-5) (3,0,-5) (3,3,-5) (0,3,-5) (0,0,-5)};
\end{axis}
\draw (\tx,\ty) node {\picfontsize $\lambda = \infty$};
\end{scope}

\begin{scope}[shift={(3*\shiftone,0)}]
\begin{axis}
	\addplot3[fill=\colortwo,opacity=\opazero] coordinates{(0,0,0) (3,0,0) (3,3,0) (0,3,0) (0,0,0)};
\end{axis}
\draw (\tx,\ty) node {\picfontsize $\lambda \not\in \{1, -1, \infty\}$};
\end{scope}

\end{tikzpicture}

\caption{Directional Newton diagrams of $f$ from \Cref{ex:nd:3d}.} \label{fig:nd:3d}
\end{figure}
\end{center}

\begin{example} \label{ex:nd:3d}
Let $f:= (y-1)^2((y-1)(y+1)^2 + (y+1)^3(x_1 + x_1^3) + (y-1)^3(x_2^3 + x_1^3x_2^3)) \in \kk[x_1, x_2,y]$. The directional Newton diagrams of $f$ at different points on the $y$-axis are given in \Cref{fig:nd:3d} and the Newton polytope of $f$ is the rectangular cuboid shown in \Cref{fig:nd:3d:np}.
\end{example}

\begin{center}
\begin{figure}[htp]
\def\colorone{blue}
\def\colortwo{red}
\def\colorthree{yellow}
\def\colorfour{cyan}
\def\colorfive{green}
\def\viewx{120}
\def\viewy{45}
\begin{tikzpicture}[scale=0.6]
\pgfplotsset{every axis title/.append style={at={(0,-0.2)}}, view={\viewx}{\viewy}, axis lines=middle, enlargelimits={upper}}
\def\colorzero{blue}
\def\colorzeroone{blue}
\def\colorzerotwo{yellow}
\def\shiftone{7.5}
\def\opazero{0.5}
\def\opaone{0.75}
\def\tx{2}
\def\ty{-0.5}
\def\gridx{3.5}
\def\gridy{4.5}
\def\picfontsize{\small}

\begin{scope}
\begin{axis}


    \addplot3[fill=\colorthree,opacity=\opazero] coordinates{(3,0,5) (3,0,0) (3,3,0) (3,3,5) (3,0,5)};
    \addplot3[fill=\colorfour,opacity=\opazero] coordinates{(0,0,5) (3,0,5) (3,3,5) (0,3,5) (0,0,5)};
    \addplot3[fill=\colorfive,opacity=\opazero] coordinates{(0,3,0) (0,3,5) (3,3,5) (3,3,0) (0,3,0)};
\end{axis}
\end{scope}

\end{tikzpicture}

\caption{Newton polytope of $f$ from \Cref{ex:nd:3d}.} \label{fig:nd:3d:np}
\end{figure}
\end{center}

\begin{rem}
Note that our convention for $\nd^+_\lambda(f)$ is slightly different from the figure considered by Philippon and Sombra \cite{philippon-sombra} who take $-\ord_\lambda(f_\alpha)$ as the last coordinate. The difference in convention reflects the difference between points of view: if $f$ is treated as a regular function on $\Kstarn$ and the points on the $y$-axis are treated as ``points at infinity'', then it is natural to treat an exponent of $y$ as a measure of ``growth at infinity''; on the other hand if we treat $f$ as a regular function on $\kk^n$, then we are concerned with behaviour local to points on $y$-axis, and it is more natural to treat the exponents as orders of vanishing.
\end{rem}

\begin{problem}[Philippon and Sombra \cite{philippon-sombra}] \label{prob:ps}
Given $f_1, \ldots, f_{n+1} \in R$, compute the number of isolated solutions on $\Kstarn \times \kk$ of generic $g_1, \ldots, g_{n+1} \in R$ such that $\nd^+_\lambda(g_i) \subseteq \nd^+_\lambda(f_i)$ for all $\lambda \in \pp^1$. Characterize the systems achieving this number.
\end{problem}

\subsection{Philippon and Sombra's problem revisited}
We now reformulate \Cref{prob:ps} based on a couple of immediate observations. Recall that the {\em Newton polytope} $\np(f)$ of $f \in R$ is the convex hull of all exponents $(\alpha,\beta) \in \rr^{n+1}$ such that the coefficient of $x^\alpha y^\beta$ in $f$ is nonzero. The proposition below compiles a few observations which are straightforward to verify. E.g.\ its first assertion is an immediate consequence of the observation that $\np(f)$ is the intersection of $\nd^+_0(f)$ and the reflection of $\nd^+_\infty(f)$ about the $x$-axis (see \Cref{fig:nd}).

\begin{proprop} \label{prop:ps:np:0}
Pick $f \in R$.
\begin{enumerate}
\item The following are equivalent for $g \in R$:
\begin{enumerate}
\item $\nd^+_\lambda(g) \subseteq \nd^+_\lambda(f)$ for both $\lambda = 0$ and $\lambda = \infty$,
\item $\np(g) \subseteq \np(f)$.
\end{enumerate}
\item Let $\alpha \in \zz^n$ such that the coefficient $f_\alpha(y)$ of $x^\alpha$ in $f$ is nonzero. For each $\lambda \in \kk$, let $m_\lambda$ be the smallest integer such that $(\alpha, m_\lambda) \in \nd^+_\lambda(f)$. Then
\begin{enumerate}
\item there are finitely many $\lambda$ such that $m_\lambda > 0$;
\item the following are equivalent for $g \in \kk[y]$:
\begin{enumerate}
\item $\nd^+_\lambda(g(y)x^\alpha) \subseteq \nd^+_\lambda(f)$ for all $\lambda \in \kk = \pp^1 \setminus \{\infty\}$,
\item $g = \prod_\lambda (y-\lambda)^{m_\lambda}g'$ for some $g' \in \kk[y]$. \qed
\end{enumerate}
\end{enumerate}
\end{enumerate}
\end{proprop}

\subsubsection{} \label{setup:ps:1}
Based on \Cref{prop:ps:np:0}, \Cref{prob:ps} can be reformulated as follows: assume we are given
\begin{prooflist}
\item finite subsets $\scrA_i$ of $\zz^n$, $i = 1, \ldots, n+1$,
\item finitely many distinct elements $\lambda_1, \ldots, \lambda_l \in \kk^*$,
\item fixed polynomials
\begin{align*}
\phi_{i,\alpha}(y) &= \prod_{j = 1}^l (y-\lambda_j)^{m_{i,\alpha, j}},\qquad \alpha \in \scrA_i
\end{align*}
which are products of factors of the form $y-\lambda_j$, and
\item integers $c_{i, \alpha} \leq d_{i,\alpha}$ for all $\alpha \in \scrA_i$ and $i = 1, \ldots, n+1$.
\end{prooflist}
Let $\scrL_i$ be the set of all Laurent polynomials of the form $\sum_{\alpha \in \scrA_i} \phi_{i,\alpha}(y) \psi_{i,\alpha}(y)x^\alpha$ where $\psi_{i,\alpha}$ are arbitrary polynomials in $y$ which are linear combinations of $y^k$ for $c_{i,\alpha} \leq k \leq d_{i,\alpha}$ (in particular $\psi_{i, \alpha} = 0$ if $d_{i, \alpha} < 0$).

\begin{proproblem} \label{prob:ps:1}
Compute the number of isolated solutions of generic $g_1, \ldots, g_{n+1} \in R$ such that $g_i \in \scrL_i$, $i = 1, \ldots, n+1$. Characterize the systems which attain this number.
\end{proproblem}

\subsubsection{} \label{sec:eq:ps:1}
Let $U$ be an open subset of $\kk^{n+1}$. Then the number $\multiso{\scrL_1}{\scrL_{n+1}}{U}$ of isolated solutions on $U \subseteq \kk^{n+1}$ of generic $g_i \in \scrL_i$, $i = 1, \ldots, n+1$, is equal to the number of isolated solutions on $U \times \kk^l$ of the following system of equations:
\begin{align}
\begin{split}
z_j - (y - \lambda_j)
    &= 0,\qquad j = 1, \ldots, l, \\
\hat g_i
    := \sum_{\alpha \in \scrA_i} (\prod_{j=1}^l z_j^{m_{i,\alpha, j}}) \psi_{i,\alpha}(y)x^\alpha
    &= 0, \qquad i = 1, \ldots, n+1.
\end{split} \label{eq:ps:1}
\end{align}
where the $z_j$ are new variables, and $\psi_{i, \alpha}$ are {\em generic} linear combinations of $y^k$ for $c_{i,\alpha} \leq k \leq d_{i,\alpha}$. This observation, combined with the extension of Bernstein-Kushnirenko theorem to the affine space developed in \cite[Chapter X]{howmanyzeroes}, immediately yields the solution to \Cref{prob:ps:1} described in the following result. First we recall (from \Cref{sec:newton:0,sec:newton:1}) some notation used in its statement: we write $[n+l+1]$ for the set $\{1, \ldots, n+l+1\}$, and for $I \subseteq [n+l+1]$, we write $k^{I}$, where $k$ is a field, for the $|I|$-dimensional coordinate subspace $\{(u_1, \ldots, u_{n+l+1}) \in k^{n+l+1}: x_i =  0\ \text{if}\ i \not\in I\}$ of $k^{n+l+1}$. By $\pi_I: k^{n+l+1} \to k^I$ we denote the natural projection in the coordinates indexed by $I$.

\begin{prothm} \label{thm:ps:1}
Let $\scrQ_j$, $j = 1, \ldots, n+l+1$, be the Newton polytopes of the Laurent polynomials in $(x_1, \ldots, x_n, y, z_1, \ldots, z_l)$ from the system \eqref{eq:ps:1} of equations above. Let $\scrQ := (\scrQ_1, \ldots, \scrQ_{n+l+1})$. Then
\begin{align}
\begin{split}
\multiso{\scrL_1}{\scrL_{n+1}}{U}
    &= \multiso{\scrQ_1}{\scrQ_{n+l+1}}{U \times \kk^l}
    \\
	&= \sum_{I \in \touch}
							\mv_{|I|}(\scrQ_{j_1} \cap \rr^I, \ldots, \scrQ_{j_{|I|}} \cap \rr^I)
    \\
    &\qquad \qquad \quad
							\times
							\multzero{\nd(\pi_{[n+l+1]\setminus I}(\scrQ_{j'_1}))}{\nd(\pi_{[n+l+1]\setminus I}(\scrQ_{j'_{n+l+1-|I|}}))}
\end{split} \label{eq:sol:ps:1}
\end{align}
where
\begin{itemize}
\item $\mv_{|I|}$ denotes the $|I|$-dimensional {\em mixed volume} (see \Cref{notation:mv}) and $\nd$ denotes {\em Newton diagram} (see \Cref{notation:nd}),
\item $\touch$ is the collection of all $I \subseteq [n+l+1]$ such that
\begin{prooflist}
\item $\kk^I \cap (U \times \kk^l) \neq \emptyset$ (or equivalently, $\kk^{I \cap [n+1]} \cap U \neq \emptyset$),
\item the number of elements in $\ti_\scrQ := \{j: \scrQ_j \cap \rr^I \neq \emptyset\}$ is precisely $|I|$,
\item there is no $\tilde I \supseteq I$ such that $|\tii{\tilde I}{\scrQ}| < |\tilde I|$;
\end{prooflist}
\item for each $I \in \touch$, $j_1 , \ldots, j_{|I|}$ are the elements of $\ti_\scrQ$, and $j'_1, \ldots, j'_{n+l+1-|I|}$ are the elements of $[n+l+1]\setminus \ti_\scrQ$, and
\item $\multzero{\cdot}{\cdot}$ is the generic intersection multiplicity at the origin from \Cref{thm:mult0}.
\end{itemize}
If $\multiso{\scrL_1}{\scrL_{n+1}}{U} > 0$, then for $g_i \in \scrL_i$, $i = 1, \ldots, n+1$, the following are equivalent:
\begin{enumerate}
\item $\multiso{g_1}{g_{n+1}}{U} = \multiso{\scrL_1}{\scrL_{n+1}}{U}$.
\item the polynomials from the system \eqref{eq:ps:1} of equations are $(U \times \kk^l, \scrQ)$-non-degenerate according to the definition in \Cref{sec:affine-bkk:nondeg}.
\end{enumerate}
\end{prothm}

\begin{proof}
This follows immediately from \Cref{thm:affine-bkk,thm:affine-bkk:nondeg}.
\end{proof}

\begin{procor} \label{rem:ps:mv}
Let $\Lambda^*$ be the subset of all $\lambda \in \kk$ such that $y - \lambda$ divides precisely one of the $f_i$, say $f_{i_\lambda}$. Then
\begin{align*}
\multiso{\scrL_1}{\scrL_{n+1}}{\Kstarn \times \kk}
    &= \mv_{n+l+1}(\scrQ_1, \ldots, \scrQ_{n+l+1}) \\
    &\qquad
    + \sum_{\lambda \in \Lambda^*} \ord_{y-\lambda}(f_{i_\lambda})
            \times \mv_{n+l}(\scrQ_{1, \lambda}, \ldots, \hat \scrQ_{l+i_\lambda, \lambda}, \ldots, \scrQ_{n+l+1, \lambda})
    \\
\multiso{\scrL_1}{\scrL_{n+1}}{\Kstarnn{n+1}}
    &= \mv_{n+l+1}(\scrQ_1, \ldots, \scrQ_{n+l+1}) \\
    &\qquad
    + \sum_{\lambda \in \Lambda^* \cap \kk^*} \ord_{y-\lambda}(f_{i_\lambda})
            \times \mv_{n+l}(\scrQ_{1, \lambda}, \ldots, \hat \scrQ_{l+i_\lambda, \lambda}, \ldots, \scrQ_{n+l+1, \lambda})
\end{align*}
where $\scrQ_{i, \lambda} := \scrQ_i \cap \rr^{[n+l+1] \setminus \{n+1 + j_\lambda\}}$, $i = 1, \ldots, n+l+1$, and
\begin{align*}
j_\lambda
    &=
    \begin{cases}
    0
        & \text{if}\ \lambda = 0,
    \\
    \text{the unique $j$ such that $z_j = y - \lambda$ is an equation in the system \eqref{eq:ps:1}}
        &\text{if}\ \lambda \neq 0.
    \end{cases}
\end{align*}

 In particular, if all the $f_i$ are {\em primitive}, i.e.\ not divisible by $y-\lambda$ for any $\lambda \in \kk$, then
\begin{align*}
\multiso{\scrL_1}{\scrL_{n+1}}{\Kstarn \times \kk}
    = \multiso{\scrL_1}{\scrL_{n+1}}{\Kstarnn{n+1}}
    = \mv_{n+l+1}(\scrQ_1, \ldots, \scrQ_{n+l+1})
\end{align*}
\end{procor}

\begin{proof}
Consider the case of $U = \Kstarn \times \kk$ in \Cref{thm:ps:1}. Then the first defining condition for $\touch$ from \Cref{thm:ps:1} implies that, if $I \in \touch$ then $I \cap [n+1] \supseteq [n]$, i.e.\ $I \cap [n+1]$ is either $[n]$ or $[n+1]$. On the other hand, since the Newton polytope $\scrQ_j$ of each ``new polynomial'' $z_j - (y - \lambda_j)$ contains the origin, each of these $\scrQ_j$ intersects $\rr^I$, and the corresponding $j$ is in $\ti_\scrQ$. This implies that the mixed volume term $\mv_I(\scrQ) := \mv(\scrQ_{j_1} \cap \rr^I, \ldots, \scrQ_{j_{|I|}} \cap \rr^I)$ from identity \eqref{eq:sol:ps:1} is zero if
\begin{itemize}
\item there is $j$ such that $\scrQ_j \cap \rr^I$ is the origin,
\item or if there are two distinct $j$ such that $\scrQ_j \cap \rr^I$ are segments on the $y$-axis.
\end{itemize}
It follows from these observations that if $I \in \touch$ is such that $\mv_I(\scrQ)$ is nonzero, then the only possibilities are:
\begin{prooflist}
\item $I = [n+l+1]$, or
\item \label{cond:ps:non-mv} there is $j^*$, $1 \leq j^* \leq l+1$, such that $I = [n+l+1] \setminus \{n+j^*\}$, and there is a unique $i^*$, $1 \leq i^* \leq n+1$, such that $\np(\hat g_{i^*}) \cap \rr^I = \emptyset$ (where $\hat g_i$ are from identity \eqref{eq:ps:1}).
\end{prooflist}
In the formulation of \Cref{prob:ps}, condition \ref{cond:ps:non-mv} translates to the following condition: there is $\lambda \in \kk$ such that $y-\lambda$ divides $f_{i_\lambda}$ for a unique $i_\lambda$. The result follows immediately.
%
\end{proof}

\begin{proexample}[cf.\ {\cite[Section 7.1]{philippon-sombra}}] \label{ex:ps:1}
Consider the system of equations $f_1 = f_2 = 0$, where
\begin{align*}
f_1 &:= (y-1) + (y-1)^2x - 3yx^2, \\
f_2 &:= -7(y-1) + (y-1)^2x + 3yx^2
\end{align*}
Both $f_i$ have the same Newton polytope pictured in \Cref{fig:nd}, and the Bernstein-Kushnirenko estimate for $\multisoonly{f_1, f_2}{\Kstarnn{2}}$ is two times the area of $\np(f_1)$ , i.e.\ $2 \times 5/2 = 5$. However, the Bernstein-Kushnirenko estimate is {\em not} sharp, since e.g.\ the initial forms of the $f_i$ corresponding to the weighted order with weight $1$ for $x$ and $0$ for $y$ are $y-1$ and $-7(y-1)$, which clearly have common zeros in $\Kstarnn{2}$, and thus violate the relevant non-degeneracy condition. To estimate the number of solutions using \Cref{thm:ps:1}, consider the corresponding ``lifted system'':
\begin{align*}
z - (y-1)           &= 0 \\
z + z^2x - 3yx^2    &= 0 \\
-7z + z^2x + 3yx^2  &= 0
\end{align*}
Corresponding Newton polytopes $\scrQ_j$, provided $\character(\kk) \not\in \{3,7\}$, are depicted in \Cref{fig:ex:ps:1}. Since the $f_i$ are primitive, it then follows from \Cref{rem:ps:mv} that
\begin{align*}
\multisoonly{f_1, f_2}{\Kstarnn{2}}
    \leq
\multisoonly{f_1, f_2}{\Kstar \times \kk}
    \leq \mv_3(\scrQ_1, \scrQ_2, \scrQ_3)
    = 3
    < 5
\end{align*}
It is not hard to see that if $\character(\kk) \not\in \{2, 3,7\}$, then the lifted system satisfies the non-degeneracy condition from \Cref{thm:ps:1}, so that $\multisoonly{f_1, f_2}{\Kstarnn{2}} = \multisoonly{f_1, f_2}{\Kstar \times \kk} = 3$, which agrees with the computation from \cite[Section 7.1]{philippon-sombra}. We compute this number again by another method in \Cref{ex:ps:2}.
\end{proexample}

\def\shiftone{7.5}
\def\colorzero{blue}
\def\opazero{0.5}
\def\viewx{75}
\def\viewy{30}
\def\titlex{1}
\def\titley{-1}

\begin{figure}[htp]
\begin{center}
\begin{tikzpicture}[scale=0.6]
\pgfplotsset{every axis/.append style = {view={\viewx}{\viewy}, axis lines=middle, enlargelimits={upper}}}
\begin{scope}
\begin{axis}
	\addplot3[fill=\colorzero,opacity=\opazero] coordinates{(0,0,0) (0,1,0) (0,0,1)};
\end{axis}
\draw (\titlex,\titley) node {$\scrQ_1$};
\end{scope}

\begin{scope}[shift={(\shiftone,0)}]
\begin{axis}
	\addplot3[fill=\colorzero,opacity=\opazero] coordinates{(0,0,1) (1,0,2) (2,1,0)};
\end{axis}
\draw (\titlex,\titley) node {$\scrQ_2 = \scrQ_3$};
\end{scope}

\end{tikzpicture}
\end{center}
\caption{Newton polytopes of the lifted polynomials from \cref{ex:ps:1} (provided $\character(\kk) \not\in \{3,7\}$).} \label{fig:ex:ps:1}
\end{figure}

\begin{proexample} \label{ex:ps:1:3d}
Now consider the system of equations $f_1 = f_2 = f_3 = 0$, where
\begin{align*}
f_1 &:= (y-1)^2((y-1)(y+1)^2 + (y+1)^3(x_1 + x_1^3) + (y-1)^3(x_2^3 + x_1^3x_2^3)), \\
f_2 &:= (y+1)^2((y-1)^3 + 2(y-2)^3(x_1 + 2x_1^3) + 8(y-1)(y-2)^2(x_2^3 + 2x_1^3x_2^3)), \\
f_3 &:= y^2(y^2-1)((y-3)^3(1 + 7x_1^3) + (y-5)^3(11x_2^3 + 13x_1^3x_2^3))
\end{align*}
The Newton polytope of each $f_i$ is a translation of the rectangular cuboid $\scrP$ pictured in \Cref{fig:nd:3d:np}. The Bernstein-Kushnirenko estimate is:
\begin{align*}
\multisoonly{f_1,f_2,f_3}{\Kstarnn{3}}
    &\leq 3! \times \vol_3(\scrP)
    = 6 \times 3 \times 3 \times 5
    = 270
\end{align*}
The corresponding estimate for $\kk^3$ and $\Kstarnn{2} \times \kk$ (see \Cref{thm:affine-bkk}) is:
\begin{align*}
\multisoonly{f_1,f_2,f_3}{\kk^3}
    &= \multisoonly{f_1,f_2,f_3}{\Kstarnn{2} \times \kk} \\
    &\leq 3! \times \vol_3(\scrP) + \ord_y(f_3) \times 2! \times \vol_2(\scrP \cap (\rr^2 \times \{0\})) \\
    &= 6 \times 3 \times 3 \times 5 + 2 \times 2 \times 3 \times 3
    = 306
\end{align*}
Now we use \Cref{thm:ps:1} and consider the lifted system:
\begin{align*}
z_1 - (y-1)
    &= 0 \\
z_2 - (y+1)
    &= 0 \\
z_1^2(z_1z_2^2 + z_2^3(x_1 + x_1^3) + z_1^3(x_2^3 + x_1^3x_2^3))
    &= 0 \\
z_2^2(z_1^3 + 2(y-2)^3(x_1 + 2x_1^3) + 8z_1(y-2)^2(x_2^3+2x_1^3x_2^3))
    &= 0 \\
y^2z_1z_2((y-3)^3(1 + 7x_1^3) + (y-5)^3(11x_2^3 + 13x_1^3x_2^3))
    &= 0
\end{align*}
Denote the Newton polytopes respectively as $\scrQ_1, \ldots, \scrQ_5$. It follows from \Cref{thm:ps:1} and \Cref{rem:ps:mv} that
\begin{align*}
\multisoonly{f_1, f_2, f_3}{\Kstarnn{3}}
    &= \mv_5(\scrQ_1, \ldots, \scrQ_5) = 150 \\
\multisoonly{f_1, f_2, f_3}{\kk^3}
    &= \multisoonly{f_1, f_2, f_3}{\Kstarnn{2} \times \kk} \\
    &= \mv_5(\scrQ_1, \ldots, \scrQ_5) + \ord_y(f_3) \times \mv_4(\scrQ_{1,0}, \ldots, \scrQ_{4,0}) \\
    &= 150 + 36
    = 186
\end{align*}
where the $\scrQ_{i,0}$ are the intersection of the $\scrQ_i$ with the $4$-dimensional coordinate hyperplane spanned by $x_1, x_2, \allowbreak z_1, \allowbreak z_2$ (the mixed volume calculations were done using Claude). We compute these numbers by another method in \Cref{ex:ps:2:3d}.
\end{proexample}

\subsection{A generalization of Philippon and Sombra's problem}
The set up from \Cref{setup:ps:1} has a straightforward generalization to systems in $n+k$ variables, $k \geq 1$: assume we are given
\begin{prooflist}
\item finite subsets $\scrA_i$ of $\zz^n$ for $i = 1, \ldots, n+k$,
\item finite subsets $\scrB_j$ of $\znonnegk$ for $j = 1, \ldots, l$,
\item nonnegative integers $m_{i,\alpha,j}$ for $i = 1, \ldots, n+k$ and $\alpha \in \scrA_i$ and $j = 1, \ldots, l$,
\item finite subsets $\scrC_{i,\alpha}$ of $\znonnegk$ for $i = 1, \ldots, n+k$ and $\alpha \in \scrA_i$.
\end{prooflist}
Let $\scrL_i$ be the set of all Laurent polynomials in $\kk[x_1, x_1^{-1}, \ldots, x_n, x_n^{-1}, y_1, \ldots, y_k]$ of the form
\begin{align*}
g_i := \sum_{\alpha \in \scrA_i} (\prod_{j=1}^l \phi_j(y)^{m_{i,\alpha,j}}) \psi_{i,\alpha}(y)x^\alpha
\end{align*}
where $\phi_j, \psi_{i,\alpha}$ are polynomials in $y := (y_1, \ldots, y_k)$ such that $\supp(\phi_j) \subseteq \scrB_j$ and $\supp(\psi_{i,\alpha}) \allowbreak \subseteq \allowbreak \scrC_{i,\alpha}$.

\begin{proproblem} \label{prob:ps:12}
In the above set up, compute $\multiso{\scrL_1}{\scrL_{n+k}}{U}$ for an open subset $U$ of $\kk^{n+k}$, and characterize the systems $(g_i \in \scrL_i)_i$ which attain this number.
\end{proproblem}

\begin{prothm} \label{thm:ps:12}
Consider the following system of equations:
\begin{align}
\begin{split}
z_j - \phi_j(y)
    &= 0,\qquad j = 1, \ldots, l, \\
\sum_{\alpha \in \scrA_i} (\prod_{j =1}^l z_j^{m_{i,\alpha, j}}) \psi_{i,\alpha}(y)x^\alpha
    &= 0, \qquad i = 1, \ldots, n+k.
\end{split} \label{eq:ps:12}
\end{align}
Let $\scrQ_j$, $j = 1, \ldots, n+k+l$, be the Newton polytopes of the Laurent polynomials in $(x_1, \ldots, x_n, \allowbreak y_1, \ldots, y_k, \allowbreak z_1, \ldots, z_l)$ from the above system \eqref{eq:ps:12} of equations. Then
\begin{align*}
\multiso{\scrL_1}{\scrL_{n+k}}{U}
    &= \multiso{\scrQ_1}{\scrQ_{n+k+l}}{U \times \kk^l}
    \\
	&= \sum_{I \in \touch}
							\mv_{|I|}(\scrQ_{j_1} \cap \rr^I, \ldots, \scrQ_{j_{|I|}} \cap \rr^I)
    \\
    &\qquad \qquad \quad
							\times
							\multzero{\nd(\pi_{[n+k+l]\setminus I}(\scrQ_{j'_1}))}{\nd(\pi_{[n+k+l]\setminus I}(\scrQ_{j'_{n+k+l-|I|}}))}
\end{align*}
where the terms are as in \Cref{thm:ps:1}. If $\multiso{\scrL_1}{\scrL_{n+k}}{U} > 0$, then for $g_i \in \scrL_i$, $i = 1, \ldots, n+k$, the following are equivalent:
\begin{enumerate}
\item $\multiso{g_1}{g_{n+k}}{U} = \multiso{\scrL_1}{\scrL_{n+k}}{U}$.
\item the polynomials from the system \eqref{eq:ps:12} of equations are $(U \times \kk^l, \scrQ)$-non-degenerate according to the definition in \Cref{sec:affine-bkk:nondeg}. \qed
\end{enumerate}
\end{prothm}

\section{An alternative approach} \label{sec:alter}
In this section we describe an alternative approach to \Cref{prob:ps} based on intersection theory on a toric variety of dimension $n+1$ (as opposed to lifting to a higher dimension as in \Cref{sec:lift}). We then extend this approach to systems of equations on $\Kstarn \times Y$ for a curve $Y$.

\subsection{} \label{sec:alter:ps:setup}
We work in the set up of \Cref{prob:ps}. Given $f_1, \ldots, f_{n+1} \in R := \kk[y][x_1, x_1^{-1} \ldots, x_n, x_n^{-1}]$, Let $\scrL_i \subseteq R$ be the set of Laurent polynomials $g_i$ such that $\nd^+_\lambda(g_i) \subseteq \nd^+_\lambda(f_i)$ for all $\lambda \in \pp^1$. For $U \subseteq \kk^{n+1}$, we write $\multiso{\scrL_1}{\scrL_{n+1}}{U}$ for the number of isolated zeroes on $U$ of $g_1 , \ldots, g_{n+1}$ for generic $g_i \in \scrL_i$. \Cref{prop:ps:np:0} implies that $\np(g_i) \subseteq \scrP_i := \np(f_i)$ whenever $g_i \in \scrL_i$, so that
\begin{align*}
\multiso{\scrL_1}{\scrL_{n+1}}{\Kstarn \times \kk} \leq \multiso{\scrP_1}{\scrP_{n+1}}{\Kstarn \times \kk}
\end{align*}
where $\multiso{\scrP_1}{\scrP_{n+1}}{U}$, for $U \subseteq \kk^{n+1}$, denotes the number of isolated zeroes on $U$ of generic $g_1, \ldots, g_{n+1}$ such that $\np(g_i) \subseteq \scrP_i$. Both quantities in the above inequality depend on how many of the $f_i$ is divisible by $y$ (i.e.\ how many of the $\scrP_i$ touch the hyperplane $y = 0$):

\subsubsection{} \label{ps:toric-bound-1}
If $y$ does not divide any $f_i$, or $y$ divides more than one of the $f_i$, and $g_i \in \scrL_i$ are generic, then no point of  $V(g_1, \ldots, g_{n+1}) \cap V(y)$ is isolated in $V(g_1, \ldots, g_{n+1})$, so that
\begin{align*}
\multiso{\scrL_1}{\scrL_{n+1}}{\Kstarn \times \kk}
    &= \multiso{\scrL_1}{\scrL_{n+1}}{\Kstarnn{n+1}} \\
\multiso{\scrP_1}{\scrP_{n+1}}{\Kstarn \times \kk}
    &= \multiso{\scrP_1}{\scrP_{n+1}}{\Kstarnn{n+1}}
    = \mv_{n+1}(\scrP_1, \ldots, \scrP_{n+1})
\end{align*}
where the last equality with $n+1$-dimensional mixed volume comes from Bernstein's theorem \cite{bern}.

\subsubsection{} \label{ps:toric-bound-2}
Otherwise there is a unique $i^*$ such that $y$ divides $f_{i^*}$, and \Cref{thm:affine-bkk} implies that
\begin{align*}
\multiso{\scrP_1}{\scrP_{n+1}}{\Kstarn \times \kk}
    &= \multiso{\scrP_1}{\scrP_{n+1}}{\Kstarnn{n+1}} + \multiso{\scrP_1}{\scrP_{n+1}}{\Kstarn \times \{0\}}
    \\
    &= \mv_{n+1}(\scrP_1, \ldots, \scrP_{n+1})
    + \ord_y(f_{i^*}) \mv_n(\scrP^{[n]}_{1}, \ldots, \hat \scrP^{[n]}_{i^*}, \ldots, \scrP^{[n]}_{n+1})
\end{align*}
where the $\mv_n$ in the second term on the right hand side is the $n$-dimensional mixed volume of $\scrP^{[n]}_i := \scrP_i \cap (\rr^n \times \{0\})$ for $i \in \{1, \ldots, \hat i^*, \ldots, n+1\}$. In addition, it is straightforward to check that
\begin{prooflist}
\item for each $i \neq i^*$, for each generic $g'_i$ supported in $\scrP^{[n]}_i$, there is $g_i \in \scrL_i$ such that $g_i|_{y=0} = g'_i$;
\item if $m^* = \ord_y(f_{i^*})$, then the coefficient of $y^{m^*}$ in $g_{i^*} \in \scrL_{i^*}$ can be chosen generically.
\end{prooflist}
It follows that
\begin{align*}
\multiso{\scrL_1}{\scrL_{n+1}}{\Kstarn \times \kk}
   &= \multiso{\scrL_1}{\scrL_{n+1}}{\Kstarnn{n+1}} + \multiso{\scrL_1}{\scrL_{n+1}}{\Kstarn \times \{0\}}
    \\
    &= \multiso{\scrL_1}{\scrL_{n+1}}{\Kstarnn{n+1}}
    + \ord_y(f_{i^*}) \mv_n(\scrP^{[n]}_{1}, \ldots, \hat \scrP^{[n]}_{i^*}, \ldots, \scrP^{[n]}_{n+1})
\end{align*}

\subsubsection{}
It follows from the above considerations that
\begin{align*}
&\multiso{\scrP_1}{\scrP_{n+1}}{\Kstarn \times \kk} - \multiso{\scrL_1}{\scrL_{n+1}}{\Kstarn \times \kk} \\
&\qquad \qquad= \multiso{\scrP_1}{\scrP_{n+1}}{\Kstarnn{n+1}} - \multiso{\scrL_1}{\scrL_{n+1}}{\Kstarnn{n+1}} \\
&\qquad \qquad= \mv_{n+1}(\scrP_1, \ldots, \scrP_{n+1}) - \multiso{\scrL_1}{\scrL_{n+1}}{\Kstarnn{n+1}}
\end{align*}
Consequently, to compute $\multiso{\scrL_1}{\scrL_{n+1}}{\Kstarn \times \kk}$ it suffices to compute $\multiso{\scrL_1}{\scrL_{n+1}}{\Kstarnn{n+1}}$.

\subsection{Computing $\multiso{\scrL_1}{\scrL_{n+1}}{\Kstarnn{n+1}}$} \label{sec:sol:ps:2:kstar}
In this section we compute $\multiso{g_1}{g_{n+1}}{\Kstarnn{n+1}}$, where $g_i \in \scrL_i$ are generic, by
\begin{prooflist}
\item realizing $\scrL_i$ as linear systems on a toric variety $X$ such that the intersection product of corresponding (Cartier) divisors on $X$ is precisely $\mv_{n+1}(\scrP_1, \ldots, \scrP_{n+1})$, and
\item then computing the contribution to this intersection product from points at infinity and non-isolated components of $V(g_1, \ldots, g_{n+1}) \cap \Kstarnn{n+1}$.
\end{prooflist}

\subsubsection{} \label{sec:assumption:ps:2:X:0}
We work on a toric variety $X = \xpp{\scrP'}$ corresponding to an $n+1$-dimensional convex integral polytope $\scrP'$ such that
\begin{defnlist}
\item \label{assumption:ps:refine:0} the normal fan of $\scrP'$ refines the normal fan of $\sum_i \scrP_i$.
\end{defnlist}
It then follows from standard toric geometry (see e.g.\ \cite[Chapter 3]{fultoric}) that
\begin{defnlist}[resume]
\item each $\scrP_i$ corresponds to a base-point free linear system $\scrL'_i$ on $X$;
\item each Laurent polynomial $g'_i$ with $\np(g'_i) = \scrP_i$ extends to a Cartier divisor $G'_i$ belonging to $\scrL'_i$; in particular, $\scrL_i$ can be identified with a subset of $\scrL'_i$;
\item Bernstein's theorem implies that
\begin{align*}
\mult{G'_1}{G'_{n+1}} &= \mv_{n+1}(\scrP_1, \ldots, \scrP_{n+1})
\end{align*}
where the left hand side denotes the intersection product of divisors on $X$.
\end{defnlist}

\subsubsection{} \label{sec:assumption:ps:2:X:1}
We will choose $\scrP'$ that satisfies the following properties in addition to those from \Cref{sec:assumption:ps:2:X:0}:
\begin{defnlist}[resume]
\item $\xpp{\scrP'}$ is nonsingular,
\item \label{assumption:ps:refine:1}  the normal fan of $\scrP'$ also refines the normal fan of $\np(y-1)$ (this can be done, e.g.\ by taking $f$ such that $\np(f) = \scrP'$ and then substitute $\scrP'$ by $\np((y-1)f)$),
\end{defnlist}

\subsubsection{} \label{sec:ps:2:kstar:notation-1}
Below we write $g_i$ (respectively, $g'_i$) for generic elements in $\scrL_i$ (respectively, $\scrL'_i$); we use $G_i$ (respectively, $G'_i$) for the corresponding divisors on $X$. We write $Z^1_{j_1}$ for the irreducible components of $G_1$, and in general, $Z^{1, \ldots, k+1}_{j_1, \ldots, j_{k+1}}$ for the codimension $k+1$ irreducible components of $Z^{1, \ldots, k}_{j_1, \ldots, j_k} \cap G_{k+1}$, and $m^{1, \ldots, k+1}_{j_1, \ldots, j_{k+1}}$ for the corresponding multiplicity (as an irreducible component of the subscheme $Z^{1, \ldots, k}_{j_1, \ldots, j_k} \cap G_{k+1}$).

\subsubsection{} \label{sec:ps:2:expansion:0}
Pick generic $g_i \in \scrL_i$ so that $\multonly{G_1, \ldots, G_{n+1}}$ is known, and equals $\mv_{n+1}(\scrP_1, \ldots, \scrP_{n+1})$. We expand $\multonly{G_1, \ldots, G_{n+1}}$ from left to right, and at each step separating the irreducible components $Z$ which are contained in the support of the next divisor or the ``points of infinity'' $X_\infty := X \setminus \Kstarnn{n+1}$ (since in these cases every point of $Z \cap \bigcap G_i$ would be either non-isolated in $\bigcap G_i$ or not contained in $\Kstarnn{n+1}$):

\begin{align*}
\multonly{G_1, \ldots, G_{n+1}}
    &= \sum_{j} m^{1}_{j} \multonly{Z^{1}_{j}, G_2, \ldots, G_{n+1}} \\
    &=      \sum_{Z^{1}_{j_1} \subseteq G_2 \cup X_\infty}
            m^{1}_{j_1} \multonly{Z^{1}_{j_1}, G_2, \ldots, G_{n+1}}
        +   \sum_{Z^{1}_{j} \not\subseteq G_2 \cup X_\infty}
            m^{1}_{j} \multonly{Z^{1}_{j}, G_2, \ldots, G_{n+1}} \\
    &=  \sum_{Z^{1}_{j_1} \subseteq G_2 \cup X_\infty}
        m^1_{j_1} \multonly{Z^{1}_{j_1}, G_2, \ldots, G_{n+1}} \\
    &   \qquad
        +   \sum_{Z^{1}_{j_1} \not\subseteq G_2 \cup X_\infty}
            \sum_{Z^{1,2}_{j_1,j_2} \not\subseteq G_3 \cup X_\infty}
            m^{1}_{j_1} m^{1,2}_{j_1,j_2}
            \multonly{Z^{1,2}_{j_1,j_2}, G_3, \ldots, G_{n+1}} \\
    &   \qquad + \cdots \\
    &   \qquad
        +   \sum_{Z^{1}_{j_1} \not\subseteq G_2 \cup X_\infty}
            \cdots
            \sum_{Z^{1,\ldots,n-1}_{j_1,\ldots,j_{n-1}} \not \subseteq G_n \cup X_\infty}
            \sum_{Z^{1,\ldots,n}_{j_1,\ldots,j_{n}} \subseteq G_{n+1} \cup X_\infty}
            m^{1}_{j_1} \cdots m^{1,\ldots,n}_{j_1,\ldots,j_n}
            \multonly{Z^{1,\ldots, n}_{j_1,\ldots, j_n}, G_{n+1}}\\
    &   \qquad
        +   \sum_{Z^{1}_{j_1} \not\subseteq G_2 \cup X_\infty}
            \cdots
            \sum_{Z^{1,\ldots,n}_{j_1,\ldots,j_n} \not \subseteq G_{n+1} \cup X_\infty}
            \sum_{Z^{1,\ldots,n+1}_{j_1,\ldots,j_{n+1}} \subseteq G_{n+2} \cup X_\infty}
            m^{1}_{j_1}
            \cdots
            m^{1,\ldots,n+1}_{j_1,\ldots,j_{n+1}}\\
    &   \qquad
        + \multiso{G_1}{G_{n+1}}{\Kstarnn{n+1}}
\end{align*}
where $G_{n+2}$ the union of all positive dimensional components of $G_{n+1} \cap (\bigcup_{i=1}^n G_i)$.

\subsubsection{} \label{sec:ps:2:division}
Consider the case that $Z^{1,\ldots, k-1}_{j_1,\ldots, j_{k-1}}$ is {\em not} contained in $G_k \cup X_\infty$ and $Z = Z^{1,\ldots, k}_{j_1,\ldots, j_k}$ is contained in $G_{k+1} \cup X_\infty$. When the $G_i$ are generic, this can happen only if there is $\lambda \in \Kstar$ such that one of the following holds:
\begin{prooflist}
\item $Z \subseteq V(y-\lambda) \cap \Kstarnn{n+1}$ and $y-\lambda$ divides $f_i$ for $i = k+1$ and at least one $i$ such that $1 \leq i \leq k$;
\item or $Z \subseteq V(y-\lambda) \cap \xpp{\scrF'}$, where
\begin{prooflist}
\item $\xpp{\scrF'}$ is the toric subvariety of $X = \xpp{\scrP'}$ at infinity corresponding to a proper face $\scrF'$ of $\scrP'$ such that $\scrF'$ contains a line segment parallel to the $y$-axis, and
\item $y-\lambda$ divides the {\em initial form} of $f_k$ corresponding to $\scrF'$;
\end{prooflist}
\end{prooflist}
Define
\begin{align*}
\Lambda_i := \{\lambda \in \Kstar: y-\lambda\ \text{divides}\ f_i\}, \qquad
\Lambda   := \bigcup_i \Lambda_i 
\end{align*}
Motivated by the definition of $G_{n+2}$ in \Cref{sec:ps:2:expansion:0}, we also define
\begin{align*}
\Lambda_{n+2} &:= \Lambda_{n+1} \cap (\bigcup_{i=1}^n \Lambda_i)
\end{align*}
Given $\lambda \in \tilde \Lambda \subseteq \Kstar$, we write
\begin{align*}
H_\lambda := V(y-\lambda) \subseteq X,\
    \qquad H_{\tilde \Lambda} := \bigcup_{\lambda \in \tilde \Lambda} V(y-\lambda),\
    \qquad H^*_{\tilde \Lambda} &:= H_{\tilde \Lambda} \cap \Kstarnn{n+1}
\end{align*}

\subsubsection{} \label{sec:ps:2:expansion:k}
Consider the $k$-th sum from the expansion of $\multonly{G_1, \ldots, G_{n+1}}$ from \Cref{sec:ps:2:expansion:0}:
\begin{align*}
N_k &:= \sum_{Z^1_{j_1} \not \subseteq G_2 \cup X_\infty}
            \cdots
            \sum_{Z^{1,\ldots,k-1}_{j_1,\ldots,j_{k-1}} \not \subseteq G_k \cup X_\infty}
            \sum_{Z^{1,\ldots,k}_{j_1,\ldots,j_k} \subseteq G_{k+1} \cup X_\infty}
            m^{1}_{j_1} \cdots m^{1,\ldots,k}_{j_1,\ldots,j_k}
            \multonly{Z^{1,\ldots, k}_{j_1,\ldots, j_k}, G_{k+1}, \ldots, G_{n+1}}
\end{align*}
Now, the {\bf main observation:} $N_k$ remains unchanged if we replace $G_j$, $j \geq k+1$, by generic $G'_j \in \scrL'_j$. However, in that case, since $Z^{1,\ldots,k-1}_{j_1,\ldots,j_{k-1}} \not \subseteq G_k$, it follows that $Z^{1,\ldots, k-1}_{j_1,\ldots, j_{k-1}} \cap G_k \cap \bigcap_{j \geq k+1}G'_j$ consists only of {\em isolated} points, and the order of the intersecting divisors may be changed without changing the multiplicity of intersection. In addition, (when $G'_j$ are generic) if $z$ is a point in that intersection, then
\begin{prooflist}
\item $z \in X_\infty$ if and only if there is $j_k$ such that $z \in Z^{1,\ldots,k}_{j_1,\ldots,j_k} \subseteq X_\infty$;
\item $z \in H^*_{\Lambda_{k+1}}$ if and only if there is $j_k$ such that $Z^{1, \ldots, k}_{j_1, \ldots, j_k} \not\subseteq X_\infty$ and $z \in Z^{1,\ldots,k}_{j_1,\ldots,j_k} \subseteq G_{k+1}$.
\end{prooflist}
Consequently,
\begin{align*}
N_k &=  \sum_{Z^1_{j_1} \not \subseteq G_2 \cup X_\infty}
            \cdots
            \sum_{Z^{1,\ldots,k-1}_{j_1,\ldots,j_{k-1}} \not \subseteq G_k \cup X_\infty}
            \sum_{Z^{1,\ldots,k}_{j_1,\ldots,j_k} \subseteq G_{k+1} \cup X_\infty}
            m^{1}_{j_1} \cdots m^{1,\ldots,k}_{j_1,\ldots,j_k}
            \multonly{Z^{1,\ldots, k}_{j_1,\ldots, j_k}, G'_{k+1}, \ldots, G'_{n+1}}\\
    &=  \sum_{Z^1_{j_1} \not \subseteq G_2 \cup X_\infty}
            \cdots
            \sum_{Z^{1,\ldots,k-1}_{j_1,\ldots,j_{k-1}} \not \subseteq G_k \cup X_\infty}
            \sum_{z \in H^*_{\Lambda_{k+1}} \cup X_\infty}
            m^{1}_{j_1} \cdots m^{1,\ldots,k-1}_{j_1,\ldots,j_{k-1}}
            \multonlysub{Z^{1,\ldots, k-1}_{j_1,\ldots, j_{k-1}}, G'_{k+1}, \ldots, G'_{n+1}, G_k}{z} \\
    &= \sum_{z \in H^*_{\Lambda_{k+1}} \cup X_\infty} \multonlysub{C'_k, G_k}{z}
\end{align*}
where the subscript $(\cdots)_z$ denotes the intersection multiplicity at $z$, and $C'_k$ is the curve
\begin{align*}
C'_k &:=    \left(
                \sum_{Z^1_{j_1} \not \subseteq G_2 \cup X_\infty}
                \cdots
                \sum_{Z^{1,\ldots,k-1}_{j_1,\ldots,j_{k-1}} \not \subseteq G_k \cup X_\infty}
                m^1_{j_1} \cdots m^{1,\ldots,k-1}_{j_1,\ldots,j_{k-1}}
                Z^{1,\ldots, k-1}_{j_1,\ldots, j_{k-1}}
            \right)
            \cap \bigcap_{j \geq k+1} G'_j
\end{align*}

\subsubsection{} \label{sec:ps:2:kstar}
By construction, $C'_k$ is the scheme theoretic closure in $X$ of a (complete intersection) curve on $\Kstarnn{n+1}$. It then follows (from the invariance of intersection numbers on proper birational pull-backs \cite[Example 2.4.3]{fultersection} and additivity of order on a curve \cite[Theorem IV.24]{howmanyzeroes}) that for each $z \in C'_k$,
\begin{align*}
\multonlysub{C'_k, G_k}{z}
    &= \sum_{\Center(B) = z} m_B \ord_B(G_k)
\end{align*}
where the last sum is over all {\em places} or {\em branches}\footnote{\label{sec:branch-defn} Let $C$ be a curve and $\pi: C' \to C$ be a desingularization of $C$. A {\em place} or {\em branch} $B$ of $C$ is the germ of a point $y'$ in $C'$. The {\em center} of $B$ is $y := \pi(y') \in C$; we also say that $B$ is a {\em branch of $C$ at $y$}. The {\em order} at $B$ of a regular function $f$ on $C$, denoted $\ord_B(f)$, is the order of vanishing of $f$ at $y'$.} $B$ of $C'_k$ centered at $z$, and $m_B$ is the multiplicity of (the irreducible component of $C'_k$ containing) $B$ in $C'_k$. We need to consider the case that $\Center(B) \in G_k \cap (H^*_{\Lambda_{k+1}} \cup X_\infty)$; there are two possibilities depending on whether $B \subseteq H_\Lambda$ (recall from \Cref{sec:ps:2:division} that $\Lambda := \bigcup_i \Lambda_i$): \\

\paragraph{Case 1: $B \not\subseteq H_\Lambda$} \label{ps:2:kstar:1}
In this case if $\nu_B$ be the corresponding weighted order with respect to $(x_1, \ldots, x_n, y)$-coordinates (i.e.\ $\nu_B(x_i) := \ord_B(x_i)$ and $\nu_B(y) := \ord_B(y)$), then it follows from the genericness of the $G_i$ and $G'_j$ that
\begin{prooflist}
\item $\nu_B(y) = 0$, so that $\lambda := y(\Center(B))\in \Kstar$;
\item $y_\lambda := y - \lambda$ divides the corresponding {\em initial form} $\In_{\nu_B}(f_k)$ of $f_k$ (see \Cref{notaion:wt} for the definition of the initial form);
\item $y - \lambda$ does {\em not} identically vanish on $B$, and
\begin{align*}
\ord_B(G_k) &= \min_{\nd^+_\lambda(f_k)}(\nu_{\lambda, B}) - \min_{\np(f_k)}(\nu_B)
\end{align*}
where $\nu_{\lambda, B}$ is the weighted order corresponding to $B$ with respect to $(x_1, \ldots, x_n, y_\lambda)$-coordinates, and, as usual in the Bernstein-Kushnirenko theory, we identify weighted orders with elements in $\rnstar$ (see \Cref{notaion:wt}).
\end{prooflist}
Note that it is possible that $\Center(B) \in \Kstarnn{n+1}$, in which case
\begin{prooflist}[resume]
\item $\lambda \in \Lambda_{k+1}$,
\item $\nu_B$ is the trivial valuation, so that
\begin{align*}
\ord_B(G_k)
    &= \min_{\nd^+_\lambda(f_k)}(\nu_{\lambda, B})
    = \ord_{y_\lambda}(f_k),
\end{align*}
\item consequently, $\ord_B(G_k) = 0$ unless $\lambda \in \Lambda_k$.
\end{prooflist}
In addition, in the generic case the number of such branches $B$, counted with multiplicity, is simply the number of solutions of the initial forms of $g_1, \ldots, g_{k-1}, g'_{k+1}, \ldots, g'_{n+1}$, with respect to $\nu_{\lambda, B}$, and the initial forms of the $g'_j$ with respect to $\nu_{\lambda, B}$ are {\em generic} with Newton polytope equal to the corresponding face of $\pi(\np(f_j))$, where $\pi: \rr^{n+1} \to \rr^n$ is the projection onto the first $n$ coordinates. \Cref{thm:mult0:t} then implies that if $\nu$ is a {\em primitive}\footnote{A weighted order is {\em primitive} if it is nonzero and the greatest common divisor of all nonzero weights is $1$.} weighted order with respect to $(x_1, \ldots, x_n, y_\lambda)$ such that $\nu(y_\lambda) > 0$, then
\begin{align*}
\sum_{\substack{B \\ \nu_{\lambda,B} \sim \nu}} m_B \ord_B(G_k)
    &= (\min_{\nd^+_\lambda(f_k)}(\nu) - \min_{\pi(\np(f_k))}(\nu))
            \\
    &\quad \qquad
        \times
        \mv'_{n, \nu}(
            \In_{\nu}(\nd^+_\lambda(f_1)), \ldots, \In_{\nu}(\nd^+_\lambda(f_{k-1})),
    \\
    &\quad \qquad \quad \qquad
            \In_{\nu}(\pi(\np(f_{k+1}))), \ldots, \In_{\nu}(\pi(\np(f_{n+1})))
        )
\end{align*}
where we write $\nu_{\lambda, B} \sim \nu$ to denote that $\nu_{\lambda, B} = m_B\nu$ for some $m_B > 0$, and $\mv'_{\cdot, \cdot}$ is defined as in \Cref{notation:mult*}. Write $M_{k,\lambda,\nu}$ for the right hand side of the above equation. Then
\begin{align}
\begin{split}
\sum_{\substack{B \\ B \not\subseteq H_\Lambda \\ \Center(B) \in X_\infty}} m_B \ord_B(G_k)
    &=      \sum_{\lambda \in \Kstar} \sum_{\nu \in \scrV_{\lambda, \infty}} M_{k,\lambda,\nu}, \\
\sum_{\substack{B \\ B \not\subseteq H_\Lambda \\ \Center(B) \in H^*_{k+1}}} m_B \ord_B(G_k)
    &=      \sum_{\lambda \in \Lambda_k \cap \Lambda_{k+1}} M_{k,\lambda,\nu_{+}},
\end{split}
\label{eq:ps:2:kstar:1}
\end{align}
where
\begin{itemize}
\item $\scrV_{\lambda, \infty}$ consists of all primitive weighted orders $\nu$ on $\kk[x_1, \ldots, x_n, y_\lambda]$ such that $\nu(y_\lambda) > 0$ and $\nu(x_i) \neq 0$ for some $i$ (the ``$\infty$'' in the subscript of $\scrV_{\lambda, \infty}$ reflects the observation that if $\nu_{\lambda, B} \in \scrV_{\lambda, \infty}$, then $B$ is {\em centered at infinity} with respect to $\Kstarn \times Y$),
\item $\nu_{+}$ is the weighted order with weights $(0, \ldots, 0, 1)$ with respect to $(x_1, \ldots, x_n, y_\lambda)$-coordinates.
\item Note that there are only finitely many $\lambda$ and $\nu$ such that $M_{k, \lambda, \nu} \neq 0$. In particular, $M_{k, \lambda, \nu_+} = 0$ if $\lambda \not\in \Lambda_k$.
\end{itemize}
The mixed volume of convex polytopes has an expression similar to the expression $\sum_{\nu \in \scrV_{\lambda, \infty}} M_{k,\lambda,\nu}$ from identity \eqref{eq:ps:2:kstar:1}. Indeed, if $\scrQ_1, \ldots, \scrQ_{n+1}$ are convex polytopes in $\rr^{n+1}$, then
\begin{align*}
\mv_{n+1}(\scrQ_1, \ldots, \scrQ_{n+1})
    &= -\sum_\nu \min_{\scrQ_1}(\nu) \mv'_{n,\nu}(\In_\nu(\scrQ_2), \ldots, \In_{\nu}(\scrQ_{n+1}))
\end{align*}
where the sum is over {\em all} primitive integral $\nu$. A similar sum over the subset $\scrV'_0$ of weighted orders {\em centered at the origin} appears in the formula for generic intersection multiplicity (see \Cref{thm:mult0}). Motivated by the notation from \Cref{thm:mult0}, we write
\begin{align}
\Gamma_{i,\lambda}
    &:= \nd_\lambda(f_i),  \qquad
\bar \scrP_i := \pi(\np(f_i)),
\label{def:ps:2:kstar:Gamma}
    \\
\begin{split}
\multonlysubsup{(\Gamma_{j,\lambda},\bar \scrP_j)_j}{k,\infty}{*}
	&:=
        \sum_{\nu \in \scrV_{\lambda, \infty}} M_{k,\lambda,\nu} \\
    &=
        \sum_{\nu \in \scrV_{\lambda, \infty}}
            (\min_{\Gamma_{k,\lambda}}(\nu) - \min_{\bar \scrP_k}(\nu))
            \\
    &\quad \qquad
        \times
        \mv'_{n, \nu}(
            \In_{\nu}(\Gamma_{1,\lambda}), \ldots, \In_{\nu}(\Gamma_{k-1,\lambda}),
            \In_{\nu}(\bar \scrP_{k+1}), \ldots, \In_{\nu}(\bar \scrP_{n+1})
        )
 \end{split} \label{def:ps:2:kstar:inf}
 \\
 \begin{split}
 \multonlysubsup{(\Gamma_{j,\lambda},\bar \scrP_j)_j}{k,int}{*}
	&:= M_{k,\lambda,\nu_+}
    \\
    &= \min_{\Gamma_{k,\lambda}}(\nu_+)
        \times
        \mv'_{n, \nu_+}(
            \In_{\nu_+}(\Gamma_{1,\lambda}), \ldots, \In_{\nu_{+}}(\Gamma_{k-1,\lambda}),
            \bar \scrP_{k+1}, \ldots, \bar \scrP_{n+1}
        )
\end{split} \label{def:ps:2:kstar:int}
\end{align}
where $\infty$ (respectively, $int$) in the subscript of the term on the left hand side of \eqref{def:ps:2:kstar:inf} (respectively, \eqref{def:ps:2:kstar:int}) indicates contribution from branches centered at {\em infinity} (respectively, {\em interior}) with respect to $\Kstarn \times \{\lambda\}$. Identity \eqref{eq:ps:2:kstar:1} then reads:
\begin{align}
\begin{split}
\sum_{\substack{B \\ B \not\subseteq H_\Lambda \\ \Center(B) \in X_\infty}} m_B \ord_B(G_k)
    &=      \sum_{\lambda \in \Kstar}
            \multonlysubsup{(\Gamma_{j,\lambda},\bar \scrP_j)_j}{k,\infty}{*} \\
\sum_{\substack{B \\ B \not\subseteq H_\Lambda \\ \Center(B) \in H^*_{k+1}}} m_B \ord_B(G_k)
    &=      \sum_{\lambda \in \Lambda_k \cap \Lambda_{k+1}}
            \multonlysubsup{(\Gamma_{j,\lambda},\bar \scrP_j)_j}{k,int}{*}
\end{split}
\label{eq:ps:2:kstar:1:v2}
\end{align}

\paragraph{Case 2: $B \subseteq H_\Lambda$} \label{ps:2:kstar:2}
In this case $B \subseteq H_\lambda$ for some $\lambda$ such that
\begin{prooflist}
\item there is precisely one $i_B$, $1 \leq i \leq k - 1$, such that $y-\lambda$ divides $f_i$,
\item $y-\lambda$ does {\em not} divide $f_k$,
\item $B \subseteq H_\lambda$, i.e.\ $y-\lambda$ identically vanishes on $B$, and if $\nu := \nu_B$ be the weighted order corresponding to $B$ with respect to $(x_1, \ldots, x_n, y)$-coordinates, then $\nu(y) = 0$ and in the generic scenario,
\begin{prooflist}
\item if $\Center(B) \in X_\infty$, then $\nu$ is {\em not} identically zero on $\kk(x_1, \ldots, x_n)$, and
\begin{align*}
\ord_B(G_k)
    &= \min_{\nd_\lambda(f_k) \cap (\rr^n \times \{0\})}(\nu) - \min_{\np(f_k)}(\nu)
    = \min_{\Gamma^{[n]}_{k,\lambda}}(\nu) - \min_{\bar \scrP_k}(\nu)
\end{align*}
where, continuing with the notation from \eqref{def:ps:2:kstar:Gamma}, we write
\begin{align*}
\Gamma^{[n]}_{k,\lambda} := \nd_\lambda(f_k) \cap (\rr^n \times \{0\}),
\qquad
\bar \scrP_k := \pi(\np(f_k))
\end{align*}
\item if $\Center(B) \in \Kstarnn{n+1}$, then $\lambda \in \Lambda_{k+1}$ and $\nu$ is the trivial valuation, so that $f_k|_{y = \lambda}$ vanishes on $\Center(B)$.
\end{prooflist}
\end{prooflist}

Let $\nu'_{\lambda,B}$ be the weighted order on $(x_1, \ldots, x_n)$ corresponding to $B$, and $\nu$ be a fixed weighted order on $\kk(x_1, \ldots, x_n)$. Arguments as in \Cref{ps:2:kstar:1} then show that:
\begin{itemize}
\item The contribution from all {\em nontrivial} $\nu$ is:
\begin{align}
\sum_{\substack{B \\ \Center(B) \in X_\infty}} m_B \ord_B(G_k)
    &= \sum_{i=1}^{k-1}
        \ord_{y-\lambda}(f_i)
        \times
        \multprimeonlysubsup{(\Gamma^{[n]}_{j,\lambda},\bar \scrP_j)_{j \neq i}}{k,\infty}{*}
\label{eq:ps:2:kstar:2:1}
\end{align}
where 
\begin{align}
\begin{split}
\multprimeonlysubsup{(\Gamma^{[n]}_{j,\lambda},\bar \scrP_j)_{j \neq i}}{k,\infty}{*}
	&:=
        \sum_{\nu \in \scrV^{[n]}_{\infty}}
            (\min_{\Gamma^{[n]}_{k,\lambda}}(\nu) - \min_{\bar \scrP_k}(\nu))
    \\
    &\quad \qquad
        \times
        \mv'_{n-1, \nu}
            (
            \In_{\nu}(\Gamma^{[n]}_{1,\lambda}),
            \ldots,
            \hat{\In_{\nu}(\Gamma^{[n]}_{i,\lambda})},
            \ldots,
            \In_{\nu}(\Gamma^{[n]}_{k-1,\lambda}),
    \\
    &\qquad \qquad \qquad \qquad \qquad \qquad \qquad
            \In_{\nu}(\bar \scrP_{k+1}), \ldots, \In_{\nu}(\bar \scrP_{n+1})
            )
\end{split}
\label{def:ps:2:kstar:2:inf}
\end{align}
Note that here the sum is over the set $\scrV^{[n]}_{\infty}$ of all primitive weighted orders with respect to $(x_1, \ldots, x_n)$.

\item On the other hand, if $\nu$ is {\em trivial}, then
\begin{align}
\sum_{\substack{B \\ \nu'_{\lambda,B} \sim \nu}} m_B \ord_B(G_k)
    &= \sum_{i=1}^{k-1}
        \ord_{y-\lambda}(f_i)
        \times
        \multprimeonlysubsup{(\Gamma^{[n]}_{j,\lambda},\bar \scrP_j)_{j \neq i}}{k,int}{*}
\label{eq:ps:2:kstar:2:2}
\end{align}
where
\begin{align}
\multprimeonlysubsup{(\Gamma^{[n]}_{j,\lambda},\bar \scrP_j)_{j \neq i}}{k,int}{*}
	&:=
        \mv_{n}(
            \Gamma^{[n]}_{1,\lambda},
            \ldots,
            \hat{\Gamma^{[n]}_{i,\lambda}},
            \ldots,
            \Gamma^{[n]}_{k,\lambda},
            \bar \scrP_{k+1}, \ldots, \bar \scrP_{n+1}
        )
\label{def:ps:2:kstar:2:int}
\end{align}
\end{itemize}

\subsubsection{} \label{sol:ps:2:kstar:combine}
We now group all these contributions to $\multonly{G_1, \ldots, G_{n+1}} - \multiso{G_1}{G_{n+1}}{\Kstarnn{n+1}}$ for each $\lambda \in \kk^*$, and define:
\begin{align}
\begin{split}
\Delta_\lambda
    &:= \Delta_{\lambda, \infty} + \Delta_{\lambda, int} + \Delta_{H_\lambda, \infty} + \Delta_{H_\lambda, int},
    \quad \text{where}
    \\
\Delta_{\lambda, \infty}
    &:= \sum_{1 \leq k \leq n + 1}
        \multonlysubsup{(\Gamma_{j,\lambda},\bar \scrP_j)_j}{k,\infty}{*}
    \\
\Delta_{\lambda, int}
    &:= \sum_{\substack{1 \leq k \leq n + 1 \\ \lambda \in \Lambda_k \cap \Lambda_{k+1}}}
        \multonlysubsup{(\Gamma_{j,\lambda},\bar \scrP_j)_j}{k,int}{*}
    \\
\Delta_{H_\lambda, \infty}
    &:= \sum_{\substack{1 \leq i < k \leq n+1 \\ \lambda \in \Lambda_{i,k}}}
        \ord_{y-\lambda}(f_i)
        \times
        \multprimeonlysubsup{(\Gamma^{[n]}_{j,\lambda},\bar \scrP_j)_{j \neq i}}{k,\infty}{*}
     \\
\Delta_{H_\lambda, int}
    &:= \sum_{\substack{1 \leq i < k \leq n+1 \\ \lambda \in \Lambda_{i,k} \cap \Lambda_{k+1}}}
        \ord_{y-\lambda}(f_i)
        \times
        \multprimeonlysubsup{(\Gamma^{[n]}_{j,\lambda},\bar \scrP_j)_{j \neq i}}{k,int}{*}
\end{split}
\label{eq:ps:2:kstar:Delta:parts}
\end{align}
where $\Lambda_j$ are as in \Cref{sec:ps:2:division}, and for $1 \leq i < k \leq n+1$,
\begin{align*}
\Lambda_{i,k}
    &:= \Lambda_i \setminus \bigcup_{\substack{ 1 \leq j \leq k \\ j \neq i}} \Lambda_{j}
\end{align*}

The above discussion combined with observations from \Cref{sec:alter:ps:setup} yields the following alternative solution to \Cref{prob:ps}.

\begin{thm} \label{thm:ps:2}
In the set up of \Cref{prob:ps} and \Cref{sec:alter:ps:setup},
\begin{align}
\multiso{\scrL_1}{\scrL_{n+1}}{\Kstarnn{n+1}}
    =  \mv_{n+1}(\scrP_1, \ldots, \scrP_{n+1}) - \Delta,
\label{eq:ps:2:kstar}
\end{align}
where
\begin{align}
\Delta
    &:= \sum_{\lambda \in \Kstar} \Delta_\lambda
    =   \sum_{\lambda \in \Kstar}
        \left(
        \Delta_{\lambda, \infty} + \Delta_{\lambda, int} + \Delta_{H_\lambda, \infty} + \Delta_{H_\lambda, int}
        \right)
\label{eq:ps:2:kstar:Delta}
\end{align}
where the terms on the right hand side of \eqref{eq:ps:2:kstar:Delta} are defined in \eqref{eq:ps:2:kstar:Delta:parts}. In addition,
\begin{align*}
&\multiso{\scrL_1}{\scrL_{n+1}}{\Kstarn \times \kk} \\
&\qquad=
\begin{cases}
\multiso{\scrL_1}{\scrL_{n+1}}{\Kstarnn{n+1}}
    & \text{if}\ |\{i: y|f_i\}| \neq 1, \\
\multiso{\scrL_1}{\scrL_{n+1}}{\Kstarnn{n+1}}
    + \ord_y(f_{i^*}) \mv_n(\scrP^{[n]}_{1}, \ldots, \hat \scrP^{[n]}_{i^*}, \ldots, \scrP^{[n]}_{n+1})
    & \text{if}\ \{i: y|f_i\} = \{i^*\}.
\end{cases}
\end{align*}
\qed
\end{thm}

\begin{prorem}
\Cref{thm:ps:2} in particular implies that $\Delta$, as defined in \eqref{eq:ps:2:kstar:Delta}, does {\em not} depend on the ordering of the $f_i$. However, the {\em decomposition of $\Delta$ into the parts from \eqref{eq:ps:2:kstar:Delta} does depend on the ordering} of the $f_i$, since it is based on the left-to-right expansion of the intersection product from \Cref{sec:ps:2:expansion:0} which clearly depends on the ordering of the $f_i$.
\end{prorem}

\begin{prorem}
Note that $\multonlysubsup{(\Gamma_{j,\lambda},\bar \scrP_j)_j}{k,\infty}{*} = 0$ if $k = 1$, since the $n$-dimensional mixed volume of $n$ polytopes is zero if their Minkowski sum has dimension less than $n$. Consequently, the effective range of $k$ in the definition of $\Delta_{\lambda, \infty}$ is from $2$ to $n+1$:
\begin{align*}
\Delta_{\lambda, \infty}
    &= \sum_{2 \leq k \leq n + 1}
        \multonlysubsup{(\Gamma_{j,\lambda},\bar \scrP_j)_j}{k,\infty}{*}
\end{align*}
Similarly, since $\Lambda_{i,n+1} \cap \Lambda_{n+2} = \emptyset$ by definition of $\Lambda_{i,k}$ and $\Lambda_{n+2}$, it follows that in the definition of $\Delta_{H_\lambda, int}$, we may limit the upper-bound of the range of $k$ to $n$ instead of $n+1$:
\begin{align*}
\Delta_{H_\lambda, int}
    &= \sum_{\substack{1 \leq i < k \leq n \\ \lambda \in \Lambda_{i,k} \cap \Lambda_{k+1}}}
        \ord_{y-\lambda}(f_i)
        \times
        \multprimeonlysubsup{(\Gamma^{[n]}_{j,\lambda},\bar \scrP_j)_{j \neq i}}{k,int}{*}
\end{align*}
\end{prorem}

\begin{center}
\begin{figure}[htp]
\def\colorone{blue}
\def\colortwo{red}
\begin{tikzpicture}[
    scale=0.45,
	dot/.style = {
      draw,
      fill,
      circle,
      inner sep = 0pt,
      minimum size = 3pt,
    }
    ]
\def\colorzero{green}
\def\colorzeroone{blue}
\def\colorzerotwo{yellow}
\def\shiftone{6}
\def\opazero{0.5}
\def\opazerotwo{0.25}
\def\tx{1}
\def\ty{-1}
\def\gridx{3.5}
\def\gridy{2.5}
\def\picfontsize{\small}

\begin{scope}
	\draw [gray,  line width=0pt] (-0.5,-0.5) grid (\gridx,\gridy);
	\draw [thick, <->] (0,\gridy) |- (\gridx,0);
	\draw[\colorone] (0,\gridy) -- (0,1) -- (2,0) -- (2,\gridy);
    \fill[\colorzeroone, opacity=\opazero ] (0,\gridy) --  (0,1) -- (2,0) -- (2,\gridy) -- cycle;
    \draw[ultra thick, \colortwo] (0,1) -- (2,0);
    \draw (\tx,\ty) node {\picfontsize $\lambda = 1$};
\end{scope}

\begin{scope}[shift={(\shiftone,0)}]
	\draw [gray,  line width=0pt] (-0.5,-0.5) grid (\gridx,\gridy);
	\draw [thick, <->] (0,\gridy) |- (\gridx,0);
	\draw[\colorone] (0,\gridy) -- (0,0) -- (2,0) -- (2,\gridy);
    \fill[\colorzerotwo, opacity=\opazerotwo ] (0,\gridy) --  (0,0) -- (2,0) -- (2,\gridy) -- cycle;
    \draw[ultra thick, \colortwo] (0,0) -- (2,0);
    \draw (\tx,\ty) node {\picfontsize $\lambda \in \kk^* \setminus\{1\}$};
\end{scope}

\begin{scope}[shift={(2*\shiftone,0)}]
	\draw [gray,  line width=0pt] (-0.5,-0.5) grid (\gridx,\gridy);
	\draw [thick, <->] (0,\gridy) |- (\gridx,0);
    \fill[\colorzero, opacity=\opazero] (0,0) -- (1,0) -- (2,1) -- (1,2) -- (0,1) -- cycle;
    \draw[ultra thick, \colortwo] (0,0) -- (1,0) -- (2,1) -- (1,2) -- (0,1) -- (0,0);
    \draw (\tx,\ty) node {\picfontsize $\scrP_i$};
\end{scope}

\begin{scope}[shift={(3*\shiftone,0)}]
	\draw [gray,  line width=0pt] (-0.5,-0.5) grid (\gridx,\gridy);
	\draw [thick, <->] (0,\gridy) |- (\gridx,0);
    \draw[ultra thick, \colortwo] (0,0) -- (2,0);
    \draw (\tx,\ty) node {\picfontsize $\bar \scrP_i$};
\end{scope}
\end{tikzpicture}
\caption{$\Gamma_{i,\lambda}, \scrP_i, \bar \scrP_i$ from \Cref{ex:ps:2}.} \label{fig:nd:2}
\end{figure}
\end{center}

\begin{proexample} \label{ex:ps:2}
Consider the system of equations $f_1 = f_2 = 0$ from \Cref{ex:ps:1}, where
\begin{align*}
f_1 &:= (y-1) + (y-1)^2x - 3yx^2, \\
f_2 &:= -7(y-1) + (y-1)^2x + 3yx^2
\end{align*}
We reproduce the directional Newton diagrams of the $f_i$ as well as their Newton polytope in \Cref{fig:nd:2}. Since the $f_i$ are primitive, it follows that $\Lambda_k$ and $\Lambda_{j,k}$ are empty, and \Cref{thm:ps:2} implies that
\begin{align*}
\multisoonly{\scrL_1, \scrL_2}{\Kstar \times \kk}
    &= \multisoonly{\scrL_1, \scrL_2}{\Kstarnn{2}}
    \\
    &= \mv_2(\scrP_1, \scrP_2) - \sum_{\lambda \in \Kstar} \Delta_{\lambda, \infty} \\
    &= 2\vol_2(\scrP_1) - \Delta_{1, \infty} \\
    &= 5 -  \sum_{\nu \in \scrV_{1, \infty}}
            \underbrace{
                (\min_{\Gamma_{2,1}}(\nu) - \min_{\bar \scrP_2}(\nu)) \times \mv'_{1, \nu}(\In_{\nu}(\Gamma_{1, 1}))
            }_{\Delta_{1, \infty, 2, \nu}}
\end{align*}
Since $\In_{\nu}(\Gamma_{1, 1})$ is a vertex unless $\nu$ is the inner normal to the (unique) edge of $\Gamma_{1,1}$, i.e.\ $\nu = (1,2)$ with respect to the basis dual to $(x,y)$-coordinates, it follows that
\begin{align*}
\multisoonly{\scrL_1, \scrL_2}{\Kstar \times \kk}
    &= 5 - \Delta_{1, \infty, 2, (1,2)}
    \\
    &= 5 - (\min_{\Gamma_{2,1}}(1,2) - \min_{\bar \scrP_2}(1,2)) \times \mv'_{1, (1,2)}(\In_{(1,2)}(\Gamma_{1, 1}))
    \\
    &= 5 - (2-0) \times 1
    = 3
\end{align*}
as we have found in \Cref{ex:ps:1}.
\end{proexample}

\begin{center}
\begin{figure}[htp]
\def\colorone{blue}
\def\colortwo{red}
\def\colorthree{yellow}
\def\colorfour{cyan}
\def\colorfive{green}
\def\viewx{120}
\def\viewy{45}
\begin{tikzpicture}[scale=0.45]
\pgfplotsset{every axis title/.append style={at={(0,-0.2)}}, view={\viewx}{\viewy}, axis lines=middle, enlargelimits={upper}}
\def\colorzero{blue}
\def\colorzeroone{blue}
\def\colorzerotwo{yellow}
\def\shiftone{7.5}
\def\shifttwo{7}
\def\opazero{0.5}
\def\opaone{0.75}
\def\tx{2}
\def\ty{0.5}
\def\gridx{3.5}
\def\gridy{4.5}
\def\picfontsize{\small}

\begin{scope}[shift={(0.5*\shiftone,0)}]
\begin{axis}
    \addplot3[fill=\colorthree,opacity=\opazero] coordinates{(3,0,5) (3,0,0) (3,3,0) (3,3,5) (3,0,5)};
    \addplot3[fill=\colorfour,opacity=\opazero] coordinates{(0,0,5) (3,0,5) (3,3,5) (0,3,5) (0,0,5)};
    \addplot3[fill=\colorfive,opacity=\opazero] coordinates{(0,3,0) (0,3,5) (3,3,5) (3,3,0) (0,3,0)};

\end{axis}
\draw (\tx,\ty) node {\picfontsize $\scrP_i$};
\end{scope}

\begin{scope}[shift={(1.5*\shiftone,0)}]
\begin{axis}
    \addplot3[fill=\colortwo,opacity=\opazero] coordinates{(0,0,0) (3,0,0) (3,3,0) (0,3,0) (0,0,0)};
\end{axis}
\draw (\tx,\ty) node {\picfontsize $\bar \scrP_i$};
\end{scope}

\begin{scope}[shift={(0,-\shifttwo)}]
\begin{scope}
\begin{axis}
	\addplot3[fill=\colorfive,opacity=\opaone] coordinates{(0,0,3) (1,0,2) (0,3,5) (0,0,3)};
	\addplot3[fill=\colorfour,opacity=\opazero] coordinates{(1,0,2) (3,0,2) (3,3,5) (0,3,5) (1,0,2)};
\end{axis}
\draw (\tx,\ty) node {\picfontsize $\Gamma_{1,1}$};
\end{scope}

\begin{scope}[shift={(\shiftone,0)}]
\begin{axis}
	\addplot3[fill=\colorfive,opacity=\opaone] coordinates{(0,0,3) (1,0,0) (0,3,1) (0,0,3)};
	\addplot3[fill=\colorfour,opacity=\opazero] coordinates{(1,0,0) (3,0,0) (3,3,1) (0,3,1) (1,0,0)};
\end{axis}
\draw (\tx,\ty) node {\picfontsize $\Gamma_{2,1}$};
\end{scope}

\begin{scope}[shift={(2*\shiftone,0)}]
\begin{axis}
	\addplot3[fill=\colorfour,opacity=\opazero] coordinates{(0,0,1) (3,0,1) (3,3,1) (0,3,1) (0,0,1)};
\end{axis}
\draw (\tx,\ty) node {\picfontsize $\Gamma_{3,1}$};
\end{scope}
\end{scope}

\begin{scope}[shift={(0,-2*\shifttwo)}]
\begin{scope}
\begin{axis}
	\addplot3[fill=\colorfive,opacity=\opaone] coordinates{(0,0,2) (3,3,0) (0,3,0) (0,0,2)};
    \addplot3[fill=\colorfour,opacity=\opazero] coordinates{(0,0,2) (3,0,3) (3,3,0) (0,0,2)};
\end{axis}
\draw (\tx,\ty) node {\picfontsize $\Gamma_{1,-1}$};
\end{scope}

\begin{scope}[shift={(\shiftone,0)}]
\begin{axis}
	\addplot3[fill=\colorfour,opacity=\opazero] coordinates{(0,0,2) (3,0,2) (3,3,2) (0,3,2) (0,0,2)};
\end{axis}
\draw (\tx,\ty) node {\picfontsize $\Gamma_{2,-1}$};
\end{scope}

\begin{scope}[shift={(2*\shiftone,0)}]
\begin{axis}
	\addplot3[fill=\colorfour,opacity=\opazero] coordinates{(0,0,1) (3,0,1) (3,3,1) (0,3,1) (0,0,1)};
\end{axis}
\draw (\tx,\ty) node {\picfontsize $\Gamma_{3,-1}$};
\end{scope}
\end{scope}

\begin{scope}[shift={(0,-3*\shifttwo)}]
\begin{scope}
\begin{axis}
    \addplot3[fill=\colortwo,opacity=\opazero] coordinates{(0,0,0) (3,0,0) (3,3,0) (0,3,0) (0,0,0)};
\end{axis}
\draw (\tx,\ty) node {\picfontsize $\Gamma_{1,2}$};
\end{scope}

\begin{scope}[shift={(\shiftone,0)}]
\begin{axis}
	\addplot3[fill=\colorfive,opacity=\opaone] coordinates{(0,0,0) (3,0,3) (3,3,2) (0,0,0)};
    \addplot3[fill=\colorfour,opacity=\opazero] coordinates{(0,0,0) (3,3,2) (0,3,2) (0,0,0)};
\end{axis}
\draw (\tx,\ty) node {\picfontsize $\Gamma_{2,2}$};
\end{scope}

\begin{scope}[shift={(2*\shiftone,0)}]
\begin{axis}
	\addplot3[fill=\colortwo,opacity=\opazero] coordinates{(0,0,0) (3,0,0) (3,3,0) (0,3,0) (0,0,0)};
\end{axis}
\draw (\tx,\ty) node {\picfontsize $\Gamma_{3,2}$};
\end{scope}
\end{scope}
\end{tikzpicture}
\caption{$\Gamma_{i,\lambda}, \scrP_i, \bar \scrP_i$ from \Cref{ex:ps:2:3d}.} \label{fig:nd:2:3d}
\end{figure}
\end{center}

\begin{proexample} \label{ex:ps:2:3d}
Consider the system of equations $f_1 = f_2 = f_3 = 0$ from \Cref{ex:ps:1:3d}, where
\begin{align*}
f_1 &:= (y-1)^2((y-1)(y+1)^2 + (y+1)^3(x_1 + x_1^3) + (y-1)^3(x_2^3 + x_1^3x_2^3)), \\
f_2 &:= (y+1)^2((y-1)^3 + 2(y-2)^3(x_1 + 2x_1^3) + 8(y-1)(y-2)^2(x_2^3+2x_1^3x_2^3)), \\
f_3 &:= y^2(y^2-1)((y-3)^3(1 + 7x_1^3) + (y-5)^3(11x_2^3 + 13x_1^3x_2^3))
\end{align*}
We saw in \Cref{ex:ps:1:3d} that the estimate from the Bernstein-Kushnirenko theory for the number of solutions of the $f_i$ is 270 for $\Kstarnn{3}$ and 306 for $\Kstarnn{2} \times \kk$, whereas the actual number of solutions is 150 for $\Kstarnn{3}$ and 186 for $\Kstarnn{2} \times \kk$. We now compute these numbers using \Cref{thm:ps:2}. First note that for this example,
\begin{align}
\Lambda_1 = \{1\},\ \Lambda_2 = \{-1\},\ \Lambda_3 = \Lambda_4 = \{1,-1\},\ \Lambda := \bigcup_i \Lambda_i = \{1,-1\}
\label{eq:ex:ps:2:3d:L}
\end{align}
Now we compute $\Delta = \sum_{\lambda \in \Kstar} \Delta_\lambda$ by individually computing the $\Delta_\lambda$:\\

\paragraph{$\mathbf{\lambda = 1}$}
First we compute
\begin{align*}
\Delta_{1, \infty}
    &= \sum_{k = 2}^{3}
        \multonlysubsup{(\Gamma_{j,1},\bar \scrP_j)_j}{k,\infty}{*}
    \\
    &=  \sum_{\nu \in \scrV_{1, \infty}}
            \underbrace{
                (\min_{\Gamma_{2,1}}(\nu) - \min_{\bar \scrP_2}(\nu))
                \times
                \mv'_{2, \nu}(\In_{\nu}(\Gamma_{1,1}), \In_{\nu}(\bar \scrP_{3}))
            }_{\Delta_{1,\infty,2,\nu}}
    \\
    &   \qquad
        +
        \sum_{\nu \in \scrV_{1, \infty}}
            \underbrace{
                (\min_{\Gamma_{3,1}}(\nu) - \min_{\bar \scrP_3}(\nu))
                \times
                \mv'_{2, \nu}(\In_{\nu}(\Gamma_{1,1}), \In_{\nu}(\Gamma_{2,1}))
            }_{\Delta_{1,\infty,3,\nu}}
\end{align*}
Now, $\mv'_{2, \nu}(\In_{\nu}(\Gamma_{1,1}), \In_{\nu}(\bar \scrP_{3})) = 0$ if either $\In_{\nu}(\Gamma_{1,1})$ or $\In_{\nu}(\bar \scrP_{3})$ is a vertex. From this it is straightforward to check that $\Delta_{1,\infty,2,\nu} \neq 0$ only if $\nu$ corresponds to one of the following weight vectors with respect to $(x_1, x_2, y)$-coordinates: $(0,-1,1), (1,0,1)$. Similarly, $\Delta_{1,\infty,3,\nu} \neq 0$ only if $\nu$ is one of the following weight vectors: $(0,-1,1), (1,0,1), (0,-1,3)$. Consequently,
%
%
%
%
\begin{align*}
\Delta_{1, \infty}
    &=  (\min_{\Gamma_{2,1}}(0,-1,1) - \min_{\bar \scrP_2}(0,-1,1))
        \times
        \mv'_{2, (0,-1,1)}(\In_{(0,-1,1)}(\Gamma_{1,1}), \In_{(0,-1,1)}(\bar \scrP_{3}))
    \\
    &   \qquad
        +
        (\min_{\Gamma_{2,1}}(1,0,1) - \min_{\bar \scrP_2}(1,0,1))
        \times
        \mv'_{2, (1,0,1)}(\In_{(1,0,1)}(\Gamma_{1,1}), \In_{(1,0,1)}(\bar \scrP_{3}))
    \\
    &   \qquad
        +
        (\min_{\Gamma_{3,1}}(0,-1,1) - \min_{\bar \scrP_3}(0,-1,1))
        \times
        \mv'_{2, (0,-1,1)}(\In_{(0,-1,1)}(\Gamma_{1,1}), \In_{(0,-1,1)}(\Gamma_{2,1}))
    \\
    &  \qquad
        +
        (\min_{\Gamma_{3,1}}(1,0,1) - \min_{\bar \scrP_3}(1,0,1))
        \times
        \mv'_{2, (1,0,1)}(\In_{(1,0,1)}(\Gamma_{1,1}), \In_{(1,0,1)}(\Gamma_{2,1}))
    \\
    & \qquad
        +
        (\min_{\Gamma_{3,1}}(0,-1,3) - \min_{\bar \scrP_3}(0,-1,3))
        \times
        \mv'_{2, (0,-1,3)}(\In_{(0,-1,3)}(\Gamma_{1,1}), \In_{(0,-1,3)}(\Gamma_{2,1}))
    \\
    &=  (-2 - (-3))
        \times
        9
        +
        (1 - 0)
        \times
        3
        +
        (-2-(-3))
        \times
        9
        +
        (1-0)
        \times
        3
        +
        (0-(-3))
        \times
        2
    \\
    &= 30
\end{align*}
Since $1 \in \Lambda_3 \cap \Lambda_4$ (see \eqref{eq:ex:ps:2:3d:L}), it follows that
\begin{align*}
\Delta_{1, int}
    &= \multonlysubsup{(\Gamma_{j,1},\bar \scrP_j)_j}{3,int}{*}
    \\
    &=  \min_{\Gamma_{3,1}}(0,0,1)
        \times
        \mv'_{2, (0,0,1)}(
            \In_{(0,0,1)}(\Gamma_{1,1}), \In_{(0,0,1)}(\Gamma_{2,1})
        )
    \\
    &= 1 \times 0
    \\
    &= 0
\end{align*}
Since $1 \in \Lambda_{1,2}$, it follows that
\begin{align*}
\Delta_{H_1, \infty}
    &=  \ord_{y-1}(f_1)
        \times
        \multprimeonlysubsup{(\Gamma^{[2]}_{j,1},\bar \scrP_j)_{j \neq 1}}{2,\infty}{*} \\
    &=  2
        \times
        \sum_{\nu \in \scrV^{[2]}_{\infty}} (\min_{\Gamma^{[2]}_{2,1}}(\nu) - \min_{\bar \scrP_2}(\nu))
        \times
        \mv'_{1, \nu}(\In_{\nu}(\bar \scrP_{3}))
    \\
    &=  2
        \times
        (\min_{\Gamma^{[2]}_{2,1}}(1,0) - \min_{\bar \scrP_2}(1,0))
        \times
        \mv'_{1, (1,0)}(\In_{(1,0)}(\bar \scrP_{3}))
    \\
    & \qquad
        +
        2
        \times
        (\min_{\Gamma^{[2]}_{2,1}}(0,-1) - \min_{\bar \scrP_2}(0,-1))
        \times
        \mv'_{1, (0,-1)}(\In_{(0,-1)}(\bar \scrP_{3}))
    \\
    &=  2 \times (1-0) \times 3 + 2 \times (0-(-3)) \times 3
    \\
    &=  24
\end{align*}
Similarly, since $1 \in \Lambda_{1,2} = \Lambda_{1,2} \cap \Lambda_3$, it follows that
\begin{align*}
\Delta_{H_1, int}
    &=  \ord_{y-1}(f_1)
        \times
        \multprimeonlysubsup{(\Gamma^{[2]}_{j,1},\bar \scrP_j)_{j \neq 1}}{2,int}{*}
    =  2
        \times
        \mv'_{2}(
            \Gamma^{[2]}_{2,1},
            \bar \scrP_3
        )
    =   2 \times 6 = 12
\end{align*}

\paragraph{$\mathbf{\lambda = -1}$}
As in the case of $\lambda = 1$, it follows that
\begin{align*}
\Delta_{-1, \infty}
    &= \sum_{k = 2}^{3}
        \multonlysubsup{(\Gamma_{j,-1},\bar \scrP_j)_j}{k,\infty}{*}
    \\
    &=  \sum_{\nu \in \scrV_{-1, \infty}}
                (\min_{\Gamma_{2,-1}}(\nu) - \min_{\bar \scrP_2}(\nu))
                \times
                \mv'_{2, \nu}(\In_{\nu}(\Gamma_{1,-1}), \In_{\nu}(\bar \scrP_{3}))
    \\
    &   \qquad
        +
        \sum_{\nu \in \scrV_{-1, \infty}}
                (\min_{\Gamma_{3,-1}}(\nu) - \min_{\bar \scrP_3}(\nu))
                \times
                \mv'_{2, \nu}(\In_{\nu}(\Gamma_{1,-1}), \In_{\nu}(\Gamma_{2,-1}))
    \\
    &=  (\min_{\Gamma_{2,-1}}(0,2,3) - \min_{\bar \scrP_2}(0,2,3))
        \times
        \mv'_{2, (0,2,3)}(\In_{(0,2,3)}(\Gamma_{1,-1}), \In_{(0,2,3)}(\bar \scrP_{3}))
    \\
    &   \qquad
        +
        (\min_{\Gamma_{3,-1}}(0,2,3) - \min_{\bar \scrP_3}(0,2,3))
        \times
        \mv'_{2, (0,2,3)}(\In_{(0,2,3)}(\Gamma_{1,-1}), \In_{(0,2,3)}(\Gamma_{2,-1}))
    \\
    &=  (6 - 0)
        \times
        3
        +
        (3 - 0)
        \times
        3
    \\
    &= 27
\end{align*}
Since $-1 \in \Lambda_2 \cap \Lambda_3 \cap \Lambda_4$, it follows that
\begin{align*}
\Delta_{-1, int}
    &= \sum_{k=2}^3 \multonlysubsup{(\Gamma_{j,-1},\bar \scrP_j)_j}{k,int}{*}
    \\
    &=   \min_{\Gamma_{2,-1}}(0,0,1)
        \times
        \mv'_{2, (0,0,1)}(
            \In_{(0,0,1)}(\Gamma_{1,-1}), \bar \scrP_{3}
        )
    \\
    &   \qquad
        +
        \min_{\Gamma_{3,-1}}(0,0,1)
        \times
        \mv'_{2, (0,0,1)}(
            \In_{(0,0,1)}(\Gamma_{1,-1}), \In_{(0,0,1)}(\Gamma_{2,-1})
        )
    \\
    &= 2 \times 9 + 1 \times 9
    \\
    &= 27
\end{align*}
Since $-1$ is not in any $\Lambda_{i,k}$,
\begin{align*}
\Delta_{H_{-1}, \infty} = \Delta_{H_{-1}, int} = 0
\end{align*}

\paragraph{}
For each $\lambda \not\in \{1, -1\}$, since at least two of the $\Gamma_{\lambda, i}$ are the same as $\bar \scrP_i$, and since $\lambda \not\in \Lambda = \{1, -1\}$, it is immediate to check that $\Delta_\lambda = 0$. Consequently, \Cref{thm:ps:2} implies that
\begin{align*}
\multisoonly{\scrL_1, \scrL_2, \scrL_3}{\Kstarnn{3}}
    &= \mv_3(\scrP_1, \scrP_2, \scrP_3) - \Delta_1 - \Delta_{-1}
    \\
    &= 270 - (30 + 0 + 24 + 12) - (27 + 27 + 0 + 0)
    = 150
    \\
\multisoonly{\scrL_1, \scrL_2, \scrL_3}{\Kstarnn{2} \times \kk}
    &= \multisoonly{\scrL_1, \scrL_2, \scrL_3}{\Kstarnn{3}}
        + \ord_y(f_3) \mv_2(\scrP^{[2]}_{1}, \scrP^{[2]}_2)
    \\
    &= 150 + 2 \times 2 \times 3 \times 3
    = 186
\end{align*}
which agrees with the computation from \Cref{ex:ps:1:3d}.
\end{proexample}

\begin{rem} \label{sec:ps:2:nondeg:0}
Recall that \Cref{thm:ps:1} provides a ``Bernstein-Kushnirenko type non-degeneracy condition'' for Philippon and Sombra's problem, i.e.\ a finite collection of systems of equations depending on the collection $\{\Gamma_{i, \lambda}\}$ of directional Newton diagrams of the $f_i$ and an open subset $U$ of $\kk^{n+1}$ such that
\begin{itemize}
\item for generic choices of $g_i \in \scrL_i$ there is no solution (in an appropriate ambient space) to any of these systems, and
\item if $g_i \in \scrL_i$, then $\multiso{g_1}{g_{n+1}}{U} = \multiso{\scrL_1}{\scrL_{n+1}}{U}$ if and only if the preceding property holds.
\end{itemize}
An alternative set of non-degeneracy conditions 
can be found in a straightforward way by examining sufficient conditions, provided by \Cref{thm:mult0:t}, for equality in identities \eqref{eq:ps:2:kstar:1}, \eqref{eq:ps:2:kstar:2:1} and \eqref{eq:ps:2:kstar:2:2}. For both these sets of non-degeneracy conditions, the fact that it is possible to find (generic) $g_i \in \scrL_i$ satisfying these conditions is essentially due to the following properties satisfied by $\scrL_i$ and $\scrL'_i$ (recall that $\scrL'_i\supseteq \scrL_i$ is the complete linear system corresponding to $\scrP_i$):
\begin{prooflist}
\item For each $\lambda \in \pp^1$ and each vertex $(\alpha, \beta) := (\alpha_1, \ldots, \alpha_n, \beta) \in \rr^{n+1}$ of $\Gamma_{i,\lambda}$, the coefficient of $x^\alpha (y-\lambda)^\beta$ in $g_i \in \scrL_i$ can be ``chosen freely''. In other words, if $(\alpha_i, \beta_i)$, $i = 1, \ldots, N$, are the vertices of $\Gamma_{i,\lambda}$, and $c_i(g)$ are the coefficients of $x^{\alpha_i}(y-\lambda)^{\beta_i}$, then $\{(c_1(g), \ldots, c_N(g)) : g \in \scrL_i\}$ is Zariski dense in $\kk^N$.
\item For each $\lambda \in \Kstar$ and each vertex $\alpha := (\alpha_1, \ldots, \alpha_n) \in \rr^{n}$ of $\bar \scrP_i$, the coefficient of $x^\alpha$ in $g'_i|_{y = \lambda}$ for $g'_i \in \scrL'_i$ can be ``chosen freely''. In other words, if $\alpha_i$, $i = 1, \ldots, N$, are the vertices of $\bar \scrP_i$, and $c_i(g')$ are the coefficients of $x^{\alpha_i}$ in $g'|_{y = \lambda}$, then $\{(c_1(g'), \ldots, c_N(g')) : g' \in \scrL'_i\}$ is Zariski dense in $\kk^N$.
\end{prooflist}
\end{rem}

\subsection{Generalization to the product of the torus with a curve} \label{sec:ps:22}
\subsubsection{}  \label{sec:ps:22:nd}
Let $Y$ be an irreducible curve and $X := \Kstarn \times Y$. Consider a {\em place} (or equivalently, a {\em branch}) (see \Cref{sec:branch-defn} on Page \pageref{sec:branch-defn}) $\lambda$ of $Y$. Then $\lambda$ can be identified with a point on a desingularization $\tilde Y$ of $Y$, and the natural map $\tilde Y \to Y$ extends to a morphism $\tilde X := \Kstarn \times \tilde Y \to X$.
For any $f = \sum_\alpha f_\alpha x^\alpha \in R_{\lambda} := \local{\tilde Y}{\lambda}[x_1, x_1^{-1}, \ldots, x_n, x_n^{-1}]$, the {\em directional Newton diagram} $\nd_\lambda(f)$ and the {\em extended directional Newton diagram} $\nd^+_\lambda(f)$ can be defined exactly in the same way as in \Cref{sec:extended-nd}, i.e.\
\begin{align*}
\nd^+_\lambda(f)
    &:= \text{convex hull of}\ \{(\alpha, \ord_\lambda(f_\alpha)) + (0, \ldots, 0, \epsilon): \epsilon \geq 0,\ f_\alpha \not\equiv 0\}, \\
\nd_\lambda(f)
    &:= \text{union of compact faces of}\ \nd^+_\lambda(f).
\end{align*}

Let $\bar Y$ be a {\em compactification}\footnote{By a {\em compactification} of a variety $Z$ we mean a complete variety containing $Z$ as a dense Zariski open subset.} of $Y$ and $\bar X$ be a compactification of $\Kstarn \times \bar Y \supseteq X$. The approach to the solution of Philippon and Sombra's problem developed in \Cref{sec:sol:ps:2:kstar} naturally suggests the following extension to this scenario:

\begin{proproblem} \label{prob:ps:22}
Let $\scrL_1, \ldots, \scrL_{n+1}$ be finite dimensional subsets of regular functions on $X$ which extend to linear systems on $\bar X$ in the following sense: there are Cartier divisors $D_i$ on $\bar X$ supported on $\bar X \setminus X$ such that $D_i + \Div(g_i)$ is effective for each nonzero $g_i \in \scrL_i$. Is it possible to determine $\multiso{g_1}{g_{n+1}}{X}$ for generic $g_i \in \scrL_i$ in terms of the intersection number $\mult{D_1}{D_{n+1}}$ and the directional Newton diagrams $\{\nd_\lambda(g_i)\}$ for all places $\lambda$ of $Y$?
\end{proproblem}

\subsubsection{} \label{sec:ps:22:div}
We now discuss some notions that arise in our solution to \Cref{prob:ps:22}. First observe that the notion of directional Newton diagrams extends to the case of Cartier divisors: let $G$ be an effective Cartier divisor on $\Kstarn \times \bar Y$ and $\lambda$ be a place of $\bar Y$, i.e.\ a point of a desingularization $\tilde Y$ of $\bar Y$. Then $G$ defines a unique (principal) ideal in $\local{\tilde X}{(x,\lambda)}$ for each $x \in \Kstarn$, where $\tilde X := \Kstarn \times \tilde Y$, and consequently, an ideal in $\bigcap_{x \in \Kstarn} \local{\tilde X}{(x,\lambda)} = R_{\lambda} := \local{\tilde Y}{\lambda}[x_1, x_1^{-1}, \ldots, x_n, x_n^{-1}]$. It is either the unit ideal, or has codimension one in $R_{\lambda}$. In any event, since $R_{\lambda}$ is a UFD, up to multiplication by a unit this ideal is generated by a unique element $g_{\lambda} \in R_{\lambda}$. We define the {\em (extended) directional Newton diagram of $G$ at $\lambda$} as
\begin{align*}
\nd^+_\lambda(G) := \nd^+_\lambda(g_\lambda), \quad \nd_\lambda(G) &:= \nd_\lambda(g_\lambda)
\end{align*}

\begin{prorem}
If $G = D + \Div(g)$ for some $g = \sum_\alpha g_\alpha x^\alpha \in \kk[X]$ and $\supp(D) \cap X = \emptyset$, then we may take $g_\lambda = g$, and consequently, $\nd_\lambda(G) = \nd_\lambda(g)$ whenever $\lambda$ is a place of $Y$. If $\lambda$ is a place of $\bar Y \setminus Y$, then $\nd_\lambda(G) = \nd_\lambda(g) + (0, \ldots, 0, k_\lambda)$ for some $k_\lambda$ which is greater than or equal to the maximum, over all $\alpha$, of the order of pole of $g_\alpha$ at $\lambda$.
\end{prorem}

\subsubsection{} \label{sec:ps:22:Initial}
Fix a {\em regular coordinate}\footnote{\label{sec:regular-defn}Recall that $\lambda$ can be identified with a point on a desingularization $\tilde Y$ of $\bar Y$. A {\em regular coordinate at $\lambda$ on $\bar Y$} is an element $y_\lambda \in \local{\tilde Y}{\lambda}$ such that $\ord_\lambda(y_\lambda) = 1$.} $y_\lambda$ at a place $\lambda$ of $\bar Y$. Then $R_\lambda := \local{\tilde Y}{\lambda}[x_1, x_1^{-1}, \ldots, x_n, x_n^{-1}]$ can be identified with a subring of $\kk[x_1, x_1^{-1}, \ldots, x_n, x_n^{-1}][[y_\lambda]]$. Given $(\alpha, \beta) \in \rr^{n+1}$, we write $c_{y_\lambda;\alpha, \beta}(G)$ for the coefficient of $x^\alpha y_\lambda^\beta$ in the above expansion of $g_\lambda$. In addition, if $\Gamma \supseteq \nd_\lambda(G)$, and if $\nu$ is a weighted order with respect to $(x,y_\lambda)$-coordinates which is {\em centered at $\lambda$}, i.e.\ $\nu(y_\lambda) > 0$, then the corresponding {\em initial form} (as defined in \Cref{notaion:wt}) is:
\begin{align*}
\In_{\Gamma, \lambda, \nu}(G)
    &:= \sum_{(\alpha, \beta) \in \In_\nu(\Gamma)}
            c_{y_\lambda; \alpha, \beta}(G) x^\alpha y_\lambda^\beta
\end{align*}

\begin{prorem} \label{rem:ps:22:Initial}
Note that $c_{y_\lambda;\alpha, \beta}(G)$ depends on the choice of $g_\lambda$, and multiplying $g_\lambda$ by an invertible element $R_\lambda$ in general imposes a {\em non-linear} transformation on $c_{y_\lambda;\alpha, \beta}(G)$. However, this dependence is {\em linear} in the case that $(\alpha, \beta)$ is on a {\em face} of $\nd_\lambda(G)$. It follows that
\begin{itemize}
\item if $(\alpha_1, \beta_1), \ldots, (\alpha_N, \beta_N)$ are {\em vertices} of $\nd_\lambda(G)$, then $(c_{y_\lambda; \alpha_1, \beta_1}(G) : \cdots : c_{y_\lambda; \alpha_N, \beta_N}(G))$ is a well defined element of $\pp^{N-1}$ which does not depend on $g_\lambda$;
\item for $a \in \Kstarnn{n+1}$, whether $\In_{\Gamma, \lambda,\nu}(G)$ vanishes at $a$ or not is independent of the choice of $g_\lambda$.
\end{itemize}
\end{prorem}

\subsubsection{} \label{sec:ps:22:Gamma}
Let $\scrL'_i \supseteq \scrL_i$ be a subset of the complete linear system consisting of all effective divisors on $\bar X$ linearly equivalent to divisors in $\scrL_i$. Given a place $\lambda$ of $\bar Y$, we write:
\begin{alignat*}{2}
\Gamma_{i, \lambda}
    &   := \nd_\lambda(G_i) \quad
    &&  \text{for generic}\ G_i \in \scrL_i,
    \\
\Gamma'_{i, \lambda}
    &   := \nd_\lambda(G'_i) \quad
    &&  \text{for generic}\ G'_i \in \scrL'_i.
\end{alignat*}
We also write
\begin{align*}
\bar \scrQ_{i, \lambda}
    := \Gamma_{i, \lambda} \cap (\rr^n \times \{0\}),
    \qquad
\bar \scrQ'_{i, \lambda}
    := \Gamma'_{i, \lambda} \cap (\rr^n \times \{0\}).
\end{align*}
Note that
\begin{itemize}
\item since $\scrL_i \subseteq \scrL'_i$, it follows that $\bar \scrQ_{i, \lambda} \subseteq \bar \scrQ'_{i, \lambda}$;
\item $\bar \scrQ_{i, \lambda} = \Gamma_{i, \lambda}$ for all but finitely many $\lambda$; similarly, $\bar \scrQ'_{i, \lambda} = \Gamma'_{i, \lambda}$ for all but finitely many $\lambda$;
\item $\bar \scrQ'_{i, \lambda}$ play the role of $\bar \scrP_i$ from \Cref{sec:sol:ps:2:kstar}; indeed, if $Y = \Kstar$ and $\scrL_i \subseteq \scrL'_i$ are as in \Cref{sec:sol:ps:2:kstar}, then $\bar \scrQ'_{i, \lambda} = \bar \scrP_i$ for all $\lambda \in Y$.
\end{itemize}

\subsubsection{} \label{sec:ps:22:nondeg}
Analogous to the conditions identified in \Cref{sec:ps:2:nondeg:0}, we assume the following hold each place $\lambda$ of $\bar Y$, where $y_\lambda$ is a regular coordinate on $\bar Y$ at $\lambda$:
\begin{prooflist}
\item \label{ps:22:nondeg:f1} for each vertex $(\alpha, \beta) \in \zz^{n+1}$ of $\Gamma_{i,\lambda}$, the coefficient $c_{y_\lambda; \alpha, \beta}(G)$ can be ``chosen freely'' for $G \in \scrL_i$; in other words, if $(\alpha_1, \beta_1), \ldots, (\alpha_N, \beta_N)$ are vertices of $\Gamma_{i, \lambda}$, then $\{(c_{y_\lambda; \alpha_1, \beta_1}(G) : \allowbreak \cdots : \allowbreak c_{y_\lambda; \alpha_N, \beta_N}(G)) : G \in \scrL_i\}$ is Zariski dense in $\pp^{N-1}$;
\item \label{ps:22:nondeg:f0} for each vertex $(\alpha,0) \in \zz^{n} \times \{0\}$ of $\bar \scrQ'_{i, \lambda}$, the coefficient $c_{y_\lambda; \alpha,0}(G')$ can be ``chosen freely'' for $G' \in \scrL'_i$; in other words, if $(\alpha_1,0), \ldots, (\alpha_N,0)$ are vertices of $\bar \scrQ'_{i, \lambda}$, then $\{(c_{y_\lambda; \alpha_1, 0}(G') : \allowbreak \cdots : \allowbreak c_{y_\lambda; \alpha_N, 0}(G')) : G' \in \scrL_i'\}$ is Zariski dense in $\pp^{N-1}$.
\end{prooflist}

The next result, which is our solution to \Cref{prob:ps:22}, follows in a straightforward way by applying the arguments from \Crefrange{sec:ps:2:kstar:notation-1}{sec:ps:2:kstar} to this context (see \Cref{thm:ps:22:nondeg,thm:ps:22:formula}).

\begin{prothm} \label{thm:ps:22}
Consider the set up of \Cref{prob:ps:22}. Let $\scrL'_i \supseteq \scrL_i$ be subsets of the complete linear system consisting of all effective divisors on $\bar X$ linearly equivalent to divisors in $\scrL_i$. Assume:
\begin{enumerate}
\item \label{ps:22:codition:free0} The properties from \Cref{sec:ps:22:nondeg} are satisfied.
\item \label{ps:22:codition:free1} Each $\scrL'_i$ is {\em semi-ample}, i.e.\ there is $d \geq 1$ such that the $\scrL'^{\otimes d}_i$ is base-point free.
\end{enumerate}
Let $Y^\circ$ be a dense open subset of $\bar Y$. Then
\begin{prooflist}
\item \label{ps:22:bound} $\multiso{\scrL_1}{\scrL_{n+1}}{\Kstarn \times Y^\circ} \leq \mult{\scrL_1}{\scrL_{n+1}} - \Delta_{comb}$, where $\mult{\scrL_1}{\scrL_{n+1}}$ is the intersection number of divisors $G_i \in \scrL_i$, and $\Delta_{comb}$ is defined in equation \eqref{eq:ps:22:Delta} below. (The ``comb'' in the subscript of $\Delta_{comb}$ stands for ``combinatorial''.)
\item \label{ps:22:eq} If $\bar \scrQ_{i, \lambda} = \bar \scrQ'_{i, \lambda}$, $i = 1, \ldots, n+1$, for generic $\lambda \in Y$, then
\begin{align}
\multiso{\scrL_1}{\scrL_{n+1}}{\Kstarn \times Y^\circ}
    &= \mult{\scrL_1}{\scrL_{n+1}} - \Delta_{comb}
\label{eq:ps:22:Delta:0}
\end{align}
\item \label{ps:22:nec-suff} Given $G_i \in \scrL_i$, a set of non-degeneracy conditions for the equality $\multiso{G_1}{G_{n+1}}{\Kstarn \times Y^\circ} = \multiso{\scrL_1}{\scrL_{n+1}}{\Kstarn \times Y^\circ}$ are described in \Cref{thm:ps:22:nondeg}. These conditions are both necessary and sufficient for the equality (provided $\multiso{\scrL_1}{\scrL_{n+1}}{\Kstarn \times Y^\circ} > 0$).
\qed
\end{prooflist}
\end{prothm}

\begin{prorem}
Assertion \ref{ps:22:nec-suff} holds provided only property \ref{ps:22:nondeg:f1} of \Cref{sec:ps:22:nondeg} is satisfied (see \Cref{thm:ps:22:nondeg}). For the bound in assertion \ref{ps:22:bound} it suffices that the properties from \Cref{sec:ps:22:nondeg} hold for $\scrL^{\otimes d}_i$ and $\scrL'^{\otimes d}_i$ for some $d \geq 1$. In addition, assertions \ref{ps:22:bound} and \ref{ps:22:eq} remain true even if $Y$ (and consequently, $\bar Y$) is {\em reducible}.
\end{prorem}

\subsubsection{Definition of $\Delta_{comb}$} \label{sec:ps:22:delta}
We obtain the expression for $\Delta_{comb}$ simply by translating the definitions of the analogous terms from the definition of $\Delta$ from \eqref{eq:ps:2:kstar:Delta}, and adding one sum that takes into account the contribution of {\em isolated} points of intersection over the complement of $Y^\circ$. Let
\begin{align}
\begin{split}
\Lambda_i
    &:=
    \begin{cases}
        \{\lambda \in \bar Y: \Gamma_{i, \lambda} \cap (\rr^n \times \{0\}) = \emptyset\}
            &   \text{if}\ 1 \leq i \leq n+1, \\
        \Lambda_{n+1} \cap (\bigcup_{i=1}^n \Lambda_i)
            &   \text{if}\ i = n+2.
    \end{cases}
    \\
\Lambda_{i,k}
    &:= \Lambda_i \setminus \bigcup_{\substack{ 1 \leq j \leq k \\ j \neq i}} \Lambda_{j},
    \qquad
    1 \leq i < k \leq n+1.
    \\
\Lambda^*
    &:= \{\lambda\ \text{is a place of}\ \bar Y: \text{there is precisely one $i_\lambda$ such that $\lambda \in \Lambda_{i_\lambda}$}\}
\end{split}
\label{eq:ps:22:Lambda}
\end{align}
In addition, let $\nu_+$ be the element in $\rnnstar{n+1}$ with coordinates $(0, \ldots, 0, 1)$ with respect to the dual basis. Then 
\begin{align}
\Delta_{comb}
    &:= \sum_{\lambda \in \bar Y} \Delta_{comb, \lambda}
        + \sum_{\lambda \in \Lambda^* \cap (\bar Y \setminus Y^\circ)} \Delta_{comb, H_\lambda, iso}
\label{eq:ps:22:Delta}
\end{align}
where
\begin{align}
\begin{split}
\Delta_{comb, H_\lambda, iso}
    &:= \min_{\Gamma_{i_\lambda,\lambda}}(\nu_+)
        \times
        \multprimeonlysubsup{(\bar \scrQ_{j,\lambda},\bar \scrQ'_{j, \lambda})_{j \neq i_\lambda}}{n+1,int}{*},
        \quad
        \lambda \in \Lambda^*
    \\
\Delta_{comb, \lambda}
    &:= \Delta_{comb, \lambda, \infty} + \Delta_{comb, \lambda, int}
        + \Delta_{comb, H_\lambda, \infty} + \Delta_{comb, H_\lambda, int},
    \\
\Delta_{comb, \lambda, \infty}
    &:= \sum_{1 \leq k \leq n + 1}
        \multonlysubsup{(\Gamma_{j,\lambda},\bar \scrQ'_{j, \lambda})_j}{k,\infty}{*}
    \\
\Delta_{comb, \lambda, int}
    &:= \sum_{\substack{1 \leq k \leq n + 1 \\ \lambda \in \Lambda_k \cap \Lambda_{k+1}}}
        \multonlysubsup{(\Gamma_{j,\lambda},\bar \scrQ'_{j, \lambda})_j}{k,int}{*}
    \\
\Delta_{comb, H_\lambda, \infty}
    &:= \sum_{\substack{1 \leq i < k \leq n+1 \\ \lambda \in \Lambda_{i,k}}}
        \min_{\Gamma_{i,\lambda}}(\nu_+)
        \times
        \multprimeonlysubsup{(\bar \scrQ_{j,\lambda},\bar \scrQ'_{j, \lambda})_{j \neq i}}{k,\infty}{*}
     \\
\Delta_{comb, H_\lambda, int}
    &:= \sum_{\substack{1 \leq i < k \leq n+1 \\ \lambda \in \Lambda_{i,k} \cap \Lambda_{k+1}}}
        \min_{\Gamma_{i,\lambda}}(\nu_+)
        \times
        \multprimeonlysubsup{(\bar \scrQ_{j,\lambda},\bar \scrQ'_{j, \lambda})_{j \neq i}}{k,int}{*}
\end{split}
\label{eq:ps:22:Delta:parts}
\end{align}
where the terms on the right hand side, as defined below, are exactly as the corresponding terms from \Cref{sol:ps:2:kstar:combine}, modulo the following adjustments (note that $\Delta_{comb, H_\lambda, iso}$ is the number of common {\em isolated} zeroes of generic $G_i \in \scrL_i$ on $\Kstarn \times \{\lambda\}$, explaining the ``iso'' in the subscript):
\begin{itemize}
\item replacing the $\bar \scrP_j$ by their analogues $\bar \scrQ'_{j, \lambda}$ (see the last remark of \Cref{sec:ps:22:Gamma}), and
\item noting that $\Gamma^{[n]}_{j,\lambda}$, as defined in \Cref{ps:2:kstar:2}, are precisely $\bar \scrQ_{j, \lambda}$ in the notation of \Cref{sec:ps:22:Gamma}.
\end{itemize}

\begin{align}
\begin{split}
\multonlysubsup{(\Gamma_{j,\lambda},\bar \scrQ'_{j, \lambda})_j}{k,\infty}{*}
	&:=
        \sum_{\nu \in \scrV_{\lambda, \infty}}
            (\min_{\Gamma_{k,\lambda}}(\nu) - \min_{\bar \scrQ'_{k,\lambda}}(\nu))
    \\
    &\quad \qquad
        \times
        \mv'_{n, \nu}(
        \In_{\nu}(\Gamma_{1,\lambda}), \ldots, \In_{\nu}(\Gamma_{k-1,\lambda}),
    \\
    &\quad \qquad \quad \qquad \quad \qquad
        \In_{\nu}(\bar \scrQ'_{k+1, \lambda}), \ldots, \In_{\nu}(\bar \scrQ'_{n+1, \lambda})
    )
 \\
 \multonlysubsup{(\Gamma_{j,\lambda},\bar \scrQ'_{j,\lambda})_j}{k,int}{*}
	&:=
        \min_{\Gamma_{k,\lambda}}(\nu_+)
    \\
    &\quad \qquad
        \times
        \mv'_{n, \nu_+}(
            \In_{\nu_+}(\Gamma_{1,\lambda}), \ldots, \In_{\nu_{+}}(\Gamma_{k-1,\lambda}),
    \\
    &\quad \qquad \quad \qquad \quad \qquad
            \bar \scrQ'_{k+1, \lambda}, \ldots, \bar \scrQ'_{n+1, \lambda}
        )
    \\
\multprimeonlysubsup{(\bar \scrQ_{j,\lambda},\bar \scrQ'_{j, \lambda})_{j \neq i}}{k,\infty}{*}
	&:=
        \sum_{\nu \in \scrV^{[n]}_{\infty}}
            (\min_{\bar \scrQ_{k,\lambda}}(\nu) - \min_{\bar \scrQ'_{k,\lambda}}(\nu))
    \\
    &\quad \qquad
        \times
        \mv'_{n-1, \nu}
            (
            \In_{\nu}(\bar \scrQ_{1,\lambda}),
            \ldots,
            \hat{\In_{\nu}(}\bar{\scrQ}_{i,\lambda}),
            \ldots,
            \In_{\nu}(\bar \scrQ_{k-1,\lambda}),
    \\
    &\quad \qquad \quad \qquad \quad \qquad
            \In_{\nu}(\bar \scrQ'_{k+1, \lambda}), \ldots, \In_{\nu}(\bar \scrQ'_{n+1, \lambda})
            )
    \\
\multprimeonlysubsup{(\bar \scrQ_{j,\lambda},\bar \scrQ'_{j, \lambda})_{j \neq i}}{k,int}{*}
	&:=
        \mv_{n}(
            \bar \scrQ_{1,\lambda},
            \ldots,
            \overset{\hat{}}{\bar{\scrQ}}_{i, \lambda},
            \ldots,
            \bar \scrQ_{k,\lambda},
            \bar \scrQ'_{k+1,\lambda}, \ldots, \bar \scrQ'_{n+1,\lambda}
        )
\end{split}
\label{eq:ps:22:Delta:parts:mult}
\end{align}

\begin{proexample}
\Cref{thm:ps:22} is useful for estimating $\multiso{\scrL_1}{\scrL_{n+1}}{\Kstarn \times Y^\circ}$ only if one knows how to estimate the intersection number $\mult{\scrL_1}{\scrL_{n+1}}$ on $\bar X \supseteq \Kstarn \times \bar Y$. Philippon and Sombra \cite{philippon-sombra} considered a natural scenario in which the latter term has a simple expression, namely when the following hold:
\begin{itemize}
\item $\bar X$ is equipped with ``projection'' maps $\pi_Y: \bar X \to \bar Y$ and $\pi_i:\bar X \to \xpp{\scrP_i}$, $i = 0, \ldots, n$, where $\xpp{\scrP_i}$ are toric varieties corresponding to convex integral polytopes $\scrP_i$ of dimension $\leq n$; this is true for example when $\bar X \cong \xpp{\sum_i \scrP_i} \times \bar Y$, or more generally, when $\bar X$ is a ``toric variety over the curve'' $\bar Y$ as considered in \cite{philippon-sombra}.
\item $\scrL_i = \pi_Y^*(L_i) \otimes \pi_i^*(\scrL_{\scrP_i})$, where $\scrL_{\scrP_i}$ are the linear systems associated to $\scrP_i$ on $\xpp{\scrP_i}$, and $L_i$ are linear systems on $Y$ with degree $\geq 0$.
\end{itemize}
In this case it is straightforward to check that all hypothesis of \Cref{thm:ps:22} are satisfied with $\scrL_i$ and $\scrL'_i := \scrL_i$, and
\begin{align}
\begin{split}
\mult{\scrL_1}{\scrL_{n+1}}
    &= \sum_{i=1}^{n+1} \deg(L_i)\mv_n(\scrP_1, \ldots, \hat \scrP_i, \ldots, \scrP_{n+1}), \\
\bar \scrQ_{i, \lambda}
    &= \bar \scrQ'_{i, \lambda}
    = \scrP_i\qquad \text{for each}\ i, \lambda.
\end{split} \label{ex:ps:22:ps}
\end{align}
Substituting these values in identity \eqref{eq:ps:22:Delta:0} yields a combinatorial formula for  $\multiso{\scrL_1}{\scrL_{n+1}}{\Kstarn \times Y^\circ}$. In the case that $Y^\circ = \bar Y$, by \cite[Theorem 1.5]{philippon-sombra}, the resulting number equals the expression in terms of mixed integrals from \cite[Theorem 1.5]{philippon-sombra}.
\end{proexample}

\appendix

\section{Generic intersection multiplicity at a nonsingular point} \label{sec:newton:0}
In this section we recall basic results {\cite[Theorems IX.1, IX.8]{howmanyzeroes}} on the computation of intersection multiplicity of $n$ hypersurfaces at a nonsingular point on an $n$-dimensional variety and some relevant notation that we use in subsequent sections.

\subsection{} \label{notation:mv}
The $n$-dimensional {\em mixed volume} is the unique symmetric multiadditive functional $\mv$ on $n$-tuples of polytopes in $\rr^n$ such that $\mv(\scrP, \ldots, \scrP) = n!\vol_n(\scrP)$ for each polytope $\scrP$, where $\vol_n$ is the $n$-dimensional Euclidean volume.

\subsection{} \label{notation:nd}
Let $\scrA$ be a (possibly infinite) subset of $\znonnegg{n}$. The convex hull of $\scrA + \rnonnegg{n}$ in $\rr^n$ is a convex polyhedron; the {\em Newton diagram} $\nd(\scrA)$ of $\scrA$ is the union of the compact faces of this polyhedron. Given variables $x_1, \ldots, x_n$, the {\em support} of a power series $f = \sum_\alpha c_\alpha x^\alpha$ in $(x_1, \ldots, x_n)$, denoted $\supp(f)$, is the set of all $\alpha$ such that $c_\alpha \neq 0$. The Newton diagram of $f$, denoted $\nd(f)$, is the Newton diagram of $\supp(f)$.

\subsection{} \label{notation:[]I}
We write $[n] := \{1, \ldots, n\}$. If $I \subseteq [n]$ and $k$ is a field, we write $k^I$ for the ``$|I|$-dimensional coordinate subspace'' $\{(x_1, \ldots, x_n) \in k^n: x_i =  0\ \text{if}\ i \not\in I\}$ of $k^n$. By $\pi_I: k^n \to k^I$ we denote the natural projection in the coordinates indexed by $I$. If $I = \emptyset$, then note that $k^I$ is simply the origin.

\subsection{} \label{notaion:wt}
Let $\nu$ be a weighted order on $\kk[x_1, \ldots, x_n]$ corresponding to weights $\nu_j$ for $x_j$, $j = 1, \ldots, n$. We identify $\nu$ with the element in $\rnstar$ with coordinates $(\nu_1, \ldots, \nu_n)$ with respect to the dual basis. For $\scrS \subseteq \rr^n$, we write $\In_\nu(\scrS) := \{\alpha \in \scrS: \langle \nu, \alpha \rangle = \inf_\scrS(\nu)\}$. The ``initial form'' of $f = \sum_\alpha c_\alpha x^\alpha$ with respect to $\nu$ is $\In_\nu(f) := \sum_{\alpha \in \In_\nu(\supp(f))} c_\alpha x^\alpha$. More generally, if $\supp(f) \subseteq \scrS$, we write
\begin{align*}
\In_{\scrS, \nu}(f)
	&:= \sum_{\alpha \in \In_\nu(\scrS)} c_\alpha x^\alpha
    =
	\begin{cases}
	\In_\nu(f) & \text{if}\ \supp(f) \cap \In_\nu(\scrS) \neq \emptyset,\\
	0 & \text{otherwise.}
	\end{cases}
\end{align*}
We say that $\nu$ is {\em centered at infinity} if $\nu(x_i) < 0$ for some $i \in [n]$. Given $I \subseteq [n]$, we say that $\nu$ is {\em centered at $\kk^I$} if $\nu(x_i) \geq 0$ for each $i \in I$ and $\nu(x_{i'}) > 0$ for each $i' \in [n]\setminus I$; in particular, $\nu$ is {\em centered at the origin} if each $\nu_i$ is positive. If $\nu$ is centered at the origin, then it also extends to a weighted order on the ring of power series in $(x_1, \ldots, x_n)$. We say that $\nu$ is {\em primitive} if it is nonzero and the greatest common divisor of $\nu_1, \ldots, \nu_n$ is $1$.

\subsection{} \label{notation:mult*}
The intersection multiplicity of $f_1, \ldots, f_n \in \kk[[x_1, \ldots, x_n]]$ at the origin is
\begin{align*}
\multfzero &:= \dim_\kk \kk[[x_1, \ldots, x_n]]/\langle f_1, \ldots, f_n \rangle
\end{align*}
Given Newton diagrams $\Gamma_1, \ldots, \Gamma_n$ in $\rr^n$, define
\begin{align*}
\multGammazero
    &:= \min\{\multfzero: \supp(f_j) \subseteq \Gamma_j  + \rnonnegg{n},\ j = 1, \ldots, n \}
\end{align*}
We now recall the basic result regarding $\multGammazero$. It gives an expression of $\multGammazero$ in terms of the following quantity:
\begin{align*}
\multzerostar{\Gamma_1}{\Gamma_n}
	&:=  \sum_{\nu \in \scrV'_0} \min_{\Gamma_1}(\nu) ~
		\mv'_{n-1, \nu}(\In_\nu(\Gamma_2), \ldots, \In_\nu(\Gamma_n))
\end{align*}
where $\scrV'_0$ is the set of primitive weighted orders centered at the origin, and $\mv'_{n-1,\nu}$ is the $(n-1)$-dimensional mixed volume of $\psi_\nu(\In_\nu(\Gamma_j) + \alpha_j)$, $j = 2, \ldots, n$, where $\alpha_j$ is an arbitrary element in $\zz^n$ such that $\In_\nu(\Gamma_j) + \alpha_j \subseteq \rnnuperp := \{\alpha \in \rr^n: \langle \nu, \alpha \rangle = 0\}$, and $\psi_\nu:\rnnuperp \cap \zz^n \to \zz^{n-1}$ is an arbitrary isomorphism of $\zz$-modules. 

\begin{thm}[{\cite[Theorems IX.1, IX.8]{howmanyzeroes}}] \label{thm:mult0}
Let $\Gamma := (\Gamma_1, \ldots, \Gamma_n)$ be a collection of Newton diagrams in $\znonnegg{n}$. For each $I \subseteq [n]$, let $\tiGamma := \{j: \Gamma_j \cap \rr^I \neq \emptyset\}$ be the set of all indices $j$ such that $\Gamma_j$ touches $\rr^I$. Define
\begin{align*}
\tGammaOne:= \{I \subseteq [n]: I \neq \emptyset,\ |\tiGamma| = |I|,\ 1 \in \tiGamma\}
\end{align*}
Then
\begin{enumerate}
\item If $0 \not\in \bigcup_j \Gamma_j$ and there is $I \subset [n]$ such that $|\tiGamma| < |I|$, then $\multGammazero = \infty$.
\item \label{mult0:formula} Otherwise
\begin{align*}
\multGammazero
	&= \sum_{I \in \tGammaOne}
							\multzerostar{\Gamma_1 \cap \rr^I, \Gamma_{j_2} \cap \rr^I}{\Gamma_{j_{|I|}} \cap \rr^I} \\
    &\qquad \qquad \quad
							\times
							\multzero{\pi_{[n]\setminus I}(\Gamma_{j'_1})}{\pi_{[n]\setminus I}(\Gamma_{j'_{n-|I|}})}
\end{align*}
where for each $I \in \tGammaOne$, $j_1 = 1, j_2, \ldots, j_{|I|}$ are elements of $\tiGamma$, and $j'_1, \ldots, j'_{n-|I|}$ are elements of $[n]\setminus \tiGamma$.
\end{enumerate}
Pick $f_1, \ldots, f_n \in \kk[[x_1, \ldots, x_n]]$ such that $\supp(f_j) \subseteq \Gamma_j  + \rnonnegg{n}$, $j = 1, \ldots, n$. Then it is clear that $\multfzero \geq \multGammazero$.
\begin{enumerate}[resume]
\item \label{mult0:nondegeneracy} In the situation of assertion \eqref{mult0:formula}, $\multfzero = \multGammazero$ if and only if the following ``non-degeneracy'' condition holds\footnote{There is a more ``efficient'' version of the non-degeneracy condition which allows to disregard certain subsets of $[n]$ {\cite[Theorem IX.9]{howmanyzeroes}}.}: for each nonempty subset $I$ of $[n]$ and each weighted order $\nu$ centered at the origin, there is no common root of $\In_{\Gamma_j \cap \rr^I, \nu}(f_j|_{\kk^I})$, $j = 1, \ldots, n$, on $(\kk\setminus\{0\})^n$; this is a (nonempty) Zariski open condition on the set of all $(f_1, \ldots, f_n)$ with prescribed Newton diagrams.
\end{enumerate}
\end{thm}

\section{Generic number of isolated solutions on $\kk^n$ and its open subsets} \label{sec:newton:1}

\subsection{} \label{notation:affine:0}
For polynomials $f_1, \ldots, f_n$, and any Zariski open subset $U$ of $\kk^n$, let $\multfiso{U}$ be the sum of intersection multiplicities of $f_1, \ldots, f_n$ at all the isolated points of $V(f_1, \ldots, f_n) \cap U$. Given a collection $\scrA := (\scrA_1, \ldots, \scrA_n)$ of finite subsets of $\znonnegn$, define
\begin{align*}
\scrL(\scrA)
    &:= \{(f_1, \ldots, f_n): f_j \in \kk[x_1, \ldots, x_n],\ \supp(f_j) \subseteq \scrA_j,\ j = 1, \ldots, n\} \\
\multAiso{U}
    &:= \max\{\multfiso{U}: (f_1, \ldots, f_n) \in \scrL(\scrA)\}
\end{align*}
For $I \subseteq [n]$, let $\tiA := \{j: \scrA_j \cap \rr^I \neq \emptyset\}$ as in \Cref{thm:mult0}, and let
\begin{align*}
\excA
    &:= \{I \subseteq [n]:\ \text{there is $\tilde I \supseteq I$ such that $|\tii{\tilde I}{\scrA}| < |\tilde I|$}\} \\
\excU
    &:= \{I \subseteq [n]: \kk^I \cap U = \emptyset\}, \\
\touchUA
    & := \{I \subseteq [n]: I \notin \excU \cup \excA,\ |\tiA| = |I|\}.
\end{align*}
It is possible that $\emptyset$ (i.e.\ the empty set) is in $\touchUA$; this is the case if and only if the origin is in $U$ and $0 < \multAzero < \infty$.

\subsection{}
The justification of the above definitions is due to the following (easy-to-verify) observations:
\begin{enumerate}
\item If $I \in \excA$, then no point of $V(f_1, \ldots, f_n) \cap \kk^I$ is isolated in $V(f_1, \ldots, f_n)$ whenever $(f_1, \ldots, f_n) \in \scrL(\scrA)$.
\item Write
\begin{align*}
\Kstarnn{I}
    &:= \kk^I \setminus V(\prod_{i \in I} x_i)
    = \{(x_1, \ldots, x_n) \in \kk^n: x_i = 0\ \text{if and only if}\ i \not\in I\}
\end{align*}
If $I \not\in \touchUA \cup \excA$, then $\Kstarnn{I} \cap V(f_1, \ldots, f_n) \cap U = \emptyset$ for generic $(f_1, \ldots, f_n) \in \scrL(\scrA)$.
\end{enumerate}

\begin{thm}[Khovanskii, see {\cite[Theorem X.4]{howmanyzeroes}}] \label{thm:affine-bkk}
Let $\scrP_j$ be the convex hull of $\scrA_j$, $j = 1, \ldots, n$. Then
\begin{align*}
\multAiso{U}
	&= \sum_{I \in \touchUA}
							\mv_{|I|}(\scrP_{j_1} \cap \rr^I, \ldots, \scrP_{j_{|I|}} \cap \rr^I)
    \\
    &\qquad \qquad \quad
							\times
							\multzero{\nd(\pi_{[n]\setminus I}(\scrP_{j'_1}))}{\nd(\pi_{[n]\setminus I}(\scrP_{j'_{n-|I|}}))}
\end{align*}
where for each $I \in \touchUA$, $j_1 , \ldots, j_{|I|}$ are the elements of $\tiA$, and $j'_1, \ldots, j'_{n-|I|}$ are the elements of $[n]\setminus \tiA$, and $\multzero{\cdot}{\cdot}$ is the generic intersection multiplicity at the origin from \Cref{thm:mult0}.
\end{thm}

We now describe the non-degeneracy condition which characterizes the $(f_1, \ldots, f_n) \in \scrL(\scrA)$ such that $\multfiso{U} = \multAiso{U}$. First we need some notation.

\subsection{}
Let $\scrA := (\scrA_1, \ldots, \scrA_n)$ be a collection of finite subsets of $\znonnegn$ and $I \subseteq [n]$.
\begin{defnlist}
\item We say that $\scrA$ is {\em $\rr^I$-dependent} if there is a nonempty subset $J \subseteq [n]$ such that $\scrA_j \cap \rr^I$ is nonempty for each $j \in J$, and
\begin{align*}
\dim(\sum_{j \in J} \conv(\scrA_j \cap \rr^I)) < |J|
\end{align*}
\item We say that $\scrA$ is {\em hereditarily $\rr^I$-dependent} if $\scrA$ is $\rr^I$-dependent and there is $I' \supseteq I$ such that
\begin{defnlist}
\item $\scrA$ is $\rr^{I'}$-dependent,
\item $|\tii{I'}{\scrA}| = |I'|$,
\item $|\tii{\tilde I}{\scrA}| > |\tilde I|$ for each $\tilde I$ such that $I \subseteq \tilde I \subsetneq I'$.
\end{defnlist}
\end{defnlist}

\subsection{} \label{sec:affine-bkk:nondeg}
Define
\begin{align*}
\dUA &:= \{I \subseteq [n]: I \not \in \excU \cup \excA,\ \scrA\ \text{is hereditarily $\rr^I$-dependent}\}  \\
\iUA &:= \{I \subseteq [n]: I \not \in \excU \cup \excA,\ \scrA\ \text{is not hereditarily $\rr^I$-dependent}\}
\end{align*}
We say that polynomials $f_1, \ldots, f_n$ are {\em $(U,\scrA)$-non-degenerate} if the following conditions are true:
\begin{defnlist}
\item \label{U-property} For each nonempty $I \in \iUA$, there is no common zero of $f_1|_{\kk^I}, \ldots, f_n|_{\kk^I}$ on $\Kstarnn{I} \setminus U$ (note that this condition is vacuously true when $U = \kk^n$, or more generally, when $U = \kk^n \setminus \bigcup_{I \in \scrI} \kk^I$ for some collection $\scrI$ of subsets of $[n]$),
\item \label{iUA-property} For each nonempty $I \in \iUA$ and for each weighted order $\nu$ on $\kk[x_i: i \in I]$ such that $\nu$ is centered at infinity or at $\Kstarnn{I'}$ for some $I' \in \excU \cup \excA \cup \dUA$, there is no common zero of $\In_{\scrA^I_1, \nu}(f_1|_{\kk^I}), \ldots, \In_{\scrA^I_n,\nu}(f_n|_{\kk^I})$ on $\Kstarn$, where
\begin{align*}
\scrA^I_j &:= \scrA_j \cap \rr^I
\end{align*}
\item \label{dUA-property}  For each nonempty $I \in \dUA$ and for each weighted order $\nu$ on $\kk[x_i: i \in I]$ such that $\nu$ is centered at $\Kstarnn{I'}$ for some $I' \in \iUA$, there is no common zero of $\In_{\scrA^I_1, \nu}(f_1|_{\kk^I}), \allowbreak \ldots, \allowbreak \In_{\scrA^I_n,\nu}(f_n|_{\kk^I})$ on $\Kstarn$.	
\end{defnlist}

\begin{thm}[{\cite[Theorem X.22]{howmanyzeroes}}] \label{thm:affine-bkk:nondeg}
Assume $\multAiso{U} > 0$. Then for each $(f_1, \ldots, f_n) \in \scrL(\scrA)$, the following are equivalent:
\begin{enumerate}
\item \label{non-deg-1-0} $\multfiso{U} = \multAiso{U}$,
\item \label{non-deg-1-1}  $f_1, \ldots, f_n$ are $(U,\scrA)$-non-degenerate.
\end{enumerate}
The collection $\scrN(U, \scrA)$ of all $(U, \scrA)$-non-degenerate $(f_1, \ldots, f_n) \in \scrL(\scrA)$ is a nonempty Zariski open subset of $\scrL(\scrA)$.
\end{thm}

\section{Order of vanishing along branches intersecting the torus} \label{sec:mult0:t}
\subsection{}
If a nonsingular point $O$ on an $n$-dimensional variety $X$ is an isolated point on the set of zeroes $V(f_1, \ldots, f_n)$ of regular functions $f_1, \ldots, f_n$ on $X$, then $V(f_1, \ldots, f_{n-1})$ is a curve near $O$, and the sum of the order of vanishing of $f_n$ along the branches of this curve is precisely the intersection multiplicity of $f_1, \ldots, f_n$ at $O$, which can be estimated in terms of Newton diagrams of the $f_i$ (\Cref{thm:mult0}). In this section we consider the case that $O$ has a neighborhood isomorphic to a product with a torus, and allow branches that ``go to infinity'' with respect to coordinates on the torus.

\subsection{}
Let $X := \Kstarn \times W$ for some variety $W$, and $\lambda$ be a nonsingular point on $W$. In our applications $W$ would usually be a open nonsingular subset of a proper variety. Let $(w_1, \ldots, w_k)$ be {\em regular coordinates}\footnote{We say $(g_1, \ldots, g_k)$ are {\em regular coordinates} at a nonsingular point $z$ of a variety $Z$ if each $g_i \in \local{Z}{z}$, and $\hatlocal{Z}{z} \cong \kk[[g_1 - g_1(z), \ldots, g_k - g_k(z)]]$.} on $W$ at $\lambda$, which are also {\em centered at $\lambda$}, i.e.\ $w_i(\lambda) = 0$. Choose coordinates $(x_1, \ldots, x_n)$ on $\Kstarn$. For $f \in R_{\lambda} := \local{W}{\lambda}[x_1, x_1^{-1}, \ldots, x_n, x_n^{-1}]$, expressing the elements of $\local{W}{\lambda}$ as power series in $(w_1, \ldots, w_k)$, we may write $f = \sum_{\alpha, \beta}c_{\alpha, \beta} x^{\alpha}w^\beta$ where $c_{\alpha, \beta} \in \kk$, $\alpha$ vary over a {\em finite} subset of $\zz^n$, and $\beta$ vary over a (possibly infinite) subset of $\znonnegg{k}$. The {\em extended directional Newton diagram} and the {\em directional Newton diagram} of $f$ at $\lambda$ with respect to $(x,w)$-coordinates are:
\begin{align*}
\nd^+_\lambda(f)
    &:= \text{convex hull of}\ \{(\alpha, \beta) + (0, \ldots, 0, \epsilon_1, \ldots, \epsilon_k): \epsilon_i \geq 0,\ c_{\alpha,\beta} \neq 0\}
    \subseteq \rr^{n+k}, \\
\nd_\lambda(f)
    &:= \text{union of compact faces of}\ \nd^+_\lambda(f).
\end{align*}

\subsection{} \label{sec:prod-space:nd}
If $\Gamma \supseteq \nd_\lambda(f)$, and if $\nu$ is a weighted order with respect to $(x,w)$-coordinates which is {\em centered at $\lambda$}, i.e.\ $\nu(w_i) > 0$ for each $i$, then the corresponding {\em initial form} (as defined in \Cref{notaion:wt}) of $f$ is:
\begin{align*}
\In_{\Gamma, \lambda, \nu}(f)
    &:= \sum_{(\alpha, \beta) \in \In_\nu(\Gamma)}
            c_{\alpha, \beta}(f) x^\alpha w^\beta
    \\
\In_{\lambda, \nu}(f)
    &:= \In_{\nd_\lambda(f), \lambda, \nu}(f)
\end{align*}
Let $B$ be a branch (see \Cref{sec:branch-defn} on Page \pageref{sec:branch-defn}) of a curve on $X$ on which no $x_i$ or $w_j$ vanishes identically. If $\ord_B(w_j) > 0$ for each $j$, we say that $B$ is {\em centered over} $\lambda$, and write $\nu_{\lambda, B}$ for the weighted order $(x,w)$-coordinates induced by the order function $\ord_B$, i.e.\ $\nu_{\lambda, B}(u) = \ord_B(u)$ whenever $u$ is one of the $x_i$ or $w_j$.

\subsection{}
Let $\{g_i\}$ be either a finite collection of elements in $R_{\lambda} := \local{W}{\lambda}[x_1, x_1^{-1}, \ldots, x_n, x_n^{-1}]$ or Cartier divisors on $X$. We say that $g_i$ are {\em non-degenerate at $\lambda$ in codimension $m$} if they satisfy the following condition: for each weighted order $\nu$ centered at $\lambda$ such that
\begin{align*}
\dim(\sum_i \In_\nu(\nd_\lambda(g_i))) \leq n + k - m
\end{align*}
there is no common root of all $\In_{\lambda, \nu}(g_i)$ on $\Kstarnn{n+k}$. 

\begin{lemma} \label{thm:mult0:t}
Let $f_1, \ldots, f_{n+k-1}$ be regular functions on $X := \Kstarn \times W$ which are non-degenerate at $\lambda$ in codimension two, and let $\nu$ be a primitive weighted order in $(x,w)$-coordinates centered at $\lambda$.
\begin{enumerate}
\item \label{mult0:t:finite} There can be at most finitely many branches of curves contained in $C := V(f_1,\ldots, f_{n+k-1})$ such that $\nu_{\lambda, B} \sim \nu$ (i.e.\ $\nu_{\lambda, B} = m\nu$ for some $m > 0$).
\item For each $f \in R_\lambda := \local{W}{\lambda}[x_1, x_1^{-1}, \ldots, x_n, x_n^{-1}]$,
\begin{align*}
\sum_{\substack{\text{branch}\ B\ \text{of}\ C\\ \nu_{\lambda, B} \sim \nu}} m_B \ord_B(f|_C)
	&\geq
        \min_{\nd_\lambda(f)}(\nu) ~
		\mv'_{n+k-1,\nu}(\In_{\nu}(\nd_\lambda(f_1)), \ldots, \In_{\nu}(\nd_\lambda(f_{n+k-1})))
\end{align*}
where $\mv'_{\cdot, \cdot}$ is defined as in \Cref{notation:mult*}, and $m_B$ is the multiplicity of the irreducible component containing $B$ in $C$.
\item The above relation is satisfied with an equality if and only if $\In_{\lambda, \nu}(f_1), \ldots, \In_{\lambda, \nu}(f_{n+k-1}), \allowbreak \In_{\lambda, \nu}(f)$ are non-degenerate at $\lambda$ in codimension one.
\end{enumerate}
\end{lemma}

\begin{proof}
Following the notation from \Cref{thm:mult0} we write $\rr^{[n]}$ for the coordinate hyperplane of $\rr^{n+k}$ generated by the first $n$ coordinates, and $\pi_{[n]}: \rr^{n+k} \to \rr^{[n]}$ for the natural projection. Let $\scrQ$ be the convex hull of $\nd_\lambda(\prod_i(f_i))$ in $\rr^{n+k}$. Pick an arbitrary $n$-dimensional polytope $\scrQ_0$ in $\rr^{[n]}$. Let $\scrE$ be the collection of all ``monomials'' $x^\alpha w^\beta$ such that $(\alpha, \beta)$ is in $\scrQ' := \pi^{[n]}(\scrQ) + \scrQ_0$, and $X'$ be the corresponding ``blow up'', i.e.\ $X'$ is the closure in $\pp^{N-1} \times W'$ of the graph of the map $W' \setminus \{\lambda\} \to \pp^{N-1}$ defined by the monomials in $\scrE$, where
\begin{itemize}
\item $N := |\scrE|$, and
\item $W'$ is a neighborhood of $\lambda$ in $W$ where all the $w_i$ are defined.
\end{itemize}
If $\sigma: X' \to W'$ is the projection map, then it follows from basic toric geometry that
\begin{prooflist}
\item $\sigma^{-1}(\lambda)$ is the union of toric varieties $\xpp{\scrF}$ corresponding to ``lower faces'' $\scrF$ of $\scrQ'$, i.e.\ the faces corresponding to inner normals $\nu = (\nu_1, \ldots, \nu_{n+k})$ such that $\nu_{n+j} > 0$ for each $j = 1, \ldots, k$;
\item the restriction of the ``strict transform'' of each $f_i$ to $\xpp{\scrF}$ is determined by the corresponding initial form of $f_i$;
\item if $B$ is a branch of a curve centered over $\lambda$, then the center of $B$ on $X'$ is on $\xpp{\scrF}$, where $\scrF$ is the face of $\scrQ'$ with inner normal $\nu_{\lambda, B}$.
\end{prooflist}
%
The assertions of \Cref{thm:mult0:t} follows in a standard way from these observations (see e.g.\ \cite[Corollary VII.38]{howmanyzeroes}).
\end{proof}

\section{
The Philippon-Sombra problem on the product of the torus with a curve
} \label{sec:ps:22:iff}
In this section we prove \Cref{thm:ps:22}. \Cref{thm:ps:22:nondeg} proves the non-degeneracy conditions and \Cref{thm:ps:22:formula} proves the formula.

\subsection{} \label{ps:22:nondeg:def1}
Consider the set up of \Cref{prob:ps:22}. 
Recall from \Cref{sec:ps:22:delta} that $\Lambda^*$ is the (finite) collection of all places $\lambda$ of $\bar Y$ for which there is precisely one $i_\lambda$ such that $\bar \scrQ_{i_\lambda, \lambda} = \Gamma_{i_\lambda, \lambda} \cap (\rr^n \times \{0\}) = \emptyset$. We define
\begin{align*}
\Lambda^{**}
    &:= \{\lambda \in \Lambda^*: \dim(\sum_{i \in I} \bar \scrQ_{i, \lambda}) \geq |I|\ \text{for all}\ I \subseteq [n+1]\setminus \{i_\lambda\}\}
    \\
    &= \{\lambda \in \Lambda^*: \mv_n(\bar \scrQ_{i, \lambda} : i \neq i_\lambda) \neq 0\}
\end{align*}

\subsection{} \label{ps:22:nondeg:prop0}
Let $\lambda$ be a place of the curve $\bar Y$. For each $G_i \in \scrL_i$ and each weighted order $\nu$ with respect to $(x_1, \ldots, x_n, y)$-coordinates such that $\nu(y) > 0$, the corresponding {\em initial form} $\In_{\Gamma, \lambda, \nu}(G_i)$ was defined in \Cref{sec:ps:22:Initial} for each $\Gamma \supseteq \Gamma_{i, \lambda}$. To simplify the notation, we will write
\begin{align*}
\In_{i, \lambda, \nu}(G_i) &:= \In_{\Gamma_{i,\lambda}, \lambda,\nu}(G_i)
\end{align*}
Recall that $\In_{\Gamma, \lambda, \nu}(G_i)$, and consequently $\In_{i, \lambda, \nu}(G_i)$ as well, depends on the choice of a regular coordinate $y_\lambda$ at $\lambda$. However, \Cref{rem:ps:22:Initial} implies that the following properties do {\em not} depend on the choice of $y_\lambda$ when $G_{i_j} \in \scrL_{i_j}$, $1 \leq i_1 < \cdots < i_k \leq n+1$:
\begin{itemize}
\item $G_{i_1}, \ldots, G_{i_k}$ are said to be {\em non-degenerate at $\lambda$} if the Laurent polynomials $\In_{i_j,\lambda,\nu}(G_{i_j})$, $j = 1, \ldots, k$, have no common zero in $\Kstarnn{n+1}$ for every weighted order $\nu$ with respect to $(x_1, \ldots, x_n, y)$-coordinates such that $\nu(y) > 0$.

\item $G_{i_1}, \ldots, G_{i_k}$ are said to be {\em non-degenerate at $\infty$ at $\lambda$} if the Laurent polynomials $\In_{i_j,\lambda,\nu}(G_{i_j})$, $j = 1, \ldots, k$, have no common zero in $\Kstarnn{n+1}$ for every weighted order $\nu$ with respect to $(x_1, \ldots, x_n, y)$-coordinates such that $\nu(y) > 0$ and $\nu(x_s) \neq 0$ for some $s$, $1 \leq s \leq n$.
\end{itemize}

\subsection{}
Below we often abuse the notation and write ``$\lambda \in \bar Y$'' to mean ``$\lambda$ is a place of $\bar Y$''. Similarly, in the case that $\lambda$ is a place of $\bar Y$, we often write $\Kstarn \times \{\lambda\}$ for the set $\Kstarn \times \{\Center(\lambda)\} \subseteq \bar X$.

\begin{thm} \label{thm:ps:22:nondeg}
Assume property \ref{ps:22:nondeg:f1} of \Cref{sec:ps:22:nondeg} is satisfied. Let $G_i \in \scrL_i$, $i = 1, \ldots, n+1$, and $Y^\circ$ be a dense open subset of $\bar Y$. Then
\begin{enumerate}
\item \label{ps:22:nondeg:sufficient} $\multiso{G_1}{G_{n+1}}{\Kstarn \times Y^\circ} = \multiso{\scrL_1}{\scrL_{n+1}}{\Kstarn \times Y^\circ}$ if the following properties hold:
\begin{enumerate}
\item \label{ps:22:nondeg:infty} $G_1, \ldots, G_{n+1}$ are non-degenerate at $\infty$ at each $\lambda \in \bar Y$;
\item \label{ps:22:nondeg:infty:**} $G_j|_{\Kstarn \times \{\lambda\}}$, $j = 1, \ldots, \hat{i}_\lambda, \ldots, n+1$, are non-degenerate at $\infty$ at each $\lambda \in Y^\circ \cap \Lambda^{**}$ (where $\Lambda^{**}$ is as in \Cref{ps:22:nondeg:def1});
\item \label{ps:22:nondeg:all} $G_1, \ldots, G_{n+1}$ are non-degenerate at each $\lambda \in Y'^\circ := (\bar Y \setminus Y^\circ) \cup (\bigcup_{i<j} (\Lambda_i \cap \Lambda_j)) \bigcup (\Lambda^* \setminus \Lambda^{**})$, where $\Lambda_i, \Lambda^*$ are as in \Cref{sec:ps:22:delta}.
\end{enumerate}
\item \label{ps:22:nondeg:necessary} If 
    $\multiso{\scrL_1}{\scrL_{n+1}}{\Kstarn \times Y^\circ} > 0$, then  $\multiso{G_1}{G_{n+1}}{\Kstarn \times Y^\circ} = \multiso{\scrL_1}{\scrL_{n+1}}{\Kstarn \times Y^\circ}$ {\em only if} properties \eqref{ps:22:nondeg:infty} to \eqref{ps:22:nondeg:all} hold.
\end{enumerate}
\end{thm}

\begin{rem*}
\Cref{thm:ps:22:nondeg} immediately extends to the case that $Y$ (and consequently, $\bar Y$) is {\em reducible}. However, we found the resulting necessary and sufficient conditions a bit too cumbersome to include here.
\end{rem*}

\begin{proof}[Proof of \Cref{thm:ps:22:nondeg}]
We adapt Bernstein's \cite{bern} arguments following the approach outlined in \cite{howmanyzeroes}.

\subsubsection{Proof of assertion \eqref{ps:22:nondeg:sufficient}}
Given $F_i, G_i \in \scrL_i$, the linear combination $H_i(t) := G_i + tF_i$ defines an element in $\scrL_i$ for generic $t \in \kk$ since $F_i$ and $G_i$ are linearly equivalent. Let $C$ be the union of one dimensional irreducible components of $V(H_1, \ldots, H_{n+1}) \subseteq \bar X \times \kk$ which are not contained in $(\bar X \setminus (\Kstarn \times Y^\circ)) \times \kk$. If $\multiso{G_1}{G_{n+1}}{\Kstarn \times Y^\circ} < \multiso{F_1}{F_{n+1}}{\Kstarn \times Y^\circ}$, then we may take a {\em branch} (see \Cref{sec:branch-defn} on Page \pageref{sec:branch-defn}) $B$ of $C$ which is centered at $(x,0)$ for $x \in \bar X$, and one of the following holds:
\begin{prooflist}
\item \label{deg:suff:non-iso} $x$ belongs to a non-isolated component of $(\bigcap_i G_i) \cap (\Kstarn \times Y^\circ)$,
\item \label{deg:suff:Y'} or $x \in \Kstarn \times (\bar Y \setminus Y^\circ)$,
\item \label{deg:suff:inf} or $x \in \bar X \setminus (\Kstarn \times \bar Y)$.
\end{prooflist}
In addition, due to property \ref{ps:22:nondeg:f1} of \Cref{sec:ps:22:nondeg}, we may assume that
\begin{prooflist}[resume]
\item \label{deg:suff:no**} $B$ is {\em not} contained in (the closure of) $\Kstarn \times \{\lambda\}$ for any $\lambda \in \Lambda^* \setminus \Lambda^{**}$.
\end{prooflist}
By definition of $C$, we see that $B$ induces a discrete valuation on $\kk(Y)$. Let $\lambda$ be the corresponding place of $Y$. Choose a regular coordinate $y_\lambda$ on $Y$ at $\lambda$, and $\nu := \nu_{\lambda, B}$ be the corresponding weighted order with respect to $(x_1, \ldots, x_n, y)$-coordinates (i.e.\ $\nu_{\lambda, B}(x_i) := \ord_B(x_i)$ and $\nu_{\lambda, B}(y) := \ord_B(y_\lambda)$). The following are then straightforward to see:
\begin{itemize}
\item In case \ref{deg:suff:inf}:
\begin{itemize}
\item If $\lambda \in Y^\circ \cap \Lambda^{**}$ and $B$ is contained in (the closure of) $\Kstarn \times \{\lambda\}$, then
 condition \eqref{ps:22:nondeg:infty:**} is violated.
\item Otherwise condition \eqref{ps:22:nondeg:infty} is violated.
\end{itemize}
\item In case \ref{deg:suff:Y'} $\lambda \in \bar Y \setminus Y^\circ$ and condition \eqref{ps:22:nondeg:all} is violated at $\lambda$.
\item In case \ref{deg:suff:non-iso}:
\begin{itemize}
\item If $\lambda \in \bigcup_{i<j} (\Lambda_i \cap \Lambda_j) \cup (\Lambda^* \setminus \Lambda^{**})$, then condition \eqref{ps:22:nondeg:all} is violated;
\item Otherwise pick an irreducible curve $C'$ which contains $x$ and is contained in $(\bigcap_i G_i) \cap (\Kstarn \times Y^\circ)$, and pick a branch $B'$ of $C'$ which is centered at ``infinity'', i.e.\ at $\bar X \setminus (\Kstarn \times Y^\circ)$. Then we arrive at case \ref{deg:suff:Y'} or \ref{deg:suff:inf}, so that at least one of the conditions \eqref{ps:22:nondeg:infty}, \eqref{ps:22:nondeg:infty:**} or \eqref{ps:22:nondeg:all} fails, as shown by the above discussion.
\end{itemize}
\end{itemize}
This completes the proof of assertion \eqref{ps:22:nondeg:sufficient}.

\subsubsection{Proof of assertion \eqref{ps:22:nondeg:necessary}}
We assume that $\multiso{\scrL_1}{\scrL_{n+1}}{\Kstarn \times Y^\circ} > 0$. 
\Woutlog\ we may also assume that $\bar Y$ is nonsingular. 
Pick $G_i \in \scrL_i$ such that one of the non-degeneracy conditions from assertion \eqref{ps:22:nondeg:sufficient} is violated, i.e.\ there are $a = (a_1, \ldots, a_{n+1}) \in \Kstarnn{n+1}$, $\lambda \in \bar Y$, and a weighted order $\nu$ in $(x_1, \ldots, x_n, y)$-coordinates such that
\begin{prooflist}
\item \label{deg:nec:trivial} either $\nu = (0, \ldots, 0, 1)$, $\lambda \in Y'^\circ$ and $\In_{i, \lambda, \nu}(G_i)(a) = 0$ for each $i = 1, \ldots, n+1$,
\item or $\nu(x_j) \neq 0$ for some $j$, $\nu(y) > 0$, and one of the following holds:
\begin{prooflist}
\item \label{deg:nec:infty} $\lambda \not\in Y^\circ \cap \Lambda^{**}$ and $\In_{i, \lambda, \nu}(G_i)(a) = 0$ for each $i = 1, \ldots, n+1$,
\item \label{deg:nec:infty:**} or $\lambda \in Y^\circ \cap \Lambda^{**}$ and $\In_{i, \lambda, \nu}(G_i|_{\Kstarn \times \{\lambda\}})(a) = 0$ for each $i = 1, \ldots, \hat i_\lambda, \ldots, n+1$.
\end{prooflist}
\end{prooflist}
We may assume \woutlog\ that none of the $G_i$ is identically zero. Now we consider the different possibilities for $\lambda$ and $\nu$: \\

\paragraph{Case \ref{deg:nec:trivial}}
First consider the case that $\nu = (0, \ldots, 0, 1)$, in which case $\lambda \in Y'^\circ$ and $a' := (a_1, \ldots, a_n, \lambda) \in \bigcap_i G_i$. It follows from the definition of $Y'^\circ$ that
\begin{itemize}
\item either $\lambda \in \bar Y \setminus Y^\circ$, in which case $a' \not \in \Kstarn \times Y^\circ$,
\item or $\lambda \in (\bigcup_{i<j} (\Lambda_i \cap \Lambda_j)) \bigcup (\Lambda^* \setminus \Lambda^{**})$, in which case $a'$ must be a {\em non-isolated} point in $\bigcap_i G_i$.
\end{itemize}
Then we may pick $F_i \in \scrL_i$ such that
\begin{prooflist}[resume]
\item \label{deg:nec:F:0} $\nd_\lambda(F_i) = \Gamma_{i, \lambda}$ and $\In_{i, \lambda, \nu}(F_i)(a) \neq 0$ for each $i = 1, \ldots, n+1$;
\item \label{deg:nec:F:1} there are $b = (b_1, \ldots, b_n)  \in \Kstarn$ and $\mu \in Y^\circ \setminus \{\lambda\}$ such that
\begin{prooflist}
\item $(b, \mu)$ is an isolated element of $\bigcap_i F_i$,
\item $(b, \mu) \not\in G_i$, $i = 1, \ldots, n+1$.
\end{prooflist}
\end{prooflist}
We will now adapt {\em Bernstein's trick} (cf.\ \cite[Section VII.4.2]{howmanyzeroes}): pick\footnote{E.g.\ one can pick a map $\phi: \bar Y \to \kk$ such that $\phi(\mu) = 1$ and $\phi(\lambda) = 0$, and then define $\tilde \phi: \bar Y \dashrightarrow \tilde X$ to be the map that sends
\begin{align*}
\tilde \lambda \mapsto ((\phi(\tilde \lambda) -\phi(\lambda))b +  (\phi(\mu) -\phi(\tilde \lambda))a, \tilde \lambda)
\end{align*}
The curve $C$ we are looking for is the (closure of the) image of this map.} a curve $C$ on $\bar X$ such that both $a'$ and $b' := (b, \mu)$ are on $C$. Choose a regular coordinate $y_\lambda$ at $\lambda$ on $\bar Y$ and an open neighborhood $U$ of $a'$ in $\bar X$ such that $y_\lambda \in \kk[U]$ and $V(y_\lambda) \cap U \cap C = \{a'\}$. Consider Cartier divisors $H_j$ on $C \times \bar X$ defined locally by
\begin{align}
h_j(\xi, z)
    &:=
    \begin{cases}
    y_\lambda^{-m_j} (g_{j,\xi}(\xi)f_{j,z}(z) - f_{j,\xi}(\xi)g_{j,z}(z))
        & \text{if}\ \xi \in U, \\
    g_{j,\xi}(\xi)f_{j,z}(z) - f_{j,\xi}(\xi)g_{j,z}(z)
        & \text{otherwise}
    \end{cases}
\label{eq:deg:nec:divisor}
\end{align}
where we write $f_{j,z}$ and $g_{j,z}$ for the local equations respectively of $F_j$ and $G_j$ near $z \in \bar X$, and
\begin{align*}
m_j &:= \min_{\Gamma_{j,\lambda}}(\nu)
\end{align*}
$j = 1, \ldots, n+1$. Note that
\begin{itemize}
\item $(\xi, \xi) \in \bigcap_i H_i$ for each $\xi \in C$,
\item $(b', b')$ is an {\em isolated} point of $(\bigcap_i H_i) \cap (\{b'\} \times \bar X) = \{b'\} \times (\bigcap_i F_i)$,
\item either $a' \not\in \Kstarn \times Y^\circ$, or $(a', a')$ is a {\em non-isolated} point of $(\bigcap_i H_i) \cap (\{a'\} \times \bar X) = \{a'\} \times (\bigcap_i G_i)$.
\end{itemize}
Since the projection $\pi_C:V(H_1, \ldots, H_n) \to  C$ is generically flat, the independence of the degree of fibers of flat morphisms \cite[Corollary III.9.10]{hart} then shows that $\multiso{G_1}{G_{n+1}}{\Kstarn \times Y^\circ} < \multiso{H_1|_{\{\xi\} \times \bar X}}{H_{n+1}|_{\{\xi\} \times \bar X}}{\Kstarn \times Y^\circ}$ for generic $\xi \in C$. In particular, $\multiso{G_1}{G_{n+1}}{\Kstarn \times Y^\circ} < \multiso{\scrL_1}{\scrL_{n+1}}{\Kstarn \times Y^\circ}$, as required. \\

\paragraph{Case \ref{deg:nec:infty}}
Now we consider the case that $\lambda \not\in Y^\circ \cap \Lambda^{**}$ and $\nu' := (\nu(x_1), \ldots, \nu(x_n)) \neq 0$. In this case also we may take $F_i \in \scrL_i$ and $(b, \mu) \in \Kstarn \times (Y^\circ \setminus \{\lambda\})$ such that properties \ref{deg:nec:F:0} and \ref{deg:nec:F:1} from the preceding case are satisfied. After a change of coordinates on $\Kstarn$ we may assume $\nu' = (0, \ldots, 0, q)$, with $q > 0$, i.e.\ $\nu = (0, \ldots, 0, q, r)$ where $q, r > 0$. Let $\tilde X := \pp^n \times \bar Y$. One can form a sequence of blow ups $\tilde X' \to \tilde X$ centered at $V(x_n) \times \{\lambda\}$ such that
\begin{itemize}
\item $\tilde X'$ is nonsingular,
\item one of the exceptional divisors on $\tilde X'$ can be naturally ``identified'' with the exceptional divisor $E'$ of the {\em weighted blow up} with weights $(q,r)$ with respect to $(x_n, y_\lambda)$.
\end{itemize}
There is an open subset $U$ on $\tilde X'$ with regular coordinates on $(x_1, \ldots, x_{n-1}, (x_n)^{-r'}(y_\lambda)^{q'}, z)$, where
\begin{itemize}
\item $q'/r'$ is the ``reduced'' form of $q/r$,
\item $z$ is a monomial in $x_n, y_\lambda$,
\item $E' \cap U = V(z) \cap U \neq \emptyset$.
\end{itemize}
Let $a' \in E'$ be the element with coordinates $(a_1, \ldots, a_{n-1}, a_n^{-r'}a_{n+1}^{q'}, 0)$ (where $a = (a_1, \ldots, a_{n+1}) \in \Kstarnn{n+1}$ is the assumed solution of $\In_{\lambda, \nu}(G_i)(a) = 0$, $i = 1, \ldots, n+1$). By {\em Ramanujam's trick}\footnote{Given a finite collection $S$ of points on an irreducible projective variety $X$ (over an algebraically closed field), there is an irreducible curve on $X$ containing $S$. The proof by C.\ P.\ Ramanujam (as mentioned in \cite{ramanan:ramanujam}) proceeds by blowing up each of these points, and taking a generic hyperplane section $H$ on the resulting variety which (by an appropriate version of Bertini's theorem) is irreducible and meets each exceptional divisor of the blow up. Since $\dim(H) < \dim(X)$, the proof follows by applying induction on $H$.} there is an irreducible curve $C$ on $\tilde X'$ connecting $a'$ and $b' := (b, \mu)$. Now we follow the same trick as the preceding case: consider the divisors $H_j$ on $C \times \tilde X'$ defined locally by \eqref{eq:deg:nec:divisor}. As $\xi \to a'$, the ``curve of solutions'' $\{(\xi, \xi): \xi \in C\}$ of $\bigcap_j H_j$ moves out of (the pre-image of) $\Kstarn \times Y^\circ$, and it follows as in the preceding case that $\multiso{G_1}{G_{n+1}}{\Kstarn \times Y^\circ} < \multiso{\scrL_1}{\scrL_{n+1}}{\Kstarn \times Y^\circ}$. \\

\paragraph{Case \ref{deg:nec:infty:**}}
Now we consider the case that $\lambda \in Y^\circ \cap \Lambda^{**}$, $\nu' := (\nu(x_1), \ldots, \nu(x_n)) \neq 0$ and $\In_{i, \lambda, \nu'}(G_i|_{\Kstarn \times \{\lambda\}})(a) = 0$ for each $i = 1, \ldots, \hat i_\lambda, \ldots, n+1$. In this case, consider generic $F_i \in \scrL_i$ and Cartier divisors $H_i := G_i + tF_i$ on $\kk \times \bar X$. Bernstein's theorem then implies that there is a curve $C$ consisting of common isolated solutions of $H_i(t)$ on $\Kstarn \times \{\lambda\}$ for generic $t \in \kk$, and some of these solutions approach $\infty$ as $t \to 0$. Consequently, $\multiso{G_1}{G_{n+1}}{\Kstarn \times Y^\circ} < \multiso{\scrL_1}{\scrL_{n+1}}{\Kstarn \times Y^\circ}$, as required.
\end{proof}

\begin{thm} \label{thm:ps:22:formula}
Consider the set up of \Cref{thm:ps:22}. Assume both assumptions \eqref{ps:22:codition:free0} and \eqref{ps:22:codition:free1} of \Cref{thm:ps:22} are satisfied. Let $Y^\circ$ be a nonempty open subset of $\bar Y$. Then for generic $G_i \in \scrL_i$,
\begin{enumerate}
\item \label{ps:22:formula:generic} the non-degeneracy properties \eqref{ps:22:nondeg:infty} to \eqref{ps:22:nondeg:all} from \Cref{thm:ps:22:nondeg} are satisfied;
\item \label{ps:22:formula:generic:bound} $\multiso{G_1}{G_{n+1}}{\Kstarn \times Y^\circ} \leq \mult{\scrL_1}{\scrL_{n+1}} - \Delta_{comb}$, where $\mult{\scrL_1}{\scrL_{n+1}}$ is the intersection number of divisors $G_i \in \scrL_i$, and $\Delta_{comb}$ is defined in equation \eqref{eq:ps:22:Delta};
\item \label{ps:22:formula:generic:eq} if $\Gamma_{i, \lambda} = \Gamma'_{i, \lambda}$ for generic $\lambda$ and each $i = 1, \ldots, n+1$, then
\begin{align*}
\multiso{G_1}{G_{n+1}}{\Kstarn \times Y^\circ}
    &= \mult{\scrL_1}{\scrL_{n+1}} - \Delta_{comb}
\end{align*}
\end{enumerate}
\end{thm}

\begin{proof}
Recall that for each $i$, each $G_i \in \scrL_i$ corresponds to a regular function $g_i$ on $\Kstarn \times Y$. There is $Y_0 \subseteq Y$ such that $Y \setminus Y_0$ is finite and for each $i$ and for all places $\lambda$ of $Y_0$, $\Gamma_{i,\lambda} =  \bar \scrQ_{i, \lambda} := \Gamma_{i, \lambda} \cap (\rr^n \times \{0\})$ is a polytope $\bar \scrQ_i$ independent of $\lambda$. For each $\alpha \in \bar \scrQ_i$, let $c_{i, \alpha} \in \kk[Y]$ be the coefficient of $x^\alpha$ in $g_i$. For each weighted order $\nu$ in $(x_1, \ldots, x_n, y)$-coordinates such that $\nu(y) > 0$, define
\begin{align*}
\In_{i, Y, \nu}(G_i) &:= \sum_{\alpha \in \In_\nu(\bar \scrQ_i)} c_{i, \alpha}x^\alpha
\end{align*}
Then for each $\lambda \in Y_0$ such that $\nd_\lambda(G_i) = \bar \scrQ_i$, we have
\begin{align*}
\In_{i, \lambda, \nu}(G_i) = \In_{i, Y, \nu}(G_i)(\lambda)
\end{align*}

\subsubsection{} \label{sec:ps:22:nondeg:generic-choice}
We identify $Y_0$ with its pre-image in the desingularization $\tilde Y$ of $\bar Y$. In addition, let $Y_+$ be the (finite) subset of all $\lambda \in \tilde Y$ such that either $\Delta_{comb, \lambda}$ or $\Delta_{comb, H_\lambda, iso}$ defined in \Cref{sec:ps:22:delta} is nonzero. Define
\begin{align*}
Y' &:=  Y_+ \cup Y'^\circ
            \cup (\tilde Y \setminus Y_0)
            \cup \Lambda^*
\end{align*}
where $Y'^\circ$ is as in assertion \eqref{ps:22:nondeg:all} of \Cref{thm:ps:22:nondeg} and $\Lambda^*$ is as in \Cref{sec:ps:22:delta}. Note that $|Y'| < \infty$.
Using property \ref{ps:22:nondeg:f1} of \Cref{sec:ps:22:nondeg} one can inductively choose generic $G_i \in \scrL_i$, $i = 1, \ldots, n+1$, such that the following properties hold:
\begin{prooflist}
\item \label{obs:ps:22:nondeg:0s} $Y^*_i := \{\lambda : \nd_\lambda(G_i) = \Gamma_{i, \lambda}\} \supseteq Y' \cup (\bigcup_{i' \neq i} (\tilde Y \setminus Y^*_{i'}))$ for each $i = 1, \ldots, n+1$.
\item \label{obs:ps:22:nondeg:non-iso} $\bigcap_i G_i \cap (\Kstarn \times (\bar Y \setminus \bigcup_{i,j} (\Lambda_i \cap \Lambda_j)))$ is zero-dimensional, where $\Lambda_i$ are as in \Cref{sec:ps:22:delta}.
\item \label{obs:ps:22:nondeg:2s} For each $\lambda \in Y'$ and for each weighted order $\nu$ in $(x_1, \ldots, x_n, y)$ such that $\nu(y) > 0$, and each subsequence $1 \leq i_1 < \cdots < i_j \leq n+1$, there is a variety $B$ (where ``$B$'' is for ``base'') such that
\begin{align*}
\bigcap_k V(\In_{i_k, \lambda, \nu}(G_{i_k})) \cap \Kstarnn{n+1}
    \cong B \times \Kstarnn{n+1 - d}
\end{align*}
where $d := \dim(\sum_k \In_\nu(\nd_\lambda(G_{i_k}))) \leq n$, and $\dim(B) \leq d - j \leq n - j$.

\item \label{obs:ps:22:nondeg:1} For each weighted order $\nu$ in $(x_1, \ldots, x_n, y)$ such that $\nu(y) > 0$ and $\nu(x_j) \neq 0$ for some $j$, the following hold:
\begin{prooflist}
\item \label{obs:ps:22:nondeg:1s} For each subsequence $1 \leq i_1 < \cdots < i_j \leq n+1$ there is a variety $B$ such that
\begin{align*}
\bigcap_k V(\In_{i_k, Y, \nu}(G_{i_k})) \cap (\Kstarn \times (Y \cap \bigcap_k Y^*_{i_k}))
    \cong B \times \Kstarnn{n - d}
\end{align*}
where $d := \dim(\sum_k \In_{\nu}(\bar \scrQ_{i_k}))) \leq n-1$, and $\dim(B) \leq d +1 - j \leq n - j$. 

\item \label{obs:ps:22:nondeg:1w} For each $\lambda \in \tilde Y \setminus (Y' \cup (\bigcap_{i=1}^{n+1} Y^*_i))$, 
    if $i'_\lambda$ is the unique value of $i$ (which exists due to property \ref{obs:ps:22:nondeg:0s}) such that $\lambda \not\in Y^*_i$, then $\In_{i,\lambda, \nu}(G_i)$, $i = 1, \ldots, \hat i'_\lambda, \ldots, n+1$, form a regular sequence at $\lambda$. Since $\sum_{i \neq i'_\lambda} \In_{\nu}(\nd_\lambda(G_i)) = \sum_{i \neq i'_\lambda} \In_{\nu}(\bar \scrQ_i)$ has dimension $\leq n -1$, there is no solution to $\In_{i,\lambda, \nu}(G_i) = 0$, $i = 1, \ldots, \hat i'_\lambda, \ldots, n+1$, on $\Kstarnn{n+1}$.
\end{prooflist}
\end{prooflist}
Properties \ref{obs:ps:22:nondeg:2s} and \ref{obs:ps:22:nondeg:1} in particular imply that the $G_i$ satisfy the non-degeneracy properties \eqref{ps:22:nondeg:infty} to \eqref{ps:22:nondeg:all} from \Cref{thm:ps:22:nondeg}, as required for the proof of assertion \eqref{ps:22:formula:generic} of \Cref{thm:ps:22:formula}.

\subsubsection{}
We assume \woutlog\ that $\bar Y$ is nonsingular. Pick generic $G_i \in \scrL_i$ as above. We will show that $\Delta_{comb}$, as defined in identity \eqref{eq:ps:22:Delta}, gives a lower bound for $\Delta := \mult{\scrL_1}{\scrL_{n+1}} \allowbreak - \allowbreak \multiso{G_1}{G_{n+1}}{\Kstarn \times Y^\circ}$. Indeed, one can define curves $C'_k$ exactly as in \Cref{sec:ps:2:expansion:k} such that
\begin{align*}
\Delta
    &= \sum_{k=1}^{n+1} \sum_z \multonlysub{C'_k, G_k}{z}
\end{align*}
where the inner sum is over all $z \in X'$ which are either in $X_\infty := \bar X \setminus (\Kstarn \times Y^\circ)$ or in the closure of $\Kstarn \times \{\lambda\}$ for some $\lambda \in \Lambda_{k+1}$ (where the $\Lambda_i$ are defined in \Cref{sec:ps:22:delta}). Then $\Delta$ can be decomposed as follows:
\begin{align*}
\Delta
    &= \underbrace{
            \sum_{k=1}^{n+1}
            \sum_{\substack{z \in \bar X \setminus (\Kstarn \times \bar Y) \\ \pi_{\bar Y}(z) \in Y'}}
            \multonlysub{C'_k, G_k}{z}
        }_{\Delta_{\infty}}
        + \underbrace{
            \sum_{k=1}^{n+1}
            \sum_{\substack{z \in \Kstarn \times \bar Y \\ \pi_{\bar Y}(z) \in Y' \cap (\bigcup_{i<j} (\Lambda_i \cap \Lambda_j))}}
            \multonlysub{C'_k, G_k}{z}
        }_{\Delta_{int, 1}} \\
    & \qquad \qquad
        + \underbrace{
            \sum_{k=1}^{n+1}
            \sum_{\substack{z \in \Kstarn \times \bar Y \\ \pi_{\bar Y}(z) \in Y' \cap (\bar Y \setminus (\bigcup_{i<j} (\Lambda_i \cap \Lambda_j) \cup Y^\circ))}} \multonlysub{C'_k, G_k}{z}
        }_{\Delta_{int,2}}
        + \underbrace{
            \sum_{k=1}^{n+1}
            \sum_{\substack{z \in Z \cup (\bar X \setminus (\Kstarn \times Y^\circ)) \\ \pi_{\bar Y}(z) \not\in Y'}}
            \multonlysub{C'_k, G_k}{z}
        }_{\Delta_{extra}}
\end{align*}
where $Y'$ is as in \Cref{sec:ps:22:nondeg:generic-choice}, $\pi_{\bar Y}: C'_k \to \bar Y$ is the projection onto $\bar Y$, and $Z$ from the last sum is the union of non-isolated components of $\bigcap_i G_i$. Due to properties \ref{obs:ps:22:nondeg:2s} and \ref{obs:ps:22:nondeg:1s} above, the $G_i$ satisfy the necessary non-degeneracy conditions at each point of $Y'$ for an application of \Cref{thm:mult0:t} to compute $\Delta_\infty, \Delta_{int,1}$ and $\Delta_{int,2}$. Since by construction $Y'$ contains all $\lambda \in \bar Y$ such that at least one of the mixed volumes from the definition of $\Delta_{comb}$ from \Cref{sec:ps:22:delta} is nonzero, it is straightforward to check (see \Cref{rem:ps:22:nondeg:generic:order}) that
\begin{align*}
\Delta_\infty
    &= \sum_{\lambda \in \bar Y} (\Delta_{comb, \lambda, \infty} +  \Delta_{comb, H_\lambda, \infty}) \\
\Delta_{int, 1}
    &= \sum_{\lambda \in \bar Y} (\Delta_{comb, \lambda, int} +  \Delta_{comb, H_\lambda, int}) \\
\Delta_{int, 2}
    &= \sum_{\lambda \in \Lambda^* \cap (\bar Y \setminus Y^\circ)} \Delta_{comb, H_\lambda, iso}
\end{align*}
so that
\begin{align*}
\Delta_{comb} = \Delta_\infty + \Delta_{int,1} + \Delta_{int,2}
\end{align*}
In particular, it follows that $\Delta - \Delta_{comb} = \Delta_{extra} \geq 0$, which proves assertion \eqref{ps:22:formula:generic:bound}.

\subsubsection{}
It remains to show that if $\Gamma'_{i, \lambda}  = \bar \scrQ_i$ for each $i$ outside a {\em finite} subset $Y''$ of $\bar Y$, then $\Delta_{extra} = 0$. Indeed, in that case we may choose generic $G_i \in \scrL_i$ exactly as in \Cref{sec:ps:22:nondeg:generic-choice} after replacing $Y'$ by $Y' \cup Y''$. Then property \ref{obs:ps:22:nondeg:non-iso} would imply that there is no non-isolated component of $\bigcap_i G_i \cap (\Kstarn \times \bar Y)$ over $\bar Y \setminus (Y' \cup Y'')$. Consequently, we only need to worry about branches centered at ``infinity'' (i.e.\ $\bar X \setminus (\Kstarn \times \bar Y)$). Property \ref{obs:ps:22:nondeg:1s} implies that there can be no such branch over $Y \cap Y^*$, where $Y^* := \bigcap_i Y^*_i$. So consider $\lambda \in \bar Y \setminus ((Y \cap Y^*) \cup Y' \cup Y'') \subseteq Y_0 \setminus (Y^* \cup Y'')$ (where $Y_0$ is defined in the beginning of the proof). Let $g_{i, \lambda} \in R_\lambda := \local{\tilde Y}{\lambda}[x_1, x_1^{-1}, \ldots, x_n, x_n^{-1}]$ be the element corresponding to $G_i$. For weighted orders which are centered at $\lambda$ and nontrivial with respect to $(x_1, \ldots, x_n)$-coordinates, observation \ref{obs:ps:22:nondeg:1w} implies that all non-degeneracy conditions of \Cref{thm:mult0:t} continue to be satisfied after {\em each} reordering of the $g_{i,\lambda}$, $i = 1, \ldots, n+1$. It then follows from \Cref{thm:mult0:t} that the contribution to $\Delta$ due to branches centered at infinity over $\lambda$ is a sum of the following terms analogous to the summands of $\multonlysubsup{(\Gamma_{j,\lambda},\bar \scrQ'_{j,\lambda})_j}{k,\infty}{*}$ from the definition of $\Delta_{comb, \lambda, \infty}$ (see identities \eqref{eq:ps:22:Delta:parts}, \eqref{eq:ps:22:Delta:parts:mult}):

\begin{align*}
N_{k,\lambda,\nu}
    &:=      (\min_{\nd_\lambda(G_k)}(\nu) - \min_{\bar \scrQ'_{k,\lambda}}(\nu))
            \\
    &\quad \qquad
        \times
        \mv'_{n, \nu}(
            \In_{\nu}(\nd_\lambda(G_1)), \ldots, \In_{\nu}(\nd_\lambda(G_{k-1})),
    \\
    &\quad \qquad \quad \qquad \quad \qquad
            \In_{\nu}(\bar \scrQ'_{k+1, \lambda}), \ldots, \In_{\nu}(\bar \scrQ'_{n+1, \lambda})
        )
\end{align*}
where $\nu$ is a weighted order in $(x_1, \ldots, x_n, y)$ such that $\nu(y) > 0$ and $\nu(x_j) \neq 0$ for some $j$. Recall from observation \ref{obs:ps:22:nondeg:1w} that there is a unique $j$ such that $\nd_\lambda(G_j) \neq \Gamma_{j, \lambda} = \bar \scrQ_j$, and $\In_{\nu}(\nd_\lambda(G_{k'})) = \In_\nu(\bar \scrQ_{k'})$ for all $k' \neq j$. It follows that, if $k = j$, then the mixed volume term in $N_{k,\lambda, \nu}$ is zero, since a proper face of an $n$-dimensional polytope can be at most $(n - 1)$-dimensional. On the other hand, if $k \neq j$, then
\begin{align*}
\min_{\nd_\lambda(G_k)}(\nu) - \min_{\bar \scrQ'_{k, \lambda}}(\nu)
    &= \min_{\bar \scrQ_{k}}(\nu) - \min_{\bar \scrQ_{k}}(\nu)
    = 0
\end{align*}
where we used the equality $\bar \scrQ'_{k, \lambda} = \bar \scrQ_k$ for $\lambda \in Y \setminus Y''$. In any event, $N_{k,\lambda, \nu} = 0$, and consequently, there is no contribution to $\Delta_{extra}$ from branches over $\lambda$. It follows that $\Delta = \Delta_{comb}$, completing the proof of assertion \eqref{ps:22:formula:generic:eq}.
\end{proof}

\begin{rem} \label{rem:ps:22:nondeg:generic:order}
As in \Cref{ps:2:kstar:1,ps:2:kstar:2}, we may write
\begin{align*}
\sum_z \multonlysub{C'_k, G_k}{z}
    &
    =   \sum_\lambda
        \sum_\nu
        \sum_{\substack{
            \text{branch}\ B\ \text{of}\ C'_k\\
            \pi_{\bar Y}|_B = \lambda \\
            \nu_{\lambda,B} \sim \nu
        }}
        m_B \ord_B(G_k)
\end{align*}
In order to apply \Cref{thm:mult0:t} one needs to express the local representative of $G_k$ at $\Center(B)$ in terms of elements from $R_\lambda := \local{Y}{\lambda}[x_1, x_1^{-1}, \ldots, x_n, x_n^{-1}]$. If $\Center(B) \in \Kstarn \times \{\lambda\}$, then in the generic case $G_k$ is represented by $g_k \in R_\lambda$ with $\nd_\lambda(g_k) = \Gamma_{\lambda, k}$. If $\Center(B) \not\in \Kstarn \times \{\lambda\}$, then we proceed as follows, using the assumption that $\scrL'_k$ is semi-ample. In that case, replacing $\scrL_k, \scrL'_k$ respectively by $\scrL^{\otimes d}_k, \scrL'^{\otimes d}_k$ for $d \gg 1$, we may assume that $\scrL'_k$ is {\em base-point free}. Then we may pick a generic $G'_k \in \scrL'_k$ which does {\em not} vanish at $\Center(B)$, so that $\ord_B(G_k) = \ord_B(G_k/G'_k)$. However, since $G_k$ and $G'_k$ are linearly equivalent, $G_k/G'_k = g_k/g'_k$, where $g_k, g'_k$ are representatives of respectively $G_k$ and $G'_k$ on $\Kstarn \times Y$. After this observation, one can directly apply \Cref{thm:mult0:t} to compute the innermost sum.
\end{rem}

\bibliographystyle{alpha}
\bibliography{../../utilities/bibi}

\def\cprime{$'$} \def\polhk#1{\setbox0=\hbox{#1}{\ooalign{\hidewidth
  \lower1.5ex\hbox{`}\hidewidth\crcr\unhbox0}}}
\begin{thebibliography}{{Mon}21}

\bibitem[Ber75]{bern}
D.~N. Bernstein.
\newblock The number of roots of a system of equations.
\newblock {\em Funkcional. Anal. i Prilo\v zen.}, 9(3):1--4, 1975.

\bibitem[Ful93]{fultoric}
William Fulton.
\newblock {\em Introduction to toric varieties}, volume 131 of {\em Annals of
  Mathematics Studies}.
\newblock Princeton University Press, Princeton, NJ, 1993.
\newblock The William H. Roever Lectures in Geometry.

\bibitem[Ful98]{fultersection}
William Fulton.
\newblock {\em Intersection theory}, volume~2 of {\em Ergebnisse der Mathematik
  und ihrer Grenzgebiete. 3. Folge. A Series of Modern Surveys in Mathematics
  [Results in Mathematics and Related Areas. 3rd Series. A Series of Modern
  Surveys in Mathematics]}.
\newblock Springer-Verlag, Berlin, second edition, 1998.

\bibitem[Har77]{hart}
Robin Hartshorne.
\newblock {\em Algebraic geometry}.
\newblock Springer-Verlag, New York, 1977.
\newblock Graduate Texts in Mathematics, No. 52.

\bibitem[Kou76]{kush-poly-milnor}
A.~G. Kouchnirenko.
\newblock Poly\`edres de {N}ewton et nombres de {M}ilnor.
\newblock {\em Invent. Math.}, 32(1):1--31, 1976.

\bibitem[{Mon}21]{howmanyzeroes}
Pinaki {Mondal}.
\newblock {\em {How many zeroes? Counting solutions of systems of polynomials
  via toric geometry at infinity}}, volume~2.
\newblock Cham: Springer, 2021.

\bibitem[PS08]{philippon-sombra}
Patrice {Philippon} and Mart{\'\i}n {Sombra}.
\newblock {A refinement of the Bern\v stein-Ku\v snirenko estimate.}
\newblock {\em {Adv. Math.}}, 218(5):1370--1418, 2008.

\bibitem[Ram78]{ramanan:ramanujam}
Sundararaman Ramanan.
\newblock A note on {C}. {P}. {R}amanujam.
\newblock In {\em C. {P}. {Ramanujam} -- a tribute. {Collected} publications of
  {C}. {P}. {Ramanujam} and papers in his memory}, volume~8 of {\em Tata Inst.
  Fundam. Res., Stud. Math.}, pages 13--15. Berlin: Springer Verlag, Boston,
  MA, 1978.

\end{thebibliography}

\end{document}